\documentclass[a4paper,11pt]{article} %
\usepackage[vlined]{algorithm2e}

\SetFuncSty{textsc}
\SetKwFunction{frun}{Run}
\SetKwHangingKw{arun}{\frun}
\SetKwFunction{fset}{Set}
\SetKwHangingKw{aset}{\fset}
\SetKwFunction{fselect}{Select}
\SetKwHangingKw{aselect}{\fselect}
\SetKwFunction{fcompute}{Compute}
\SetKwHangingKw{acompute}{\fcompute}
\SetKwFunction{fsolve}{Solve}
\SetKwHangingKw{asolve}{\fsolve}
\SetKwFunction{festimate}{Estimate}
\SetKwHangingKw{aestimate}{\festimate}
\SetKwFunction{fmark}{Mark}
\SetKwHangingKw{amark}{\fmark}
\SetKwFunction{frefine}{Refine}
\SetKwHangingKw{arefine}{\frefine}
\SetKwFunction{compute}{Compute}
\SetKwFunction{set}{Set}

\newcommand{\osc}{{\rm Osc}}

{\algorithm}%
{\endalgorithm}

\usepackage{amsmath,amsthm,amssymb, enumerate, amsbsy}
\usepackage[T1]{fontenc}
\usepackage{gensymb}
\usepackage{longtable}
\usepackage[dvipsnames]{xcolor}
\usepackage[square,sort&compress,comma,numbers]{natbib}
\usepackage[sc]{mathpazo}
\usepackage{multirow} 
\usepackage{newtxtext,newtxmath}
\usepackage{subfig}
\usepackage{graphicx}
\usepackage{epstopdf}
\usepackage{hyperref}
\usepackage{booktabs}
\usepackage{pgfplots}
\pgfplotsset{compat=1.18}
\usepgfplotslibrary{groupplots}

\usepackage{cancel}
\usepackage[framemethod=tikz]{mdframed}

\usepackage[colorinlistoftodos]{todonotes}
\usepackage{epsfig, setspace, subfig}
\usepackage{hyphenat}
\usepackage{cancel}
\usepackage[margin=2.5cm]{geometry}
\usepackage{tikz}
\usetikzlibrary{arrows.meta}
\usepackage[titletoc]{appendix}
\usepackage{caption}
\usetikzlibrary{shapes,calc}
\usepackage{verbatim}
\usepackage{mathrsfs}
\usepackage{accents}
\usepackage[utf8]{inputenc}
\usepackage{float}
\restylefloat{table}
\usepackage{multirow,diagbox,tabularx,blindtext,tabulary,tabularht,longtable,blkarray}

\usetikzlibrary{decorations.pathmorphing}
\usetikzlibrary{decorations.pathreplacing}
\usetikzlibrary{positioning}
\usetikzlibrary{shapes}
\usetikzlibrary{arrows}
\usetikzlibrary{patterns}
\usetikzlibrary{fadings}
\usetikzlibrary{plotmarks}
\usetikzlibrary{calc}
\usetikzlibrary{intersections}
\tikzstyle{every picture}+=[font=\footnotesize]
\usepackage{paralist}
\usepackage{empheq}
\usepackage{bbm}
\usepackage{latexsym}           %
\usepackage{enumerate}
\usepackage{enumitem}
\usepackage{algorithm2e}
\usepackage{multicol}

\setlist{noitemsep, topsep=0.8ex, partopsep=0pt%
	, leftmargin=3em}
\setlist[1]{labelindent=\parindent}

\newlist{axioms}{enumerate}{1}
\setlist[axioms]{font=\bfseries}

\newlist{alphenum}{enumerate}{1}
\setlist[alphenum]{label=\textbf{(\alph*)}, leftmargin=4em}

\newlist{alphienum}{enumerate}{1}
\setlist[alphienum]{label=\textit{(\alph*)}}

\newlist{romanenum}{enumerate}{1}
\setlist[romanenum]{label=\textit{(\roman*)}}

\newlist{romaninenum}{enumerate*}{1}
\setlist[romaninenum]{label=\textit{(\roman*)}}
\usepackage[vlined]{algorithm2e}
\SetKwIF{If}{ElseIf}{Else}{if}{}{else if}{else}{endif}
\SetKwFor{For}{for}{}{endfor}
\usepackage[noabbrev, capitalise]{cleveref}
\usepackage{tabu}
\crefname{equation}{\unskip}{\unskip}
\creflabelformat{equation}{#2(#1)#3}
\newtheorem{theorem}{Theorem}[section]

\newtheorem{lemma}[theorem]{Lemma}

\theoremstyle{definition}

\newtheorem{defn}{Definition}[section]

\theoremstyle{remark}

\newtheorem{rem}[theorem]{Remark}

\newtheorem{example}{\bf Example}[section]

\numberwithin{equation}{section}

\newcommand{\I}{{\rm I}}
\newcommand{\R}{\mathbb{R}}

\newcommand{\D}{\mathcal{D}}
\newcommand{\T}{\mathcal{T}}
\newcommand{\E}{\mathcal{E}}

\newcommand{\dx}{\;{ \rm d}x}
\newcommand{\ds}{\; {\rm d}s}
\newcommand{\dG}{{\rm dG}}

\newcommand{\Ebdry}{\E_{\partial\Omega}}
\newcommand{\Eint}{\E_{\rm I}}
\newcommand{\ctr}{{\rm ctr}}
\newcommand{\dtr}{{\rm dtr}}
\newcommand{\pw}{{\rm pw}}

\newcommand{\csr}{{C_{\rm sr}}}
\newcommand{\foralll}{{\text{ for all }}}
\newcommand{\ip}{{\rm IP}}
\newcommand{\cint}{{C_{\rm int}}}
\newcommand{\cinvone}{{C_{{\rm inv}, e}}}
\newcommand{\cinvtwo}{{C_{{\rm inv}, K}}}

\newcommand{\slopetridown}[5]{%
  \draw[black,fill=gray!15] (axis cs:#1,#3*#4) -- (axis cs:#2,#3)
     -- (axis cs:#1,#3) -- cycle;
  \node[below] at (axis cs:{sqrt(#1*#2)},#3) {\small 1};
  \node[left]  at (axis cs:#1,{#3*sqrt(#4)}) {\small #5};
}
\newcommand{\norm}[1]{{\vert\kern-0.25ex\vert #1 
		\vert\kern-0.25ex \vert}}

\newcounter{const}
\NewDocumentCommand{\constant}{o}
 {%
  \IfValueTF{#1}%
  {C_{#1}}%
  {\refstepcounter{const}%
  C_{\theconst}}%
 }

\title{Discontinuous Galerkin finite element methods for the biharmonic problem with simply-supported boundary conditions}
\author{Shivani Mangal\thanks{Department of Mathematics, Indian Institute of Technology, Bombay, India (\texttt{22d0791@iitb.ac.in, shivanimangal64@gmail.com)}} \and Neela Nataraj\thanks{Department of Mathematics, Indian Institute of Technology, Bombay, India (\texttt{neela@math.iitb.ac.in)}}}

\begin{document}

\maketitle
\begin{abstract}

We propose and analyse new discontinuous Galerkin (dG) and $C^0$ interior penalty
($C^0$IP) methods of arbitrary polynomial degree $k\geq 2$ for the biharmonic
problem with nonhomogeneous simply-supported boundary conditions. The dG formulation
treats the jumps of the normal and tangential derivatives separately with the
normal derivative penalised on interior edges only. This leads to quasi-best-approximation in the energy
norm up to data oscillation for solutions that are only in $H^2(\Omega)$. The penalty parameter is
selected automatically from local eigenvalue problems that reflect the mesh
geometry, which guarantees stability with an explicit, mesh-independent lower
bound on the discrete ellipticity constant. A key tool in the analysis is a novel
enrichment operator from the space of discontinuous piecewise polynomials into
$H^2(\Omega)\cap H^1_0(\Omega)$. This operator plays a central role in controlling the consistency error and may be of independent interest for related dG formulations of fourth-order problems.\;An {\textit{a priori}} error estimate in the energy norm, up to data oscillation terms is established without imposing any additional regularity assumptions beyond those dictated by the simply-supported boundary conditions.\;We
further derive a priori error estimates in the energy, piecewise $H^1$, and $L^2$
norms when the solution has extra regularity. In the lowest-order case $k=2$, the orthogonality of the Morley
interpolation operator is used to recover the optimal order error estimates in the piecewise $H^1$
norm. Numerical experiments for $k=2,3,4$ confirm the predicted convergence rates
and indicate that the methods remain stable well below the theoretical threshold
for the single user-chosen parameter.

\end{abstract}

\section{Introduction}

\medskip \noindent {\bf Model problem.} Let $\Omega$ be a bounded polygonal domain in $\mathbb{R}^2$ and let $n$ denote the unit normal on the boundary of the domain $\partial\Omega$. Consider the biharmonic problem with simply-supported boundary conditions given by
\begin{align}
    \Delta^2 u = f \quad &\text{in}\; \Omega,\label{pde}\\
    u=g_1,\ \quad (D^2 u\; n)\cdot n={\partial^2 u}/{\partial n^2} =g_2\quad &\text{on}\;\partial\Omega. \label{boundary}
\end{align}
This arises from a linear version of a smectic liquid crystal model \cite{Apala_model, Model_Problem_Xia}. The source term $f\in L^2(\Omega)$ and we assume that the boundary data $g_1\in H^{\frac{3}{2}}(\partial\Omega)$, $g_2\in L^2(\partial\Omega).$ 
The boundary condition \eqref{boundary} corresponds to simply-supported conditions in \cite{Hansbo_neumann_bc} for the case where the Poisson ratio is zero.

\medskip \noindent{\bf Literature overview.}
Conforming finite element methods (FEM) for fourth-order problems require
$C^1$ approximation spaces \cite{Ciarlet_book,Brenner}, which involve
high polynomial degrees or macro-elements and numerous degrees of freedom
per element. Moreover, for simply supported boundary conditions, the exact
solution generally fails to possess high regularity even on convex polygonal
domains \cite{Brenner_regularity}, so the additional cost of high-order
$C^1$ elements is often not compensated by higher convergence rates.
Non-standard FEMs like the discontinuous Galerkin (dG) and $C^0$ interior penalty ($C^0$IP) methods are attractive alternate approaches.

\medskip\noindent  There are many results available in the literature for biharmonic problems approximated using nonstandard FEMs \cite{Enrichment, Brenner_Sung_C0IP, BRENNER_Morley, SULI_dG_formulation, Gudi2013, C0IP-Gudi-Brenner, NN_CC_Linear, Engel2002, Hansbo_neumann_bc}, to cite a few. The papers \cite{Enrichment, Brenner_Sung_C0IP} discuss $C^0$IP and dG methods for homogeneous clamped boundary conditions, respectively; whereas  \cite{SULI_dG_formulation} discusses the dG method for nonhomogeneous clamped boundary conditions. The article \cite{NN_CC_Linear} presents a unified framework for homogeneous clamped boundary conditions for Morley, dG, $C^0$IP, and WOPSIP schemes for a nonsmooth right-hand side. Additionally,  \cite{Feng2007} discusses the dG method for the Cahn--Hilliard problem with the assumption that the solution has higher regularity, \cite{C0IP-Gudi-Brenner} discusses the $C^0$IP method for the Cahn--Hilliard problem and constructs an enrichment operator from the $C^0$IP space into the admissible space $\{v\in H^2(\Omega): \partial v/\partial n=0 \text{ on }\partial\Omega\}$ (see Table \ref{table:enrichment_literature} for a summary of existing enrichment operators). The articles \cite{Engel2002, Hansbo_neumann_bc, Brenner_Sung_C0IP} focus on the {\textit{a priori}} analysis of interior penalty-type methods for fourth-order problems. The article \cite{Hansbo_neumann_bc} discusses the plate problem with homogeneous simply-supported boundary conditions assuming full regularity of the exact solution.

\medskip\noindent{\bf Challenges and novel contributions.}
{\textit{This paper presents a rigorous analysis of dG and $C^0$IP FEMs for the biharmonic problem subject to nonhomogeneous simply-supported boundary conditions.  We list the challenges and contributions below.}} 

\begin{enumerate}

\item \textbf{A new formulation for these boundary conditions.} The dG and $C^0$IP formulations proposed in this work for the biharmonic problem
with nonhomogeneous simply-supported boundary conditions are new. In particular,
the jumps of the \emph{normal} and \emph{tangential} derivatives are treated
separately in the dG formulation: the former appear on interior edges only, whereas the latter also
appear on boundary edges.  
In contrast, the
formulations in \cite{Enrichment, Brenner_Sung_C0IP, C0IP-Gudi-Brenner}
involve only jumps of the normal derivative or of the full gradient. The analysis in this article relies on
this specific form to obtain the quasi-best-approximation error estimate in
Section~\ref{abstract_estimate}. To our knowledge, such an estimate is not available for existing formulations with these boundary conditions.

    \item  \textbf{A local, geometry-based penalty parameter.} The penalty parameter is defined locally on each element through a local
eigenvalue problem, whose largest eigenvalue gives the sharp constant in the
inverse inequality (Remark \ref{mu K}). Explicit constants are known for
the trace inverse inequality on simplices \cite{Exact-inverse}, but we
are not aware of sharp explicit constants for~\eqref{inverse 2d} on
general triangles. Eigenvalue-based choices are known for second-order problems
\cite{OWENS_Eigenvalue} to obtain optimal trace inequality constants of individual elements.  Local parameter selection has been studied for the $C^0$IP
method with clamped boundary conditions in \cite{BringmannCarstensenStreitberger2024}.
To the { best of our knowledge}, such a choice has not
previously been proposed for the dG discretization of the biharmonic problem with
polynomials of arbitrary degree $k\geq 2$. The mesh-geometry based automatic selection of the stability parameter yields an explicit, mesh-independent lower bound on the discrete ellipticity constant for both the methods.

\item \textbf{The enrichment operator.} Enrichment operators into $H^2$-conforming spaces are a standard tool; see
\cite{BrennerGudiSung2010,CarstensenNataraj2022} for piecewise quadratics and
\cite{Enrichment} for arbitrary degree. These operators map
into $H^2_0(\Omega)$, which is suited to the clamped plate, and the corresponding
estimates involve the normal derivative on the boundary edges (see Table \ref{table:enrichment_literature} for a literature summary of enrichment operators). For simply-supported boundary conditions, $\partial u/\partial n$ is not prescribed on
$\partial\Omega$ and does not vanish in general, so such estimates cannot be used
directly. We therefore construct an enrichment operator from the broken polynomial
space of arbitrary degree $k\geq 2$ into $H^2(\Omega)\cap H^1_0(\Omega)$, with a
modified treatment of the boundary degrees of freedom. Its error is controlled by
a jump seminorm in which the jumps of the normal derivative appear on interior
edges only, while the jumps of the function and of its tangential derivative
appear on all edges (Theorem~\ref{enrichmentdG}). Such an estimate has not been available for discontinuous piecewise polynomials of
arbitrary degree.

\item \textbf{Quasi best-approximation and \textit{a priori} error estimates.}  We obtain a quasi best-approximation error estimate in the energy norm up to data
  oscillation for both the dG and $C^0$IP discretizations, which holds for
  $u\in H^2(\Omega)$ and thus requires no regularity beyond that needed for
  well-posedness. A priori error estimates in the energy, piecewise $H^1$, and $L^2$ norms
  for both discretizations under the additional smoothness assumption
  $u\in H^{2+\alpha}(\Omega)$, $\alpha>0$ are derived. For sufficiently smooth solutions and
  suitable regularity of the dual problem, the rates are optimal in the energy and
  piecewise $H^1$ norms for all $k\geq 2$, and in the $L^2$ norm for $k\geq 3$.

\item \textbf{Morley interpolation operator as a tool.} In the lowest-order case $k=2$, the duality argument based only on the standard
interpolation operator into the dG space does not yield an optimal-order error
estimate in the piecewise $H^1$ norm. We recover the optimal order by using the
Morley interpolation operator $I_{\rm M}$ in the duality argument and exploiting
its orthogonality property (see Subsection \ref{subsec: lower order k=2}). %
The Morley interpolation is also a key tool in
\cite{CarstensenNataraj2022}, where piecewise quadratic schemes with modified
right-hand sides are analysed for the clamped plate. In contrast, our analysis
applies to the standard right-hand side and to nonhomogeneous simply-supported
boundary conditions.

\item \textbf{Numerical experiments for $P_k, k=2,3,4$ .} The numerical experiments confirm the
theoretical results for both the dG and $C^0$IP methods with nonhomogeneous
boundary data. For smooth solutions and polynomial degrees $k=2,3,4$, optimal
convergence rates are observed in the energy norm and the piecewise $H^2$ and
$H^1$ seminorms. In the $L^2$ norm, the rates are optimal for $k=3,4$ and
suboptimal for $k=2$, as predicted by the analysis. An example on a non-convex
L-shaped domain with a solution of low regularity
 shows that the convergence rates are limited
by the regularity of the solution. We also investigate the parameter $\omega$
(that is the only user-chosen quantity) in the automatic penalty parameter selection. The choices $\omega=3.5$ (for dG) and $\omega=2$ (for $C^0$IP) from the analysis are
sufficient for stability, and in our experiments both methods remain stable for
considerably smaller values. This indicates that the selection is robust with
respect to $\omega$.
\end{enumerate}

\medskip\noindent{\bf Notation.} We follow the standard notation for Lebesgue and Sobolev spaces and their norms throughout this paper. For a domain $\D\subset \R^2$, the standard semi-norm and norm on $H^s(\D)$ for real $s$ are denoted by $|\bullet|_{s,\D}$ and $\|\bullet\|_{s,\D}$ (denoted as $|\bullet|_s$ and $\|\bullet\|_s$ when $\D=\Omega$). Let $(\bullet, \bullet)$ denote the standard $L^2$ inner product and $\|\bullet\|_{L^p(\D)}$ denote the standard norm on $L^p(\D)$. Let $\|\bullet\|_{0,\D}$ abbreviate $\|\bullet\|_{L^p(\D)}$ for brevity. The notation $|\bullet|$ is used to represent the modulus for real numbers and the Frobenius norm for matrices. Note that the $H^2$ semi-norm $|\bullet|_{2,\D}=\|D^2\bullet\|_{0,\D}=(\int_{\D} |D^2\bullet|^2)^{1/2}$ is a norm on $H^2(\D)\cap H^1_0(\D)$ \cite{Poincare_Brenner_H^2}. For real numbers $a>0,\; b>0$, and $\epsilon>0$, Young's inequality reads $ab\leq \frac{a^2}{2\epsilon} +\frac{b^2\epsilon}{2}$. Throughout this paper, the notation $a\lesssim b$ means the inequality $a \leq C b$ for some generic positive constant $C$ that is independent of the mesh parameter. %

\medskip\noindent{\bf Organisation.} The rest of the article is organized as follows. Section \ref{sec: dG formulation} discusses the dG formulation of the problem and the boundedness and coercivity of the discrete bilinear form. Section \ref{sec: prelli} discusses some auxiliary results %
required for the analysis. In Section \ref{sec: energy norm error}, a quasi-best approximation result is established up to the data oscillation terms. This is followed by \textit{a priori} error estimates in the energy norm. Lower-order error estimates in both piecewise $H^1$ and $L^2$ norms are presented in Section \ref{sec: lower order}. Section \ref{sec: c0ip} analyses the $C^0$IP formulation for the problem and Section \ref{sec:NumericalExperiments} is devoted to the results of numerical experiments.

\section{Weak and discrete formulations}\label{sec: dG formulation}

In this section, we introduce the weak formulation in Subsection \ref{subsec: weak formulation}, some preliminaries in Subsection \ref{auxiliary}, the dGFEM formulation in Subsection \ref{subsec: dG formulation}, and some properties of the discrete norm and the bilinear forms in Subsections \ref{norm_equivalence}--\ref{subsec: coercivity}. 
\subsection{Weak formulation}\label{subsec: weak formulation}
\medskip\noindent Let $H^1_{{g_1}}(\Omega):=\{u\in H^1(\Omega): u={g_1} \text{ on } \partial\Omega\}$. The  weak formulation that corresponds to \eqref{pde}-\eqref{boundary} seeks $u\in \mathcal{A}(g_1):=H^2(\Omega)\cap H^1_{{g_1}}(\Omega)$ such that
\begin{equation}\label{weak formulation}
    A(u, v)= L(v) \; \foralll
    \;v\in V:= H^2(\Omega)\cap H^1_0(\Omega),
\end{equation}
where for all $w , v\in H^2(\Omega)$,
\begin{align}\label{A_deftn}
    A(w, v)&:= \int_{\Omega} D^2 w: D^2 v \dx \text{ and }
    L(v):= \int_{\Omega} f v \dx + \int_{\partial\Omega}g_2 (\partial v/\partial n) \ds.
\end{align}

\subsection{Preliminaries }\label{auxiliary}
Let $\T$ denote a shape-regular triangulation \cite{Ciarlet_book} of the polygonal Lipschitz domain $\overline{\Omega}\subset \R^2$ into compact triangles.  Let $h_K: = {\rm diam} (K)$, 
 $h_{\rm max}:= \max\limits_{K\in\T}h_K$, and let $|K|$ denote the area of a triangle $K\in\T$. An interior edge $e$ of $\mathcal{T}$ is the (non-empty, one-dimensional)
intersection $e = \partial K_+ \cap \partial K_-$ of two neighbouring elements
$K_+, K_- \in \mathcal{T}$, and a boundary edge is a (one-dimensional)
intersection $e = \partial K \cap \partial\Omega$ for some $K \in \mathcal{T}$. Let $\Eint$ and $\Ebdry$ denote the set of interior and boundary edges in $\T$, respectively, and  let $\E:=\Eint \cup \Ebdry$. Let $h_e=|e|$ denote the length of an edge $e\in \E$. 
 
\medskip\noindent
For $k\geq 2$, $ P_k(\T)$ denotes the finite dimensional space that consists of piecewise polynomials of degree less than or equal to $k$. That is, 
 $   P_k(\T):=\{v\in L^2(\Omega):v|_K\in P_k(K)\;\foralll K\in\T\}.  
$ For a nonnegative integer $s$, define the piecewise Sobolev space for the subdivision $\T$ as $H^s(\T)=\{v\in L^2(\Omega):v|_K\in H^s(K)\;\foralll K\in\T\}$
with piecewise $H^s$ norm and seminorm denoted by $\|\bullet\|_{s,\T}$ and $|\bullet|_{s,\T}$, respectively.

\noindent
\begin{minipage}[t]{0.6\textwidth}
\vspace{0pt}
\noindent For any interior edge $e\in\Eint$, there exist exactly two triangles $K_+$ and $K_-$ that share $e$ with ${K_+}\cap {K_-}={e}$. The outward normal unit vectors $n_e$ and $-n_e$ on $e$ correspond to $\partial K_+$ and $\partial K_-$, respectively. As a convention, let the unit normal of $e$ be $n_e$, and the unit tangent $\tau_e$ of $e$ is obtained by rotating $n_e$ by a right angle in the  counterclockwise direction (see Figure \ref{normal-tangent}). When the edge under consideration is $e$ (that will be clear from the context),  the vectors $n_e$ and $\tau_e$ are  denoted as $n$ and $\tau$, respectively, for brevity of notation. The jump and average over $e$ follow standard definitions: For  
$v\in H^1(\T)$, the jump $[v]_e:=(v|_{K_+})_{|_e}-(v|_{K_-})_{|_e}$ and the average $\{v\}_e:=\frac{1}{2}\left((v|_{K_+})_{|_e}+(v|_{K_-})_{|_e}\right)$. The definitions of the jump and the average on an edge  $e \in \Ebdry$  are $[v]_e:=v|_e$ and $\{v\}_e:=v|_e$. Define the oscillation of $f$ and $g_2$ as:  
\end{minipage}
\hfill
\begin{minipage}[t]{0.35\textwidth}
\vspace{-8pt}
\begin{figure}[H]
  \centering
\begin{tikzpicture}

  \draw[blue!50!black, thick] (0,0) rectangle (5,5);

  \draw[green!20!black, thin] (0,0) -- (5,5);

\pgfmathsetmacro{\ux}{-2.5/sqrt(13)}
  \pgfmathsetmacro{\uy}{2.5/sqrt(13)}
  \pgfmathsetmacro{\px}{2.5/sqrt(13)}
  \pgfmathsetmacro{\py}{2.5/sqrt(13)}
  \draw[blue, thick, ->] (2.5,2.5) -- (2.5 - 6/7.211, 2.5 + 6/7.211);
  \draw[purple!70!black,  thick, ->] (2.5,2.5) -- (2.5 + 5/7.211, 2.5 + 5/7.211);

 \pgfmathsetmacro{\s}{0.2} 
 \draw[black, thin]
    ({2.5 + \s*\ux}, {2.5 + \s*\uy})
    -- ({2.5 + \s*\ux + \s*\px}, {2.5 + \s*\uy + \s*\py})
    -- ({2.5 + \s*\px}, {2.5 + \s*\py})
    -- (2.5, 2.5);

  \node[blue] at (2.2, 3.1) {\large $n_e$};
  \node[blue!50!black] at (1.0, 3.2) {\large $K_-$};
  \node[green!20!black] at (1.6, 1.3) {\large $e$};
  \node[blue!50!black] at (4.2, 2.7) {\large $K_+$};
  \node[purple!70!black] at (3.1, 2.6) {\large $\tau_e$};

\end{tikzpicture}
\caption{Two elements $K_{\pm}$ sharing an interior edge $e$ with unit normal $n_e$ and unit tangent $\tau_e$}
\label{normal-tangent}
\end{figure}
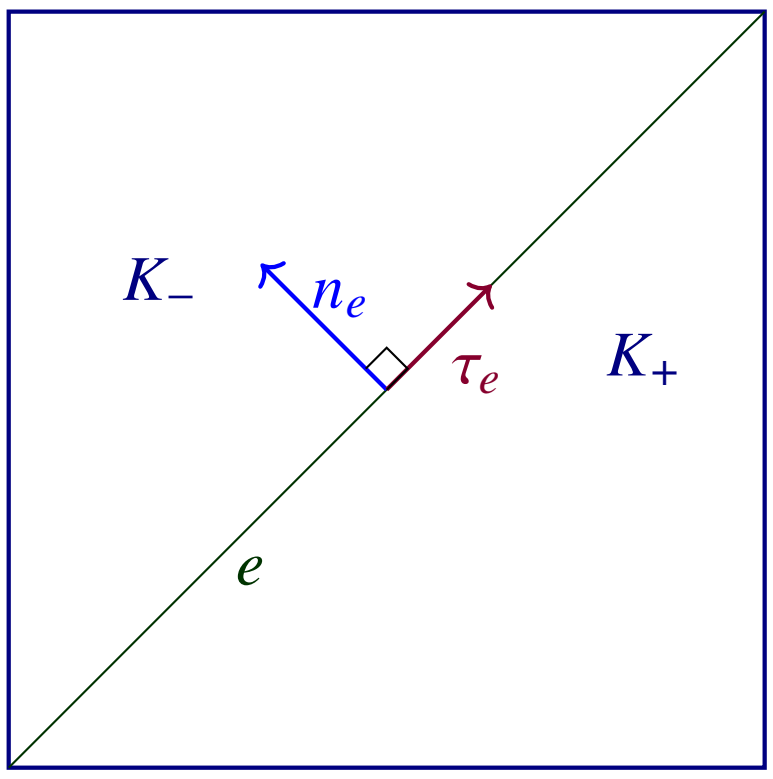

\end{minipage}

\noindent
$\osc_2(f):=\Bigl(\sum\limits_{K\in \mathcal{T}}h_K^{4}\inf\limits_{\overline{f}\in P_{k-2}(K)}\|f-\overline{f}\|^2_{0,K}\Bigr)^{1/2}{\text{ and }} \osc_2(g_2):=\Bigl(\sum\limits_{e\in \Ebdry}h_e\inf\limits_{\overline{g}\in P_{k-2}(e)}\|g_2-\overline{g}\|^2_{0,e}\Bigr)^{1/2}.$

\subsection{dGFEM}\label{subsec: dG formulation}

\noindent For $r\geq 0$, the  inverse inequalities \cite[Lemma 4.5.3]{Brenner} yield
\begin{align}
    \|\partial v_h/\partial\tau\|_{0,e}^2&\leq \cinvone(r)h_e^{-2}\|v_h\|_{0,e}^2 \text{ for all } v_h\in P_r(\T), \; e\in \E, \text{ and } \label{inverse 1d} \\
    \|D v_h\|_{0,K}^2&\leq \cinvtwo(r)h_K^{-2}\|v_h\|_{0,K}^2 \text{ for all } v_h\in P_r(\T),\; K\in \T, \label{inverse 2d}
\end{align}
where $\cinvone(r)>0$ is the inverse constant for polynomials in $P_r(e)$ and $\cinvtwo(r)>0$ is the inverse constant for polynomials in $P_r(K)$. For example, $\cinvone(2)=60$ and $\cinvone(3)=171$ 
\cite{Exact-inverse}. 
\begin{rem}[Inverse constant in \eqref{inverse 2d}]\label{mu K}
For $K\in\T$ and $r\ge0$ let 
$\displaystyle 
  \mu_K(r):=\max_{0\ne q\in P_r(K)}\frac{\|D q\|_{0,K}^2}{\|q\|_{0,K}^2},
$
denote the largest eigenvalue of the local generalized eigenproblem $S_K\mathbf x=\lambda M_K\mathbf x$ on $P_r(K)$ ($S_K$, $M_K$ the local stiffness and mass matrices). An affine map to the reference triangle $\hat K$ yields
\begin{equation}\label{eq:muK}
   h_K^2\,\mu_K(r)\le \hat\mu(r)\,\frac{\hat h^2h_K^2}{\rho_K^2}\le
  \frac{2\hat\mu(r)}{C_{\rm sr}^2},
  \qquad \hat h=\sqrt2,\quad \hat\mu(1)=36,\quad \hat\mu(2)\approx157.08,
\end{equation}
with $\hat\mu(r):=\mu_{\hat K}(r)$ and $\rho_K$ the diameter of the inscribed circle. Thus \eqref{inverse 2d} holds with an inverse constant $C_{{\rm inv},K}(r):=h_K^2\,\mu_K(r)$ that depends only on $r$ and $C_{\rm sr}$; for particular element shapes, sharp values are available (e.g. \cite{Exact-inverse}). 
\end{rem}

\medskip 
\noindent Motivated by the approach of \cite{local-penalty-parameter} for Dirichlet boundary conditions, where 
an automatic local selection rule for the stability parameters based purely on element geometry is introduced for the $C^0$IP discretization, we adopt the local selection rule for the dG discretization. For any $\omega>2$, define the local penalty parameters $\sigma_{1,e}$ and $\sigma_{2,e}$ by
\begin{align}
    \sigma_{2,e}&:=\left\{\begin{aligned}\label{def_penaltypara2_dG}
        &\frac{3}{8}\omega k(k-1)h_e^2\left({|K_+|}^{-1}+{|K_-|}^{-1}\right) &\text{ if } e=\partial K_+\cap \partial K_-\in \Eint,\\
        &\frac{3}{2}\omega k(k-1)h_e^2|K_+|^{-1}&\text{ if } e=\partial K_+\cap\partial\Omega\in \Ebdry,\\
    \end{aligned}\right.\\
    \sigma_{1,e}&:=\beta_e \sigma_{2,e}\quad\text{ where } \beta_e=1 \text{ for } k=2 \text{ and } \beta_e=\max\big\{1,\max_{K\supset e}\tfrac{4}{3}h_K^2\mu_K(k-2)\big\}
    \text{ for } k\geq 3.\label{def_penaltypara_dG}%
\end{align}
\medskip\noindent
For all $w_h, v_h\in V_h,$ define
\begin{align}
    A_{h}(w_{h},v_{h})&:= a_{\pw}(w_{h},v_{h})-J(w_{h},v_{h})-J(v_{h},w_{h})+J_{\sigma}(w_{h},v_{h}) \text{ with } \label{Ah_deftn} \\
    a_{\pw}(w_{h},v_{h})& :=\sum\limits_{K\in\T}\int _{K} D^2 w_{h}: D^2 v_{h} \dx,\nonumber \\
    J(w_{h},v_{h})& :=\sum_{e\in\E} \int_{e} \big(\{ {\partial^2 w_{h}}/{\partial {n}\partial\tau} \}_e \left[{\partial v_{h}}/{\partial \tau}\right]_e-\left\{ {\partial\Delta w_{h}}/{\partial{n}} \right\}_e \left[v_{h}\right]_e\big)\ds \nonumber \\
    &\qquad+\sum_{e\in\Eint} \int_{e}\{ {\partial^2 w_{h}}/{\partial {n}^2} \}_e \left[{\partial v_{h}}/{\partial {n}}\right]_e\ds,\nonumber \\
    J_{\sigma}(w_{h},v_{h})& :=\sum_{{e}\in\E} \frac{\sigma_{1,e}}{h_{e}^3}\int_{e} [w_{h}]_{e} [v_{h}]_{e}\ds+\sum_{{e}\in\E} \frac{\sigma_{1,e}}{h_{e}}\int_{e} \left[{\partial w_{h}}/{\partial \tau}\right]_{e}\left[{\partial v_{h}}/{\partial \tau}\right]_{e}\ds
    \label{bilinear definition}\\
&\qquad+\sum_{{e}\in\Eint} \frac{\sigma_{2,e}}{h_{e}}\int_{e} \left[{\partial w_{h}}/{\partial n}\right]_{e}\left[{\partial v_{h}}/{\partial n}\right]_{e}\ds,\quad \text{and}\nonumber \\
    {L}_{h}(v_{h})& :=\int_{\Omega}f v_h\dx+\sum_{e\in\Ebdry} \int_{e} \big(g_2({\partial v_h}/{\partial {n}})- ({\partial {g_1}}/{\partial \tau})({\partial^2 v_h}/{\partial {n}\partial\tau}) \nonumber \\
    & \qquad  +  {g_1}({\partial\Delta v_h}/{\partial{n}})\  + \frac{\sigma_{1,e}}{h_e^3} {g_1} v_h+\frac{\sigma_{1,e}}{h_e} {\partial g_1/\partial\tau} \partial v_h/\partial \tau\big)\ds.\nonumber %
\end{align} 
\noindent The dG finite element formulation that corresponds to $\eqref{pde}-\eqref{boundary}$ seeks $u_{h}\in P_k(\T)=:V_{h}$ such that %
\begin{equation}\label{discreteProb}
    A_{h}(u_{h},v_{h})={L}_{h}(v_{h}) {\text{ for all }} v_h\in V_h.
\end{equation}
The details of the derivation of the dGFEM formulation are provided in Appendix~\ref{appen: dG formulation}. Note that when $k=2$, the term involving third-order derivatives in $J(\bullet,\bullet)$ vanishes. 
\subsection{Norm equivalence}\label{norm_equivalence}
For $v\in H^2(\T)$, define the mesh dependent jump seminorm $|\bullet|_J$ by
\begin{align*}
    |v|_J^2:=J_{\sigma}(v, v) = \sum\limits_{e\in\E}\frac{\sigma_{1,e}}{h_e^3}\|[v]_e\|_{0,e}^2+\sum\limits_{e\in\E}\frac{\sigma_{1,e}}{h_e}\left\|\left[{\partial v}/{\partial \tau}\right]_e\right\|_{0,e}^2+\sum\limits_{e\in\Eint}\frac{\sigma_{2,e}}{h_e}\left\|\left[{\partial v}/{\partial n}\right]_e\right\|_{0,e}^2,
\end{align*}
and define the mesh dependent dG norm $\|\bullet\|_{h}$  by
\begin{equation}\label{energy norm}
\|v\|_{h}^2:=|v|_{2,\T}^2+|v|_J^2,
\end{equation}
\begin{rem}\label{standard norm}
    The norm $\|\bullet\|_h$ is equivalent to the norm 
    \begin{align*}
\|v\|_{h^*}^2:=|v|_{2,\T}^2+\sum\limits_{e\in\E}\frac{\sigma_{1,e}}{h_e^3}\|[v]_e\|_{0,e}^2+\sum\limits_{e\in\Eint}\frac{\sigma_{2,e}}{h_e}\left\|\left[{\partial v}/{\partial n}\right]_e\right\|_{0,e}^2
 \end{align*}
 on the space $P_k(\T)$. The inclusion of the tangential derivative jump term in \eqref{energy norm} yields a best-approximation result in Theorem \ref{abstract_estimate}.
\end{rem}
\noindent Now we establish the equivalence of the energy norm $\|\bullet\|_h$ with a norm  $\|\bullet\|_\#$ that does not involve the penalty parameters $\sigma_{1,e}$ and $\sigma_{2,e}$ defined by 
\begin{equation}\label{simple norm}
    \|v\|^2_{\#}:= |v|_{2,\T}^2+\sum\limits_{e\in\E}\frac{1}{ h_e ^3}\|[v]_e \|_{0,e}^2+\sum\limits_{e\in\E}\frac{1}{h_e}\left\|\left[{\partial v}/{\partial \tau}\right]_e\right\|_{0,e}^2+\sum\limits_{e\in\Eint}\frac{1}{ h_e }\left\|\left[{\partial v}/{\partial {n}}\right]_e \right\|_{0,e}^2
\end{equation}  
for all $v \in H^2(\T).$
 Note that the equivalent norm  $\|\bullet\|_{\#}$ on $V_h$  (equivalence established in the lemma below) also yields a stable discretization, however the corresponding boundedness and stability constants in general depend on the penalty parameters $\sigma_{1,e}$ and $\sigma_{2,e}$. A distinguishing feature of $\|\bullet\|_h$ is that the boundedness and stability constants are independent of $\sigma_{1,e}$ and $\sigma_{2,e}$ (see Lemma~\ref{bddA} for details). This makes $\|\bullet\|_h$
as a preferred choice for the energy norm on $V_h$.
\begin{lemma}[norm-equivalence]\label{norm_equivalence_lemma}
For a shape-regular triangulation $\T$, the discrete norms $\|\bullet\|_h$ and $\|\bullet\|_{\#}$ from \eqref{energy norm} and \eqref{simple norm}, respectively, are equivalent.  
\end{lemma}
\begin{proof}
Let $\rho_K$ denote the diameter of the largest circle inscribed in $K \in \T$ (Figure \ref{figure: norm equi}). The area of the triangle is strictly greater than the area of the inscribed circle, and hence 
$\frac{1}{|K|} <  \frac{4}{\pi \rho_K^2}$.
Since the triangulation is shape-regular \cite[Section 2]{Suli-Mozolevski-dG-biharmonic}, there exists a constant $\csr\in (0,1],$ independent of $h$, such that $ C_{\rm sr} h_K \leq \rho_K \leq h_e \leq h_K.$
A combination of all this and elementary manipulations lead to $\frac{h_e^2}{|K|} \leq \frac{4 h_K^2 }{\pi \rho_K^2} <  \frac{4 }{\pi C_{\rm sr}^{2}}. $
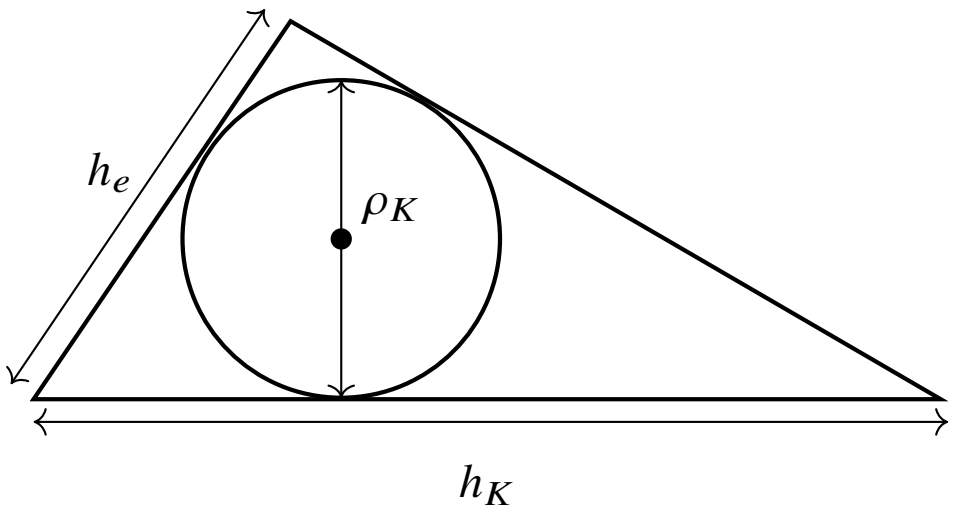
\begin{figure}
    \centering
   \begin{tikzpicture}[scale=1]

\coordinate (A) at (0,0);
\coordinate (B) at (6,0);
\coordinate (C) at (1.7,2.5);

\draw[thick] (A)--(B)--(C)--cycle;

\def\r{1.05}
\coordinate (O) at (2.035,1.06);

\draw[thick] (O) circle (\r);
\fill (O) circle (2pt);

\draw[thin, <->] ($(O)+(0,-\r)$) -- ($(O)+(0,\r)$);
\node[right] at ($(O)+(0,0.2)$) {$\rho_K$};

\draw[<->,thin]
(-0.0,-0.15) -- (6.05,-0.15);
\node[below] at (3,-0.3) {$h_K$};

\draw[<->,thin]
(-0.15,0.1) -- (1.53,2.58);
\node[left] at (0.8,1.5) {$h_e$};

\end{tikzpicture}
\caption{$h_K$, $h_e$ and $\rho_K$ for $K \in \T$.}
\label{figure: norm equi}
\end{figure}
 This and the definition of $\sigma_{2,e}$ from \eqref{def_penaltypara2_dG} yield
\begin{align*}
\sigma_{2,e} &=\left\{\begin{aligned}
        &\frac{3}{8} \omega k(k-1)h_e^2\left({|K_+|}^{-1}+{|K_-|}^{-1}\right)\leq    \frac{3}{\pi }C_{\rm sr}^{-2}\omega k(k-1)\quad&\text{ if } e=\partial K_+\cap \partial K_-\in \Eint,\\
        &\frac{3}{2}\omega k(k-1)h_e^2|K_+|^{-1}\leq    \frac{3}{\pi }C_{\rm sr}^{-2}\omega k(k-1)&\text{ if } e=\partial K_+\in \Ebdry.\\
    \end{aligned}\right. %
\end{align*}
To establish the lower bounds, note that shape-regularity yields  $|K| \leq \frac{1}{2} h_K^2 \leq \frac{1}{2}  \frac{\rho_K^2}{C_{\rm sr}^{2}}$  %
and $ \frac{h_e^2}{|K|} 
    \geq \frac{\rho_K^2}{|K|} 
    \geq 2 C_{\rm sr}^{2}.$ This and the definition of $\sigma_{2,e}$ yield
\begin{align*}
\sigma_{2,e} &=\left\{\begin{aligned}
        &\frac{3}{8}\omega k(k-1)h_e^2\left({|K_+|}^{-1}+{|K_-|}^{-1}\right)\geq
  \frac{3}{2} C_{\rm sr}^{2} \omega k(k-1) \quad&\text{ if } e=\partial K_+\cap \partial K_-\in \Eint\\
        &\frac{3}{2}\omega k(k-1)h_e^2|K_+|^{-1}\geq
  3\omega k(k-1) C_{\rm sr}^{2} &\text{ if } e=\partial K_+\in \Ebdry\\
    \end{aligned}\right. .%
\end{align*}
It follows from the definition of $\sigma_{1,e}$ in \eqref{def_penaltypara_dG} that analogous upper and lower bounds with the factor $\beta$, hold for $\sigma_{1,e}$. 
A combination of all this and the definition of the norm $\|\bullet\|_h$ (resp. $\|\bullet\|_\#$) from \eqref{energy norm} (resp. \eqref{simple norm}) concludes the proof with equivalence constants that depend on the shape-regularity constant $\csr$.
\end{proof}

\subsection{Boundedness of the bilinear form}
This subsection establishes the boundedness of the bilinear form $A_h(\bullet,\bullet)$ with a boundedness constant that is independent of the penalty parameters $\sigma_{1,e}$ and $\sigma_{2,e}$. We first state some preliminary results.

\begin{lemma}[trace inequalities]{\cite[(2.10)]{BrennerTrace} \cite[Theorem 3]{exact-discretetrace}}
\label{trace}
 There exist positive constants $C_{\ctr}$ and $C_{\dtr}$ independent of the mesh size $h_{K}$ such that for any $K\in\T,\; e\in \E$ with $e\subset \partial K$, and $s\in(1/2,1]$, it holds 
      $   (a)\;  \|v\|_{0,e}  \leq C_{\ctr}  (h_K^{s-1/2} |v|_{s,K} + h_K^{-1/2} \|v\|_{0,K})  \quad \text{for all} \; v\in H^s(K)$ and 
      $   (b)\;   \|v_h\|_{0,e} \leq \sqrt{\frac{(r+1)(r+2)h_e}{2|K|}}\|v_h\|_{0,K} $  for all  \; $v_h\in P_r(K),\; r\geq 0$.    
\end{lemma}

\begin{lemma}[boundedness of $A_{{h}}(\bullet, \bullet)$]\label{bddA}
Given any $\omega>2$, $w_h, v_h\in V_h$, 
$|A_{{h}}(w_{h},v_{h})|\leq 2\|w_{h}\|_{{h}} \|v_{h}\|_{{h}} $.
\begin{rem}[choice of $\omega$ for $k=2$.]
[  The result holds for $\omega>1$ for $k=2$ as the third derivative term does not contribute and the constant $(k-2)/k$ in the estimate \eqref{avg 3rd derivate} becomes $0$.
\end{rem}

\end{lemma}
\begin{proof}%
The proof is inspired from \cite[Lemma 3.2]{ournonlinearpaper}. However,
 $V_h \subset P_k(\T)$ for all $k\geq 2$ %
 leads to several modifications in the proof.
 For $w_h,v_h\in V_h$, the terms $a_{\pw}(w_{h},v_{h}),$$ \;J(w_{h},v_{h}),$ $ \;J(v_{h},w_{h})$, and $J_{\sigma}(w_{h},v_{h})$ of $A_h(w_h, v_h)$ are estimated. 
 
\medskip\noindent The bound $a_{\pw}(w_{h},v_{h})
    \leq |w_{h}|_{2,\mathcal{T}} |v_{h}|_{2,\mathcal{T}}$ follows directly from the Cauchy--Schwarz  inequality. Recall the definition of $J(w_h, v_h)$ from Subsection \ref{subsec: dG formulation}. The Cauchy--Schwarz inequality and elementary manipulations reveal
    \begin{align}
    J(w_h,v_h)%
     &  \leq \sqrt{\sum_{e\in\E} \frac{\beta_e h_e }{ \sigma_{1,e}} \norm{ \{ {\partial^2 w_{h}}/{\partial {n}\partial\tau} \}_e    }_{0,e}^2} 
 \sqrt{\sum_{e\in\E} \frac{ \sigma_{1,e}}{ h_e \beta_e} \norm{[{\partial v_{h}}/{\partial {\tau}}]_e}_{0,e}^2}\notag\\
& \quad +\sqrt{\sum_{e\in\E} \frac{ h_e^3}{ \sigma_{1,e}} \norm{  \{ {\partial \Delta w_{h}}/{\partial {n}} \}_e    }_{0,e}^2} 
 \sqrt{\sum_{e\in\E} \frac{ \sigma_{1,e}}{ h_e^3} \norm{[v_{h}]_e}_{0,e}^2}
 \notag\\& \quad
 +\sqrt{\sum_{e\in\Eint} \frac{h_e}{ \sigma_{2,e}} \norm{\{ {\partial^2 w_{h}}/{\partial {n}^2} \}_e}_{0,e}^2} 
     \sqrt{ \sum_{e\in\Eint} \frac{ \sigma_{2,e}}{h_e} \norm{[{\partial v_{h}}/{\partial {n}}]_e}_{0,e}^2}. \label{JP2P2} 
    \end{align}
For almost every $x\in e$, $|D^2 w_h(x)\; n\cdot n|^2 +|D^2 w_h(x)\; n\cdot\tau|^2=|D^2 w_h(x)\; n|^2\leq |D^2 w_h(x)|^2 |n|^2 \leq  |D^2 w_h(x)|^2$ 
with the submultiplicativity of the Frobenius norm and $|n|=1$ in the last step.
This, followed by the definition of the average over an edge $e\in \Eint$ shared by the triangles $K_\pm$, leads to 
\begin{align*}
    \|\{{\partial^2 w_h}/{\partial {n}\partial\tau}\}_e\|_{0,e}^2+\|\{{\partial^2 w_h}/{\partial {n}^2}\}_e\|_{0,e}^2&%
    \leq \frac{1}{4} \|D^2w_h|_{K_+}+D^2 w_h|_{K_-}\|_{0,e}^2\notag\\
    &\leq \frac{1}{4} \big((1+\gamma)\|D^2w_h|_{K_+}\|_{0,e}^2+(1+\gamma^{-1})\|D^2w_h|_{K_-}\|_{0,e}^2\big)
\end{align*}
with  Young's inequality in the last step.
An application of Lemma \ref{trace}.$b$ for $r=k-2$ leads to
\begin{align*}
    \|\{{\partial^2 w_h}/{\partial {n}\partial\tau}\}_e\|_{0,e}^2+\|\{{\partial^2 w_h}/{\partial {n}^2}\}_e\|_{0,e}^2&\leq \frac{k(k-1)h_e}{8}\Big(\frac{1+\gamma}{|K_+|}\|D^2 w_h\|_{0,K_+}^2+\frac{1+\gamma^{-1}}{|K_-|}\|D^2 w_h\|_{0,K_-}^2\Big).
\end{align*}
The optimal value of $\max\{(1+\gamma)/|K_+|,(1+\gamma^{-1})/|K_-|\}$  is obtained when $\gamma=|K_+|/|K_-|$ and is $\big(|K_+|^{-1}+|K_-|^{-1}\big)$. Hence,
\begin{align}\label{avg bound final}
    \|\{{\partial^2 w_h}/{\partial {n}\partial\tau}\}_e\|_{0,e}^2+\|\{{\partial^2 w_h}/{\partial {n}^2}\}_e\|_{0,e}^2&\leq \frac{k(k-1)h_e}{8}\big({|K_+|}^{-1}+{|K_-|}^{-1}\big)\|D^2 w_h\|_{0,K_+\cup K_-}^2.
\end{align}
A multiplication with ${  h_e}/{  \sigma_{2,e} }(={ \beta_e h_e}/{  \sigma_{1,e} })$ and the definition of the penalty parameter $\sigma_{2,e}$ from \eqref{def_penaltypara2_dG}  result in
\begin{align}\label{new_avgbound_dG2}
    \frac{\beta_e h_e}{  \sigma_{1,e} } \|\{{\partial^2 w_h}/{\partial {n}\partial\tau}\}_e\|_{0,e}^2+\frac{h_e}{  \sigma_{2,e} } \|\{{\partial^2 w_h}/{\partial {n}^2}\}_e\|_{0,e}^2&\leq \frac{1}{3\omega  }\|D^2 w_h\|_{0,K_+\cup K_-}^2.
\end{align}
For a boundary edge $e\in \Ebdry$ with $e\subset \partial K_+$, Lemma \ref{trace}.$b$ yields $\|\{{\partial^2 w_h}/{\partial {n}\partial\tau}\}_e\|_{0,e}^2 \displaystyle =\|{\partial^2 w_h}/{\partial {n}\partial\tau}\|_{0,e}^2\leq \|D^2 w_h|_{K_+}\|_{0,e}^2\leq \frac{k(k-1)h_e}{2}|K_+|^{-1}\|D^2 w_h\|_{0,K_+}^2.$ Hence,
\begin{align}\label{bdry avg}
    \frac{\beta_e h_e}{  \sigma_{1,e} } \|\{{\partial^2 w_h}/{\partial {n}\partial\tau}\}_e\|_{0,e}^2\leq \frac{1}{3\omega }\|D^2 w_h\|_{0,K_+}^2.
\end{align} 
Summation of \eqref{new_avgbound_dG2} over $e\in \Eint$ and \eqref{bdry avg} over $e\in\Ebdry$ leads to
\begin{align}\label{equn:bdd1}
    \sum_{e\in\E}\frac{\beta_e h_e}{  \sigma_{1,e} } \|\{{\partial^2 w_h}/{\partial {n}\partial\tau}\}_e\|_{0,e}^2+\sum_{e\in\Eint}\frac{h_e}{  \sigma_{2,e} } \|\{{\partial^2 w_h}/{\partial {n}^2}\}_e\|_{0,e}^2&\leq \frac{1}{\omega  }| w_h|_{2,\T}^2.
\end{align}
The second term on the right hand side of \eqref{JP2P2} vanishes when $k=2$ and hence the part of the proof displayed below holds for $k \ge 3$.
For $w\in P_k(K)$, applying the definition of $\mu_K$ from Remark \ref{mu K} entrywise to $D^2w$ and using $|\nabla\Delta w|^2\le\frac43|D^3w|^2$,
\[
  \|\nabla\Delta w\|_{0,K}^2\le\tfrac43\,\mu_K(k-2)\,\|D^2w\|_{0,K}^2\le\beta_e\,h_K^{-2}\|D^2w\|_{0,K}^2\le\beta_e\,h_e^{-2}\|D^2w\|_{0,K}^2 .
\]
Lemma \ref{trace}.$b$ with $r=k-3$, applied to $\nabla\Delta w|_{K_\pm}\in P_{k-3}(K_\pm)^2$, and the weighted Young inequality used in \eqref{avg bound final} provide
\[
  \|\left\{{\partial\Delta w_h}/{\partial {n}}\right\}_e\|_{0,e}^2
  \le \frac{(k-1)(k-2)\,\beta_e}{8\,h_e}
  \big(|K_+|^{-1}+|K_-|^{-1}\big)
  \big(\|D^2w\|_{0,K_+}^2+\|D^2w\|_{0,K_-}^2\big).
\]
With $\sigma_{1,e}=\beta_e\cdot\frac38\omega k(k-1)h_e^2\big(\frac1{|K_+|}+\frac1{|K_-|}\big)$,
\begin{align}\label{avg 3rd derivate}
     \frac{h_e^3}{ \,\sigma_{1,e}}
  \|\left\{{\partial\Delta w_h}/{\partial {n}}\right\}_e\|_{0,e}^2
  \le\frac{k-2}{k}\cdot\frac{1}{3\omega }\big(\|D^2w\|_{0,K_+}^2+\|D^2w\|_{0,K_-}^2\big)
  \le\frac{1}{3\omega }\|D^2w\|_{0,K_+\cup K_-}^2.
\end{align}
Boundary edges are treated in the same way with a single element.
A summation over all edges $e\in \E$ %
leads to
\begin{align}\label{new_avgbound_dG2_P3}
    \sum_{e\in\E}\frac{ h_e^3}{  \sigma_{1,e} } \|\left\{{\partial\Delta w_h}/{\partial {n}}\right\}_e\|_{0,e}^2&\leq \frac{1}{\omega  }| w_h|_{2,\T}^2.
\end{align}
A combination of the estimates in \eqref{equn:bdd1}--\eqref{new_avgbound_dG2_P3} in \eqref{JP2P2}, and the discrete Cauchy--Schwarz inequality provide
\begin{align}\label{equn:bdd4}
    J(w_h,v_h) &\leq \frac{\sqrt{2}}{\sqrt{\omega }}|w_{h}|_{2,\T}|v_h|_{J}.
\end{align}
Interchanging the arguments $w_h$ and $v_h$ we obtain $J(v_h,w_h) \leq \frac{\sqrt{2}}{\sqrt{\omega }}|v_{h}|_{2,\T}|w_h|_{J}$. The Cauchy--Schwarz inequality reveals $J_\sigma(w_{h},v_{h})
       \leq |w_h|_{J}|v_h|_{J}$. 
The definition of $A_h(\bullet,\bullet)$, the estimates of $a_{\pw}(w_{h},v_{h})$, $ \;J(w_{h},v_{h}),$  $J(v_{h},w_{h})$, and $J_{\sigma}(w_{h},v_{h})$, and the discrete Cauchy-Schawarz inequality lead to 
\begin{align*}
     A_{{h}}(w_{h},v_{h})&\leq \sqrt{(1+(2/{\omega  }))|w_h|_{2,\T}^2+2|w_h|_{J}^2}
      \sqrt{(1+(2/{\omega  }))|v_h|_{2,\T}^2+2|v_h|_{J}^2}.
\end{align*}
Since $\omega>2$, $\max\{1+(2/{\omega  }),2 \}=2$. %
This and the definition of the norm $\|\bullet \|_h$ complete the proof.  
\end{proof}

\begin{rem}[boundedness of $a_{\rm pw}(\bullet, \bullet)$, $J(\bullet, \bullet)$ and $J_{\sigma}(\bullet, \bullet)$ for functions in $H^2(\T)$]\label{bdd apw and Jsigma general}
It follows from the proof of Lemma~\ref{bddA} that, for a piecewise polynomial $w_h$ on the Hsieh-Clough–Tocher refinement \cite{Georgoulis2009}  and $v\in H^2(\T)$, $|J(w_h, v)|\lesssim |w_h|_{2,\T} |v|_{J}$. Moreover, for $w, v \in H^2(\T)$, the Cauchy–Schwarz inequality yields $|a_{\rm pw}(w, v)|\lesssim |w|_{2,\T} |v|_{2,\T}$ and $|J_{\sigma}(w, v)|\lesssim |w|_{J} |v|_{J}$.
\end{rem}

\subsection{Coercivity of the bilinear form}\label{subsec: coercivity}
This subsection establishes the coercivity of the bilinear form $A_h(\bullet,\bullet)$ with a coercivity constant that is independent of the penalty parameters $\sigma_{1,e}$ and $\sigma_{2,e}$. The well-posedness of the discrete problem \eqref{discreteProb} follows from the Lax-Milgram lemma. %
\begin{lemma}[coercivity of $A_{{h}}(\bullet, \bullet)$]\label{coercivity of Ah}
    Given any $\omega>2$ %
    and $C_{\rm coer}:=1-\sqrt{2/\omega}>0,$ it holds that $ C_{\rm coer}\|v_h\|_h^2\leq A_h(v_h,v_h)$
    for all $v_h\in V_{h}$.
\end{lemma}
\begin{proof}
The definitions of the bilinear form $A_{h}(\bullet, \bullet)$ and the energy norm $\|\bullet\|_h$ in \eqref{energy norm} reveal 
\begin{align*}
        A_{{h}}(v_{h},v_{h})-C_{\rm coer}\|v_{h}\|_{h}^2&= (1-C_{\rm coer})|v_{h}|_{2,\T}^2-2J(v_{h},v_{h})+(1-C_{\rm coer})J_{\sigma}(v_h,v_h).
    \end{align*}
    \noindent An application of the Young's inequality in \eqref{equn:bdd4} (with $w_h=v_h$) reveals $2J(v_h, v_h)\leq \sqrt{2/{\omega }}\big(|v_h|_{2,\T}^2+  J_{\sigma}(v_h, v_h)\big).$ Hence
$ A_{{h}}(v_{h},v_{h})-C_{\rm coer}\|v_{h}\|_{h}^2
    \geq (1-C_{\rm coer}-\sqrt{2/{\omega }})|v_{h}|_{2,\T}^2+(1-C_{\rm coer}- \sqrt{2/{\omega }})J_{\sigma}(v_h,v_h).$
The right-hand side is nonnegative if and only if $C_{\rm coer}\le 1-\sqrt{2/\omega}$. The largest admissible constant is therefore $C_{\rm coer}=1-\sqrt{2/\omega}$, which is positive because $\omega>2$. This concludes the proof.
\end{proof}

\section{Auxiliary results}\label{sec: prelli}
This section presents some auxiliary results needed in the sequel. %
\subsection{Interpolation estimates}

\begin{lemma}[interpolation estimates]\label{interpolation}
For $k\geq 2$, there exists a linear operator $I_{h}:H^{2+\alpha}(\Omega)\to P_k(\T)$ and a constant $\cint>0$ 
such that for $\alpha\geq 0$, $0\leq l\leq 2+\alpha$, %
$m=\min\{k-1,\alpha\}$, 
and $v\in H^{2+m}(\Omega)$, the following estimates hold %
 \begin{align*}
  &(a)\, |v-I_{{h}}v|_{\ell,K}\leq \cint h_K^{2+m-\ell}\|v\|_{2+m,K}\; \text{ for all } 0\leq \ell\leq 2+\alpha\; \text{and} \; (b)\,
    \|v-I_{h} v\|_{h} \lesssim %
    h_{\rm max}^{m} \|v\|_{2+m},
    \end{align*}
where the constant in $\lesssim$ (in $(b)$) depends on $C_{\ctr}$, $\cint$, and $\csr$.    
\end{lemma}

\noindent{\it Proof of $(a)$}. We refer to \cite[Thm.~18.14]{Ern-Guermond} (see also
\cite[Lemma~4.5]{Interpolation_Babuska}) for a proof. \qed \\   
\noindent{\it Proof of $(b) $}.  For triangles $K_{\pm}$ sharing an interior edge $e\in \Eint$, and for a triangle $K$ with boundary edge $e\in \Ebdry $, the definition of jump reveals $\sum_{e\in\E} h_e^{-3} \|[v-I_{h}
    v]_e \|_{0,e}^2 %
     \leq 2\sum_{e\in\Eint} h_e^{-3}\big(\| (v-I_{h}v)|_{K_+}\|_{0,e}^2+\|(v-I_{h}v)|_{K_-} \|_{0,e}^2\big) +\sum_{e\in\Ebdry} h_e^{-3}\|(v-I_{h}v)|_{K}\|_{0,e}^2.$ 
Apply Lemmas \ref{trace}.$a$ and \ref{interpolation}.$a$ to obtain
\begin{align*}
    \sum_{e\in\E}h_e^{-3} \|[v-I_{h}
    v]_e \|_{0,e}^2&\lesssim \sum_{e\in\E}h_e^{-3} \sum_{K\in K_\pm}\big(h_K|v-I_{h}v|_{1,K}^2+h_K^{-1}\|v-I_{h}v\|_{0,K}^2\big) \lesssim h_{\rm max}^{2 m} \|v\|_{2+m}^2,
\end{align*}
where the constant in $\lesssim$ in the first (resp. second) instance above depends on  $C_{\ctr}$ (resp. $C_{\ctr}$, $\cint$, and $\csr$). The inequalities 
\begin{align*}
    \sum_{e\in\Eint}h_e^{-1}\left\|\left[{\partial (v-I_h v)}/{\partial {n}}\right]_e \right\|_{0,e}^2 &\lesssim   h_{\rm max}^{2 m} \|v\|_{2+m}^2 {\text{ and }} \sum_{e\in\E}h_e^{-1}\left\|\left[{\partial (v-I_h v)}/{\partial {\tau}}\right]_e \right\|_{0,e}^2 \lesssim   h_{\rm max}^{2 m} \|v\|_{2+m}^2
\end{align*}
follow from analogous arguments.
 A combination of all this, the definition of  $\|\bullet\|_h$ from \eqref{energy norm}, Lemma \ref{norm_equivalence_lemma}, and Lemma \ref{interpolation}.$a$ result in $ \displaystyle \|v-I_h v\|_{h}\lesssim\|v-I_h v\|_{\#}\lesssim
  h_{\rm max}^{m}\|v\|_{2+m}. $ This concludes the proof. %

\subsection{Enrichment operator for the simply-supported boundary conditions}
In literature, enrichment operators are available for different boundary conditions; see Table \ref{table:enrichment_literature} in Appendix \ref{appen: enrichment} for a summary. In this subsection, we construct the enrichment operator for simply-supported boundary condition for the dG method. The approximation properties of the enrichment stated in Theorem \ref{enrichmentdG} and their consequences (in Lemma \ref{enrichment}) are proved in Appendix \ref{appen: enrichment}. The results in Theorem \ref{enrichmentdG} and Lemma \ref{enrichment} are valid for the norm $\|\bullet\|_{h^*}$ defined in Remark \ref{standard norm}, as is clear from the proofs in Appendix \ref{appen: enrichment}.
\begin{figure}[htbp]
    \centering
    \includegraphics[width=0.3\textwidth]{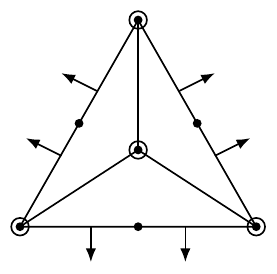}
    \caption{$\widetilde{P}_4$ $C^1$- conforming macro-element.}
    \label{fig:P4HCT}
\end{figure}
\begin{defn}[$C^1$- conforming macro-element]\cite{Georgoulis2009}
Let $K \in \mathcal{T}$. For $k\geq 4$, a macro-element of degree $k$ is a nodal finite element $(K, \widetilde{P}_k, \widetilde{N}_r)$ consisting of subtriangles $K_i, i=1,2,3$. The local element space $\widetilde{P}_k$ is defined by $\displaystyle \widetilde{P}_k := \{ v_h \in C^1(K) : v_h|_{K_i} \in {P}_k(K_i),\; i=1,2,3 \}.$
The degrees of freedom $\widetilde{N}_k$ are defined as follows:
\begin{itemize}
\itemindent=-20pt
    \item the value and the first (partial) derivatives at the vertices of $K$;
    \item the value at $k-3$ distinct points in the interior of each exterior edge of $K$;
    \item the normal derivative at $k-2$ distinct points in the interior of each exterior edge of $K$;
    \item the value and the first (partial) derivatives at the common vertex of all $K_i$, where $i=1,\hdots,3$;
    \item the value at $k-4$ distinct points in the interior of each edge of the $K_i$, where $i=1,\hdots,3$, that is not \item[] an edge of $K$;
    \item the normal derivative at $k-4$ distinct points in the interior of each edge of the $K_i$, where $i=1,\hdots,3$, \item[] that is not an edge of $K$.
\end{itemize}

\noindent
The corresponding finite element space consisting of the above macro-elements is denoted by $\widetilde{S}_h^{k+2}$. We introduce the following notations that will be useful in defining the enrichment operator:  
\end{defn}

\noindent Let $\mathcal{V}$
denote the set of all nodal points
$\nu$ of $\widetilde{S}_h^{k+2}$. 
Let $N_\nu$ denote an arbitrary nodal variable at $\nu$. For each $\nu\in \mathcal{V}$, let $\omega_\nu$ denote the patch of triangles $K\in \T$ containing $\nu$ and let $\mathcal{E}_\nu$ denote the set of edges $e$ containing $\nu$. Let $\mathcal{N}$ denote the set of all nodal variables of $\widetilde{S}_h^{k+2}$ defined on every element of $\mathcal{T}$. The set $\mathcal{N}$ is partitioned into two subsets $\mathcal{N}_0$ and $\mathcal{N}_1$, defined as follows:
\begin{itemize}
\itemindent=-20pt
    \item $\mathcal{N}_0$: the set of nodal variables corresponding to function evaluations, further partitioned into $\mathcal{N}_0^{\rm int}$ and $\mathcal{N}_0^{\rm bdry}$, consisting of those associated with interior and boundary nodes, respectively. 
    \item $\mathcal{N}_1$: the set of nodal variables involving partial derivatives and normal derivatives of the function, denoted by $\mathcal{N}_1^p$ and $\mathcal{N}_1^n$, respectively. These are further partitioned into $\mathcal{N}_1^{p,\rm int}$, $\mathcal{N}_1^{p,\rm bdry}$ and $\mathcal{N}_1^{n,\rm int}$, $\mathcal{N}_1^{n,\rm bdry}$, consisting of those associated with interior and boundary nodes, respectively.
\end{itemize}

\begin{defn}[enrichment operator]\label{defn:enrichment_operator}
  Define the enrichment operator $E_h : V_h \rightarrow \widetilde{S}_h^{k+2} \cap V$ as follows:

\begin{align*}
 & \bullet \;  N_\nu(E_h v_h) = \frac{1}{|\omega_\nu|} \sum\limits_{K \in \omega_\nu} N_\nu(v_{h,K})  {\rm 
\; if \; } N_\nu \in \mathcal{N}_0^{\rm int}, \mathcal{N}_1^{p, \rm int}, {\text{ and }} \mathcal{N}_1^{n, \rm int}, \\
& \bullet \;  E_h v_h(\nu) = 0  {\rm 
\; if \; } N_\nu \in \mathcal{N}_0^{\rm bdry}, \qquad \quad \bullet \;  {\partial E_h v_h}/{\partial n_{e}}(\nu) = {\partial v_{h,K}}/{\partial n_{e}}(\nu) {\rm 
\; if \;} N_\nu \in \mathcal{N}_1^{n, \rm bdry}, \\
 & \bullet \; {\partial E_h v_h}/{\partial \tau}(\nu) = 0,\;{\partial E_h v_h}/{\partial n}(\nu) = \frac{1}{|\omega_\nu|} \sum\limits
    _{K \in \omega_\nu} {\partial v_{h,K}}/{\partial n}(\nu) {\rm 
\; if \; } N_\nu \in \mathcal{N}_1^{p, \rm bdry} {\text{ and }} \nu {\text{ is not a }} {\text{ corner of $\Omega$}}, \\
 & \bullet \; \nabla E_h u_h(\nu) = 0 {\rm 
\; if \; } N_\nu \in \mathcal{N}_1^{p, \rm bdry} {\text{ and }} \nu {\text{ is a corner of }} \Omega.
    \end{align*}%

\end{defn}

\begin{theorem}[approximation property]\label{enrichmentdG}
 For a shape-regular triangulation $\T$,
 the enrichment operator $E_h$ from Definition \ref{defn:enrichment_operator} satisfies $$ {\sum_{K\in\T}h_K^{2m-4}|w_{h}-E_{h} w_{h}|_{m, K}^2}\leq 
        \Lambda_{\rm E}^2 |w_{h}|_{J}^2$$
for all $w_h \in V_h$ and $m=0,1,2$, where $\Lambda_{\rm E}>0$ is a constant independent of the mesh discretisation parameter. %
\end{theorem} 
\noindent The proof of Theorem \ref{enrichmentdG} is presented in Appendix \ref{appen: enrichment}.
\begin{rem}[estimate in terms of $|\bullet|_J$ ]
The estimate of the enrichment error is in terms of the seminorm $|\bullet|_J$ which contains no contribution from $\partial w_h/\partial n$ on
boundary edges. This is possible because the target space
$H^2(\Omega)\cap H^1_0(\Omega)$ imposes no condition on the normal derivative,
and it is needed because $\partial u/\partial n$ is unknown on $\partial\Omega$.
\end{rem}

\begin{lemma}[consequences of  Theorem \ref{enrichmentdG}]\label{enrichment}%
For a shape-regular triangulation $\T$,
 the enrichment operator $E_h$ from Definition \ref{defn:enrichment_operator} satisfies 
\begin{align*}
        &(a)\quad \|w_{h}-E_{h} w_{h}\|_{h} \lesssim \inf\limits_{w\in V}|w_{h}-w|_{J}, \quad (b)\;{\sum_{e\in\Eint}h_e^{-3}\| \{w_{h}-E_{h} w_{h}\}_e\|_{0,e}^2} \lesssim |w_{h}|_{J}^2,\;\; \text{ and }\\
        &(c)\; {\sum_{e\in\E} h_e^{-1} \| \{\partial (w_{h}-E_{h} w_{h})/\partial {n}\}_e\|_{0,e}^2} , \;{\sum_{e\in\Eint} h_e^{-1} \| \{\partial (w_{h}-E_{h} w_{h})/\partial {\tau}\}_e\|_{0,e}^2} \lesssim  |w_{h}|_{J}^2,%
    \end{align*}
    where the constants in $\lesssim$  in (a)-(c) depend on  $\Lambda_{\rm E}$.
    \end{lemma}

\section{Energy norm error estimates}\label{sec: energy norm error}
In this section, we derive energy norm error estimates using the medius analysis \cite{gudi2010new} adapted to nonhomogeneous simply-supported boundary conditions. Subsection~\ref{subsec: local efficiency} discusses the local efficiency estimates needed to bound the consistency error in \eqref{consistency error}. Subsection~\ref{strang} presents a quasi-best approximation result. The subsection ends with a discussion of the rates of convergence.

\subsection{Local efficiency estimates}\label{subsec: local efficiency}
This subsection discusses the local efficiency estimates in Lemma \ref{bounds_apriori} that are instrumental in the medius analysis carried out for the proof of \eqref{consistency error} in the sequel. %

\begin{lemma}[local efficiency estimates]\label{bounds_apriori}
   Let the bilinear form $A(\bullet,\bullet)$ be given by $A(w,v) :=  \int_{\Omega} D^2 w : D^2 v \dx.$ 
Given $F \in L^2(\Omega)$, suppose that $u \in \mathcal{A}(g_1)$ solves $A(u,v) = (F,v) + \int_{\partial\Omega} g_2 \, \frac{\partial v}{\partial n} \ds \text{ for all } v \in V := H^2(\Omega) \cap H^1_0(\Omega).$ For $v_{h}\in V_{h}$, each of the terms
    \begin{align*}
        (a)\;    \sum\limits_{K\in\T} h_K^4 \|f-\Delta^2 v_{h}\|_{0,K}^2,\quad (b)\; \sum\limits_{e\in\Eint} h_e \|[{\partial^2v_h}/{\partial{n}^2}]\|_{0,e}^2,\quad \text{ and } (c)\;\sum\limits_{e\in\Eint} h_e^{3} \left\|[{\partial\Delta v_{h}}/{\partial{n}}]\right\|_{0,e}^2
    \end{align*}
    is bounded by a constant times $|u-v_{h}|_{2,\T}^2+\osc_2(F)^2$. Moreover,
    \begin{align*}
      (d)\; \sum\limits_{e\in\Ebdry} h_e\|[g_2-({\partial^2v_h}/{\partial{n}^2})]\|_{0,e}^2  \lesssim |u-v_h|_{2,\T}^2+\osc_2(F)^2+\osc_2(g_2)^2.  
    \end{align*}

\end{lemma}
\noindent {\it Proof.}
    The proof of Lemma \ref{bounds_apriori}.$a$, $b$, and $d$ follows from \cite[Lemma 4.1]{gudi2010new}, and the proof of Lemma \ref{bounds_apriori}.$c$ follows from \cite[(4.22), Lemma 4.2]{gudi2010new}. \qed
\subsection{Quasi-best approximation}\label{strang}
The result in Theorem~\ref{abstract_estimate} below is based on Strang's II lemma \cite[Lemma 1.2]{braess_book}.

\begin{theorem}[quasi-best approximation up to oscillations]\label{abstract_estimate}
    Let $u\in \mathcal{A}({g_1})$ and $u_{h}\in V_{h}$ be solutions of \eqref{weak formulation} and \eqref{discreteProb}, respectively. Then, 
\begin{align}\label{abstract_inequlity}
    \|u-u_{h}\|_{h}\leq \inf_{v_h\in V_h}\bigg(\|u-v_h\|_h+ C_{\rm coer}^{-1}\Big(&\sup_{\phi_h\in V_h\setminus \{0\}}\frac{A(u, E_h \phi_h)-A_{h}(v_h,E_h\phi_h) - (L-L_{h})(E_h \phi_h)}{\|\phi_h\|_h}\notag\\
    &+\sup_{\phi_h\in V_h\setminus \{0\}}\frac{L_h(\phi_h-E_h \phi_h)-A_h(v_h, \phi_h-E_h \phi_h)}{\|\phi_h\|_h}\Big)\bigg),
\end{align}
where the constant in $\lesssim$ is independent of the mesh discretization parameter. Moreover,  
for $v_h\in V_h$,
\begin{align}
&\sup_{\phi_h\in V_h\setminus \{0\}}\frac{A(u, E_h \phi_h)-A_{h}(v_h,E_h\phi_h) - (L-L_{h})(E_h \phi_h)}{\|\phi_h\|_h}\lesssim \|u-v_h\|_h\quad {\text{and}}\label{approximation error}\\
    &\sup_{\phi_h\in V_h\setminus \{0\}}\frac{L_h(\phi_h-E_h \phi_h)-A_h(v_h, \phi_h-E_h \phi_h)}{\|\phi_h\|_h}\lesssim \|u-v_h\|_h+\osc_2(f)+\osc_2(g_2)\label{consistency error}
\end{align}
hold and hence we obtain  the quasi-best approximation result: $$\|u-u_h\|_h \lesssim \inf\limits_{v_{h}\in V_{h}}  \|u-v_{h}\|_{h}+\osc_2(f)+\osc_2(g_2).$$
\end{theorem}
\begin{rem}
The first term on the right-hand side of \eqref{abstract_inequlity} %
is the {\it interpolation error}, the second term is the {\it approximation error}, and the third term is the {\it consistency error}. In comparison to  \cite[(2.4)]{gudi2010new}, the approximation error involves the term $(L-L_{h})(E_h \phi_h)$, owing to \textit{nonhomogeneous} boundary conditions. 
\end{rem}
\begin{rem}\label{standard norm best approx}
 \noindent The modified energy norm $\|\bullet\|_{h^*}$ defined in Remark \ref{standard norm}  %
 also yields boundedness and coercivity of the bilinear form $A_h(\bullet, \bullet)$.
 However, the approximation error estimate in \eqref{approximation error} %
 does not carry over to this norm. Instead, the following estimate holds:
 \begin{align*}
     \sup_{\phi_h\in V_h\setminus \{0\}}\frac{A(u, E_h \phi_h)-A_{h}(v_h,E_h\phi_h) - (L-L_{h})(E_h \phi_h)}{\|\phi_h\|_h}\lesssim \|u-v_h\|_{h^*}+h_{\rm max}^{-1}|u-v_h|_{1,\T}.
 \end{align*}
In this case,  Theorem \ref{abstract_estimate} reads
  $ \|u-u_{h}\|_{h^*}\lesssim \inf\limits_{v_{h}\in V_{h}}  \big(\|u-v_{h}\|_{h^*} +h_{\rm max}^{-1}|u-v_h|_{1,\T}\big) +\osc_2(f)+\osc_2(g_2).$
\end{rem}

\noindent{\it Proof of Theorem \ref{abstract_estimate}.}
    For $v_h\in V_h$, the triangle inequality yields $\|u-u_h\|_h\leq \|u-v_h\|_h +\|u_h-v_h\|_h.$
For $\phi_h:=u_h-v_h$, the coercivity of $A_{h}(\bullet,\bullet)$ from Lemma \ref{coercivity of Ah} shows
    \begin{align*}
        C_{\rm coer}\|u_h-v_h\|_h^2\leq A_{h}(u_{h}-v_h,\phi_h)=L_{h}(\phi_h)-A_{h}(v_h,\phi_h)
    \end{align*}
    with \eqref{discreteProb} in the last step.
The continuous formulation \eqref{weak formulation} and some algebraic manipulations lead to
   \begin{align*}%
        L_{h}(\phi_h)-A_{h}(v_h,\phi_h)&= A(u, E_h \phi_h)-A_{h}(v_h,E_h\phi_h) - (L-L_{h})(E_h \phi_h)\nonumber \\
        & \qquad+\big(L_h(\phi_h-E_h \phi_h)-A_{h}(v_h,\phi_h-E_h \phi_h)\big).
    \end{align*}    
The last two displayed results with a division throughout by $\|u_h-v_h\|_h$ for $v_h\neq u_h$ yield \eqref{abstract_inequlity}. %

\noindent\textit{Bound for approximation error in \eqref{approximation error}.}    Let $\phi_h\in V_h\setminus \{0\}$ be arbitrary. Since $[E_h \phi_h]_e=0=\left[{\partial E_h \phi_h}/{\partial\tau}\right]_e$ for all $e\in \E$ and $\left[{\partial E_h \phi_h}/{\partial{n}}\right]_e=0$ for $e\in \Eint$, $J(v_h, E_h \phi_h)=0$. Also $[u]_e=0=[\partial u/\partial n]_e$ for all $e\in \Eint$ and $u=g_1$ on $\partial\Omega$. This, the definitions of $A(\bullet,\bullet)$ and $L(\bullet)$ from \eqref{A_deftn}, and $A_h(\bullet,\bullet)$ and $L_h(\bullet)$ from \eqref{Ah_deftn} and \eqref{bilinear definition}, respectively, result in    \begin{align*}
    A(u, E_h\phi_h)-A_{h}(v_{h}, E_h\phi_{h})-(L-L_{h})(E_h \phi_h)&=a_{\pw}(u-v_{h}, E_{h} \phi_{h} ) - J( E_{h} \phi_{h} ,u-v_{h})\\
    &\lesssim \big(|u-v_{h}|_{2,\T} +   |u-v_{h}|_{J}\big)|E_{h} \phi_{h}|_{2,\T}
\end{align*}
with an application of Remark \ref{bdd apw and Jsigma general} in the last step. The definition of $E_h$ and its boundedness, and the definition of $\|\bullet\|_h$ from \eqref{energy norm} yield that the right-hand side is bounded by a constant times $\|u-v_h\|_h\|\phi_h\|_{h}$. Elementary arguments complete the proof of \eqref{approximation error}.

\noindent\textit{Bound for consistency error in \eqref{consistency error}.} The definition of $a_{\pw}(\bullet,\bullet)$ and the integration by parts formula applied twice (see \eqref{equn2: dG-formult}) lead to
\begin{align*}
     &a_{\pw}(v_{h},\phi_{h}-E_{h} \phi_{h})=\sum\limits_{K\in\T}\int _{K} D^2 v_h: D^2 (\phi_{h}-E_{h} \phi_{h}) \dx\\
     &\quad=\sum\limits_{K\in\T}\int _{K} \Delta^2v_h(\phi_{h}-E_{h} \phi_{h}) \dx  +\sum\limits_{K\in\T}\int _{\partial K} (({\partial^2 v_h}/{\partial n\partial\tau})({\partial (\phi_{h}-E_{h} \phi_{h})}/{\partial \tau})\ds\\
     &\qquad+\sum\limits_{K\in\T}\int _{\partial K}({\partial^2 v_h}/{\partial n^2})({\partial (\phi_{h}-E_{h} \phi_{h})}/{\partial n)})\ds-\sum\limits_{K\in\T}\int _{\partial K} (({\partial (\Delta v_h)}/{\partial n})(\phi_{h}-E_{h} \phi_{h}) \ds.
\end{align*}
Simple algebraic manipulation 
for the boundary integral terms on the right-hand side of the above displayed identity shows %
\begin{align*}
     &a_{\pw}(v_h, \phi_{h}-E_{h} \phi_{h})=\sum\limits_{K\in\T}\int _{K} \Delta^2 v_h(\phi_{h}-E_{h} \phi_{h}) \dx+\sum_{e\in\Eint} \int_e  [\partial^2 v_h/\partial n\partial \tau]_e  \{\partial (\phi_{h}-E_{h} \phi_{h})/\partial {\tau}\}_e \ds\notag\\
     &\qquad  +\sum_{e\in\E} \int_e  [\partial^2 v_h/\partial {n}^2]_e  \{\partial (\phi_{h}-E_{h} \phi_{h})/\partial {n}\}_e \ds-\sum_{e\in\Eint} \int_e  [\partial (\Delta v_h)/\partial {n}]_e  \{\phi_{h}-E_{h} \phi_{h}\}_e \ds \notag\\
     & \qquad +J(v_h, \phi_{h}-E_{h} \phi_{h})
\end{align*}
with $J(\bullet, \bullet)$ from \eqref{bilinear definition}.
This and the definitions of $A_{h}(\bullet,\bullet)$ and $L_{h}(\bullet)$ from \eqref{Ah_deftn} and \eqref{bilinear definition}, respectively, with $[u]_e=0=[\partial u/\partial n]_e$ for all $e\in \Eint$ and $u=g_1$ on $\partial\Omega$ yield
\begin{align}\label{consistency-error}
    &L_h(\phi_h-E_h \phi_h)-A_{h}(v_{h},\phi_{h}-E_{h} \phi_{h})=\sum\limits_{K\in\T}\int_{K} (f-\Delta^2 v_{h}) (\phi_{h} -E_{h} \phi_{h} )\dx \notag\\
    & -\sum_{e\in\Eint} \int_{e}[ {\partial^2 v_{h} }/{\partial {n}\partial\tau} ]_e\left\{{\partial (\phi_{h}-E_{h} \phi_{h})}/{\partial {\tau}}\right\}_e\ds- \sum_{e\in\Eint} \int_{e}[ {\partial^2 v_{h}}/{\partial {n}^2} ]_e \left\{{\partial(\phi_{h}- E_{h} \phi_{h})}/{\partial {n}}\right\}_e\ds\notag\\
    &+ \sum_{e\in\Eint} \int_{e}\left[ {\partial\Delta v_{h}}/{\partial{n}} \right]_e \left\{\phi_{h}-E_{h} \phi_{h}\right\}_e\ds- J(\phi_{h}-E_{h} \phi_{h}, u-v_h)+ J_{\sigma}(u-v_h, \phi_{h}-E_{h} \phi_{h})\notag\\
    &+\sum_{e\in\Ebdry} \int_{e}\big(g_2-\partial^2 v_h/\partial n^2 \big) \big({\partial(\phi_{h}- E_{h} \phi_{h})}/{\partial {n}}\big)\ds=:T_1-T_2-T_3+T_4-T_5+T_6+T_{7}.
\end{align}
The terms $T_1-T_{7}$ in \eqref{consistency-error} are estimated next. The Cauchy--Schwarz inequality is applied to all the terms as a first step. Further steps for each term are explained below. Lemma \ref{bounds_apriori}.$a$ applied to the first term and Theorem \ref{enrichmentdG} (with $m=0$) applied to the second term of $T_1$ yield
\begin{align*}
    T_1%
    &\leq \sqrt{\sum\limits_{K\in\T}h_K^4\|f-\Delta^2 v_{h}\|_{0,K}^2} \sqrt{\sum\limits_{K\in\T}h_K^{-4}\|\phi_h -E_{h} \phi_h\|_{0,K}^2 }\lesssim \big(|u-v_{h}|_{2,\T}+\osc_2(f)\big)|\phi_h|_{J}.
\end{align*}
The inverse inequality \eqref{inverse 1d} and $[\partial u/\partial n]_e=0$ for all $e\in\Eint$ shows
\begin{align*}
    T_2%
    &\lesssim \sqrt{\sum_{e\in\Eint} h_e^{-1} \left\|\left[ {\partial (u-v_{h})}/{\partial {n}} \right]_e\right\|_{0,e}^2 }\sqrt{\sum_{e\in\Eint}  h_e^{-1}\|\{{\partial(\phi_h- E_{h} \phi_h)}/{\partial {\tau}}\}_e\|_{0,e}^2}.
\end{align*}
The definition of the energy norm $\|\bullet\|_h$ from \eqref{energy norm} and Lemma \ref {enrichment}.$c$ yield $T_2\lesssim \|u-v_h\|_h|\phi_h|_{J}$.
An application of Lemma \ref{bounds_apriori}.$b$ (resp. Lemma \ref {enrichment}.$c$) to the first (resp. second) term of $T_3$ shows
\begin{align*}
    T_3%
    &\leq  \sqrt{\sum_{e\in\Eint}  h_e \|[ {\partial^2 v_{h}}/{\partial {n}^2}]_e\|_{0,e}^2 }\sqrt{\sum_{e\in\Eint} h_e^{-1} \|\{{\partial(\phi_h- E_{h} \phi_h)}/{\partial {n}}\}_e\|_{0,e}^2 }\lesssim \big(|u-v_{h}|_{2,\T}+\osc_2(f)\big)|\phi_h|_{J}.
\end{align*}
Lemma \ref{bounds_apriori}.$c$ and Lemma \ref{enrichment}.$b$ yield $T_4\lesssim \big(|u-v_{h}|_{2,\T}+\osc_2(f)\big)|\phi_h|_{J}$.
Remark \ref{bdd apw and Jsigma general} followed by Theorem \ref{enrichmentdG} and \eqref{energy norm} shows $T_5\lesssim \|u-v_{h}\|_{h} |\phi_h|_{J}$ and $T_6\lesssim \|u-v_{h}\|_{h} |\phi_h|_{J}$.
Lemmas \ref{bounds_apriori}.$d$ and \ref {enrichment}.$c$ yield 

\begin{align*}
    T_{7}%
    &\leq \sqrt{\sum_{e\in\Ebdry} h_e \|g_2-{\partial^2 v_h}/{\partial {n}^2}\|_{0,e}^2 }\sqrt{\sum_{e\in\Ebdry} h_e^{-1}\|{\partial (\phi_{h}-E_{h} \phi_{h})}/{\partial {n}}\|_{0,e}^2 }\notag\\
    &\lesssim \big(|u-v_h|_{2,\T}+\osc_2(f)+\osc_2(g_2)\big)|\phi_h|_{J}.
\end{align*}
A combination of the bounds for $T_1$ to $T_{7}$ in \eqref{consistency-error} completes the proof. \qed

\begin{theorem}[energy norm error estimate]\label{order of convergence}
Let $u \in \mathcal{A}(g_1)$ and $u_h \in V_h$ be solutions of 
\eqref{weak formulation} and \eqref{discreteProb}, respectively, and let $f\in L^2(\Omega)$. %
(a) If $u \in H^{2+\alpha}(\Omega)$ for $0 < \alpha\leq 1$ and $V_h = P_2(\mathcal{T})$, %
then
  $\|u - u_h\|_h \lesssim h_{\rm max}^{\alpha}$.
    (b) If $u \in H^{k+1}(\Omega)$ for some integer $k \geq 3$ and 
    $V_h = P_k(\mathcal{T})$, then
       $ \|u - u_h\|_h \lesssim h_{\rm max}^{k-1}$.
Here the constants in $\lesssim$ are independent of the mesh discretization parameter.
\end{theorem}
\noindent Choose $v_h=I_h u$ in Theorem \ref{abstract_estimate} and utilize Lemma \ref{interpolation}.$b$. Note that $\osc_2(f)$ is of the order $\mathcal{O}(h_{\max}^{k-1})$ \cite[Remark 4.5]{C0IP-Gudi-Brenner} for $k \ge 2$. Moreover, $\osc_2(g_2)$ is  of the order $\mathcal{O}(h_{\max}^{\alpha})$ (resp. $\mathcal{O}(h_{\max}^{k-1})$) when  $u \in H^{2+\alpha}(\Omega)$ (resp. $u \in H^{k+1}(\Omega)$ for $k \geq 3$). Further details are skipped. \qed

\section{Lower-order error estimates}\label{sec: lower order}
This section establishes error estimates in the piecewise $H^1$ and $L^2$ norms. %

\subsection[Lower-order estimate for quadratic polynomials]{Lower-order estimate for $k=2$}\label{subsec: lower order k=2}
\noindent A convenient tool for the $H^1$ error analysis is the Morley interpolation operator $I_{\rm M}$. The \emph{Morley space} $M(\mathcal{T})$ is defined by \cite{BRENNER_Morley}
\begin{equation*}
  \begin{aligned}
    M(\mathcal{T})=\{\,&v\in L_2(\Omega):\ v|_T\in {P}_2(T), v\text{ is continuous at the vertices and the normal derivative}\\
    &\text{of }v\text{ is continuous at the midpoints of the edges}\}.
  \end{aligned}
\end{equation*}
Let $I_{\rm M} : H^2(\Omega)\longrightarrow M(\mathcal{T})$ be the Morley interpolation operator defined by:
\begin{align*}
  I_{\rm M}v(p)&=v(p)\; \;  \text{ for all vertices } p \in \T, \;\; %
  \int_e\frac{\partial(I_{\rm M}v)}{\partial n}\ds=\int_e\frac{\partial v}{\partial n}\ds
    \; \;  \text{ for all } e\in\E.
\end{align*}
We state the relevant properties of the Morley interpolation operator for later use. Part~$(a)$ of the following lemma is standard; see, e.g., \cite{CC_Gallistl, BRENNER_Morley}.
The remaining estimates follow from $(a)$ and the trace inequality in Lemma~\ref{trace},
using arguments similar to those in the proof of Lemma~\ref{interpolation}; we therefore
omit the details.

\begin{lemma}[Morley interpolation]\label{Morley interpolation}\cite{CC_Gallistl, BRENNER_Morley}
For every $v\in H^2(\Omega)$, the interpolant $I_{\rm M}v\in M(\mathcal{T})$ satisfies
\begin{align*}
\int_e [\nabla(v-I_{\rm M}v)]_e\ds=0\quad\text{ for all}\; e\in\mathcal{E},
\qquad \int_K D^2(v-I_{\rm M}v)\dx=0\quad\text{ for all}\; K\in\mathcal{T}.
\end{align*}
Moreover, for $0\leq\alpha\leq1$ and all $v\in H^{2+\alpha}(\Omega)$, the following interpolation estimates hold:
    \begin{align*}
        &(a)\, |v-I_{\rm M}v|_{\ell,\T}\lesssim h_{\rm max}^{2+\alpha-\ell}\|v\|_{2+\alpha}\; \text{ for } \ell=0,1,2,\;\quad(b)\,
    \|v-I_{\rm M} v\|_{h} \lesssim
    h_{\rm max}^\alpha \|v\|_{2+\alpha},\\
    &(c)\;\sqrt{\sum_{e\in\E} h_e\|[\partial(v-I_{\rm M}
    v)/\partial n]_e \|_{0,e}^2}+\sqrt{\sum_{e\in\E} h_e\|[\partial(v-I_{\rm M}
    v)/\partial \tau]_e \|_{0,e}^2}\lesssim h_{\rm max}^{1+\alpha}\|v\|_{2+\alpha},\text{ and } \\
    &(d)\;\sqrt{\sum_{e\in\E} \frac{\sigma_{1,e}}{60 h_e}\|[\partial(v-I_{\rm M}
    v)/\partial \tau]_e \|_{0,e}^2}\lesssim h_{\rm max}^{\alpha}\|v\|_{2+\alpha},
    \end{align*}
    where the constants in $\lesssim$ are independent of $h_{\rm max}$.
\end{lemma}

\noindent Let $\rho_h:=I_{\rm M}u-u_h$.  
Since $A$ is symmetric, the dual problem seeks $\zeta\in V$ such that
\begin{equation}\label{dual H1}
    A(\Phi,\zeta)=(-\Delta E_h\rho_h,\Phi)\quad\text{for all }\Phi\in V.
\end{equation}
Equivalently, $\zeta$ solves \eqref{weak formulation} with $f=-\Delta E_h\rho_h\in L^2(\Omega)$ and $g_1=g_2=0$; it is well-posed by the Lax--Milgram lemma. %
Let $\bar\alpha\in(0,1]$ be a regularity index
of \eqref{weak formulation} with $g_1=g_2=0$, that is, there is a constant $C>0$ such that, for every $F\in L^2(\Omega)$, the solution
$\zeta_F\in V$ of $A(\Phi,\zeta_F)=(F,\Phi)$ for all $\Phi\in V$ belongs to $H^{2+\bar\alpha}(\Omega)$ and
$\|\zeta_F\|_{2+\bar\alpha}\le C\|F\|_{-1}$, where
$\|F\|_{-1}:=\sup_{0\ne\phi\in H^1_0(\Omega)}(F,\phi)/\|\phi\|_1$ \cite{BlumRannacher1980}, \cite[Thm.~2.1]{Tami2019}. %
Hence, there is a constant $C_{\rm reg}>0$, depending only on $\Omega$ and $\bar{\alpha}$, such that $\zeta\in V$ belongs to
$H^{2+\bar{\alpha}}(\Omega)$ and %
\begin{equation}\label{dual a priori}
    \|\zeta\|_{2+\bar{\alpha}}\le C_{\rm reg}\|-\Delta E_h\rho_h\|_{-1}.
\end{equation}

\medskip\noindent %
The next lemma is utilized in the
proof of the error estimate in the piecewise $H^1$ norm.
\begin{lemma}[intermediate estimates]\label{h1 auxiliary 2}
Let $u\in\mathcal{A}(g_1)\cap H^{2+\alpha}(\Omega)$ for $0<\alpha\leq 1$, $\zeta\in V\cap H^{2+\bar{\alpha}}(\Omega)$ for $0<\bar{\alpha}\leq 1$, and $u_h\in V_h$ be the solutions of
\eqref{weak formulation}, \eqref{dual H1}, and \eqref{discreteProb}, respectively, and let $f\in L^2(\Omega)$. Set $\gamma:=\alpha+\min\{\alpha,\bar{\alpha}\}$. Then 
$(a)$\;$A(E_h\rho_h,\,\zeta-E_hI_{h} \zeta)\lesssim h_{\max}^{\gamma}\|\zeta\|_{2+\bar{\alpha}}$\; and 
$(b)$\;$A(E_h\rho_h,\,E_hI_{h} \zeta)\lesssim h_{\max}^{2+2\alpha}+h_{\max}^{\gamma}\|\zeta\|_{2+\bar{\alpha}}$. The hidden constants in $\lesssim$ are independent of $h_{\max}.$ %
\end{lemma}
\begin{rem}[Morley interpolant]
The key to showing that $T_1=\mathcal{O}(h_{\rm max}^{\alpha+\bar{\alpha}})$ is \eqref{Morley consequences} in the next proof; it follows from the integral-mean properties of $I_{\rm M}$ in Lemma~\ref{Morley interpolation}. With the interpolation operator $I_h$ of Lemma~\ref{interpolation} it is unclear whether the order $\alpha+\bar{\alpha}$ can be attained. We therefore use the Morley interpolation operator to define $\rho_h$.
\end{rem}

\noindent \textit{Proof of Lemma \ref{h1 auxiliary 2}.$(a)$.} The Cauchy--Schwarz inequality followed by the triangle inequality yields
\begin{align*}
    A(E_h\rho_h,\zeta-E_hI_{h} \zeta)\le |E_h\rho_h|_2|\zeta-E_hI_{h} \zeta|_2\le |E_h\rho_h|_2\big(|\zeta-I_{h} \zeta|_{2,\T}+|(1-E_h) I_{h} \zeta|_{2,\T}\big).
\end{align*}
Theorem \ref{enrichmentdG} shows $|E_h\rho_h|_2\lesssim \|\rho_h\|_h$ and  Lemma \ref{enrichment}.$a$ (with $w=\zeta$) shows $|(1-E_h) I_{h} \zeta|_{2,\T}\lesssim |I_h\zeta-\zeta|_{J}$. This results in  
$A(E_h\rho_h,\zeta-E_hI_{h} \zeta)\lesssim \|\rho_h\|_h\|I_h\zeta-\zeta\|_h$.
An application of the triangle inequality,  Lemma \ref{Morley interpolation}, and Theorem \ref{order of convergence} shows
\begin{align}
\|\rho_h\|_h\le\|u-I_{\rm M}u\|_h+\|u-u_h\|_h&\lesssim h_{\max}^\alpha \|u\|_{2+\alpha}. \label{rho h bound}
\end{align}
Lemma \ref{interpolation}.$a$ and \eqref{rho h bound} conclude the proof. \qed %

\noindent \textit{Proof of Lemma \ref{h1 auxiliary 2}.$(b)$.}
    Recall that $\rho_h= I_{\rm M} u-u_h$. Since $E_h\rho_h,\,E_hI_{h} \zeta\in V$, all jump terms vanish, and therefore $A(E_h\rho_h,E_hI_{h} \zeta)=A_h(E_h\rho_h,E_hI_{h} \zeta)$. Elementary manipulations result in
\begin{align*}
    A&(E_h \rho_h, E_h I_{h} \zeta)=A_h( \rho_h, I_{h} \zeta ) + A_h( E_h \rho_h -\rho_h, I_{h} \zeta) -A_h( E_h\rho_h, I_{h} \zeta - E_h I_{h} \zeta).
\end{align*}    
Since $I_{h} \zeta\in V_h$, \eqref{discreteProb} yields $A_{{h}}(u_{h},I_{h} \zeta)=L_{h}(I_{h} \zeta)$. A rearrangement of terms yields 
\begin{align}\label{B2 identity}
    A&(E_h \rho_h, E_h I_{h} \zeta)= \big(A_h( I_{\rm M}u, E_h I_{h} \zeta )-L_{h}(E_h I_{h} \zeta)\big)+\big(A_h( I_{\rm M}u, (1-E_h)I_{h} \zeta ) -L_{h}((1-E_h)I_{h} \zeta)\big)\notag\\
    &\qquad + A_h( E_h \rho_h -\rho_h, I_{h} \zeta) -A_h( E_h\rho_h, (1-E_h)I_{h} \zeta)=:T_1+T_2+T_3-T_4.
\end{align}
We now control the terms $T_1,\dots,T_4$.

\smallskip\noindent {\it Step 1} (bound of $T_1$). %
Since $E_hI_{h} \zeta \in V$, the terms involving jumps of $E_hI_{h}\zeta$ vanish and hence  $J(I_{\rm M}u, E_h I_{h} \zeta)=0=J_\sigma(I_{\rm M}u, E_h I_{h} \zeta)$. Moreover, $A(u, E_hI_{h} \zeta)=L(E_h I_{h} \zeta)$ holds and leads to
\begin{align*}
    T_1&:=A_h(I_{\rm M}u, E_h I_{h} \zeta ) -L_{h}(E_h I_{h} \zeta)=a_{\pw}(I_{\rm M}u-u, E_h I_{h} \zeta)-J(E_h I_{h} \zeta, I_{\rm M}u-u).
\end{align*}
Since $D^2(I_{h} \zeta)$ is piecewise constant, Lemma \ref{Morley interpolation} yields 
\begin{align}\label{Morley consequences}
    a_{\pw}(I_{\rm M}u-u, I_{h} \zeta)&=\sum_{K\in\T}D^2(I_{h} \zeta)|_K:\int_{K}D^2(I_{\rm M}u-u)\dx=0,\quad
    J( I_{h} \zeta, I_{\rm M}u-u)=0.
\end{align}
Addition of these zero terms in the above displayed identity for $T_1$, Remark \ref{bdd apw and Jsigma general}, and the definition of $\|\bullet\|_h$ from \eqref{energy norm} result in
\begin{align*}
    T_1&=a_{\pw}(I_{\rm M}u-u, (E_h -1) I_{h} \zeta)-J((E_h -1) I_{h} \zeta, I_{\rm M}u-u)\lesssim |(E_h -1) I_{h} \zeta|_{2,\T}\|I_{\rm M}u-u\|_{h}
\end{align*}
Lemma \ref{Morley interpolation}, Lemma \ref{enrichment}.$a$ (with $w= \zeta$), and Lemma \ref{interpolation}.$b$ yield $T_1\lesssim h_{\rm max}^{\alpha+\bar{\alpha}}\|u\|_{2+\alpha}\|\zeta\|_{2+\bar{\alpha}}$.

\smallskip\noindent {\it Step 2} (bound of $T_2$). It follows from the proof of \eqref{consistency error} that 
\begin{align*}
    T_2:=A_h(I_{\rm M}u,\,(1-E_h)I_{h} \zeta)-L_h((1-E_h)I_{h} \zeta)&\lesssim \big(\|u-I_{\rm M}u\|_h+\osc_2(f)+\osc_2(g_2)\big)|I_h\zeta|_{J}.
\end{align*}
$\osc_2(f)$ and $\osc_2(g_2)$ are of the order $\mathcal{O}(h_{\max}^{\alpha})$ \cite[Remark 4.5]{C0IP-Gudi-Brenner}. Moreover, since $\zeta\in V$,  $|I_h\zeta|_{J}=|I_h\zeta-\zeta|_{J}\lesssim h_{\max}^{\bar{\alpha}}\|\zeta\|_{2+\bar{\alpha}}$ with Lemma \ref{interpolation}.$b$ in the last step. This and Lemma \ref{Morley interpolation} yield $T_2\lesssim h_{\max}^{\alpha+\bar{\alpha}}\|\zeta\|_{2+\bar{\alpha}}$.

\smallskip\noindent {\it Step 3} (bound of $T_3$). Set $F_h:=-\Delta E_h\rho_h$. Since $A_h$ is symmetric, \eqref{dual H1} implies that $\zeta$ solves\eqref{weak formulation} with $(f,g_1,g_2)$ replaced by $(F_h,0,0)$. Hence
\begin{equation}\label{eq:split-b}
T_3:=A_h(E_h\rho_h-\rho_h,I_h\zeta)=\bigl[(F_h,\rho_h-E_h\rho_h)-A_h(I_h\zeta,\rho_h-E_h\rho_h)\bigr]+(F_h,E_h\rho_h-\rho_h).
\end{equation}
The bracket is the consistency term of the dual problem: it is \eqref{consistency error} discussed in the proof of Theorem~\ref{abstract_estimate} with $(u,f,g_1,g_2)$ replaced by $(\zeta,F_h,0,0)$. Hence, \eqref{consistency error} yields
\begin{align*}
    (F_h,\rho_h-E_h\rho_h)-A_h(I_h\zeta,\rho_h-E_h\rho_h)&\lesssim \big(\|\zeta-I_h\zeta\|_h+\osc_2(F_h)\big)\|\rho_h\|_h\\
    &\lesssim h_{\max}^{\alpha}\big(h_{\max}^{\bar{\alpha}}\|\zeta\|_{2+\bar{\alpha}}+\osc_2(F_h)\big)
\end{align*}
with Lemma \ref{interpolation}.$b$ and \eqref{rho h bound} in the last step. Since $\Delta\rho_h|_K\in P_{0}(K)$ for every $K\in\T$, the definition of $\mathrm{Osc}_2$ leads to %
\begin{align*}
\mathrm{Osc}_2(F_h)&\le h_{\max}^{2}\|\Delta E_h\rho_h-\Delta\rho_h\|_0\le\sqrt2\,h_{\max}^{2}\,|E_h\rho_h-\rho_h|_{2,\T}\lesssim h_{\max}^{2}\|\rho_h\|_{h}\lesssim h_{\max}^{2+\alpha}
\end{align*}
with Theorem \ref{enrichmentdG} and \eqref{rho h bound} in the last step.
 The last two displayed inequalities yield
\begin{align*}
    (F_h,\rho_h-E_h\rho_h)-A_h(I_h\zeta,\rho_h-E_h\rho_h)%
    \lesssim h_{\max}^{2+2\alpha}+h_{\max}^{\gamma}\|\zeta\|_{2+\bar{\alpha}}
\end{align*}
with $h_{\max}^{\alpha+\bar{\alpha}}\leq h_{\max}^{\gamma}$ in the last step.
For the second term in \eqref{eq:split-b}, the triangle inequality and Theorem \ref{enrichmentdG} yield $\|F_h\|_0\le\sqrt2\,|E_h\rho_h|_2\lesssim\|\rho_h\|_h$ and $\|E_h\rho_h-\rho_h\|_0\lesssim h_{\max}^{2}\|\rho_h\|_h$. This and \eqref{rho h bound} result in $(F_h,E_h\rho_h-\rho_h)\lesssim h_{\max}^{2}\|\rho_h\|_h^{2}\lesssim h_{\max}^{2+2\alpha}$. This and the above displayed inequality in \eqref{eq:split-b} show $T_3\lesssim h_{\max}^{2+2\alpha}+h_{\max}^{\gamma}\|\zeta\|_{2+\bar{\alpha}}$.

\smallskip\noindent {\it Step 4} (bound of $T_4$). Since $E_h\rho_h\in V$, $J((1-E_h)I_{h} \zeta , E_h \rho_h )=0=J_\sigma((1-E_h)I_{h} \zeta, E_h \rho_h)$ holds. This, the Cauchy--Schwarz inequality, and Remark \ref{bdd apw and Jsigma general} lead to
\begin{align*}
    T_4:=A_h( E_h\rho_h, (1-E_h)&I_{h} \zeta)=a_{\pw}( E_h\rho_h, (1-E_h)I_{h} \zeta)-J( E_h\rho_h, (1-E_h)I_{h} \zeta)\\
    &\lesssim |E_h\rho_h|_{2,\T} \big(|(1-E_h)I_{h} \zeta|_{2,\T} +|(1-E_h)I_{h} \zeta|_{J}\big)\lesssim \|\rho_h\|_h \|I_h\zeta-\zeta\|_h
\end{align*}
with Theorem \ref{enrichmentdG} and Lemma \ref{enrichment}.$a$ (with $w= \zeta$) in the last step. In view of \eqref{rho h bound} and Lemma \ref{interpolation}.$b$ we obtain
$T_4\lesssim h_{\rm max}^{\alpha+\bar{\alpha}}\|\zeta\|_{2+\bar{\alpha}}\lesssim h_{\rm max}^{\gamma}\|\zeta\|_{2+\bar{\alpha}}$. A combination of the estimates for $T_1$--$T_4$ in \eqref{B2 identity} concludes the proof. \qed

\begin{theorem}[$H^1$ error estimate for $k=2$]\label{h1 estimate}
Let the hypotheses of Lemma \ref{h1 auxiliary 2} hold. Then $ \|u - u_h\|_{1,\T} \lesssim h_{\rm max}^{\gamma}$, 
where the constant in $\lesssim$ is independent of $h_{\max}$.
\end{theorem}
\noindent\textit{Proof.} %
  Recall that $\rho_h= I_{\rm M} u-u_h$. The triangle inequality yields
    \begin{align}\label{H1 first}
        \|u-u_h\|_{1,\T}
        &\leq \|u-I_{\rm M}u\|_{1,\T}+\|\rho_h-E_h \rho_h\|_{1,\T}+\|E_h\rho_h\|_{1,\T}.
    \end{align}
    Lemmas \ref{Morley interpolation} and  \ref{enrichment} followed by \eqref{rho h bound} result in
    \begin{align}\label{H1 second}
         \|u-I_{\rm M}u\|_{1,\T}+\|\rho_h-E_h \rho_h\|_{1,\T}\lesssim h_{\max}\big(h_{\max}^{\alpha}+\|\rho_h\|_h\big)\lesssim h_{\max}^{1+\alpha}\lesssim h_{\max}^{\gamma}.
    \end{align}
    Since $E_h\rho_h\in V$, $\|E_h\rho_h\|_{1,\T}\lesssim |E_h\rho_h|_{1,\T}$. This, and the choice $\Phi=E_h \rho_h$ in the dual problem \eqref{dual H1}, leads to
    \begin{align*}%
      \|E_h\rho_h\|_{1,\T}^2\lesssim (\nabla E_h \rho_h, \nabla E_h \rho_h) &= (-\Delta E_h \rho_h, E_h \rho_h) = A(E_h \rho_h, \zeta)\notag\\
      &=A(E_h \rho_h, \zeta-E_h I_{h} \zeta) + A(E_h \rho_h, E_h I_{h} \zeta).
    \end{align*}
It follows from Lemma \ref{h1 auxiliary 2} that
\begin{align*}%
    \|E_h\rho_h\|_{1,\T}^2\lesssim h_{\max}^{2+2\alpha}+h_{\max}^{\gamma}\|\zeta\|_{2+\bar{\alpha}}\lesssim h_{\max}^{2+2\alpha}+h_{\max}^{\gamma}\|E_h\rho_h\|_{1,\T}  
\end{align*} 
with \eqref{dual a priori} in the last step.  %
An application of the Young's inequality yields  $\|E_h\rho_h\|_{1,\mathcal{T}}\lesssim h_{\max}^{\gamma}$.
This and \eqref{H1 second} utilized in \eqref{H1 first} conclude the proof. \qed

\begin{rem}\label{rem: L2 P2}
    The convergence rates in the $L^2$ norm are suboptimal for $k=2$, consistent with the behaviour observed in the case clamped boundary conditions and confirmed numerically for the simply-supported boundary conditions. Hence the estimate $\|u-u_h\|_0\lesssim h_{\max}^{\gamma}$ follows from Theorem \ref{h1 estimate}.
\end{rem}
\subsection[Lower-order estimate for higher oeder polynomials]{Lower-order estimate for $k\geq 3$}
This subsection establishes error estimates in the $L^2$ norm and $H^1$ seminorm for $V_h=P_k(\T),\;k\geq 3$. Some consequences of the interpolation estimates from Lemma \ref{interpolation} needed for the lower-order error estimates are established in the next lemma.
\begin{lemma}[consequences of Lemma \ref{interpolation}]\label{interpolation consequences}
For $k\geq 3$ and $v\in H^{k+1}(\Omega)$, $I_{h}:H^{k+1}(\Omega)\to P_k(\T)$ from Lemma \ref{interpolation} satisfies
 \begin{align*}
    &(a)\;{\sum_{e\in\Eint} h_e \|\{\partial^2 (v-I_{h} v)/\partial {n}^2\}_e\|_{0,e}^2},\;{\sum_{e\in\E} h_e \|\{\partial^2 (v-I_{h} v)/\partial {n}\partial \tau\}_e\|_{0,e}^2}\lesssim h_{\rm max}^{2k-2}\|v\|_{k+1}^2 \; \text{ and }\\
    &(b)\;
    {\sum_{e\in\E} h_e^{3}\|[\partial \Delta (v-I_{h}v)/\partial {n}]_e\|_{0,e}^2} \lesssim h_{\rm max}^{2k-2}\|v\|_{k+1}^2,\; 
    {\sum_{e\in\E} h_e^{3} \|\{\partial \Delta (v-I_{h}v)/\partial {n}\}_e\|_{0,e}^2}\lesssim h_{\rm max}^{2k-2}\|v\|_{k+1}^2.
    \end{align*}
\end{lemma}

 \noindent{\it Proof of $(a)$}. For triangles $K_{\pm}$ sharing an interior edge $e\in \Eint$, and for a triangle $K$ with boundary edge $e\in \Ebdry $, 
    the definition of average and Lemmas \ref{trace}.$a$ and \ref{interpolation}.$a$ reveal
\begin{align*}
    \sum_{e\in\E} h_e\|\{\partial^2(v-I_{h}
    v)/\partial n^2\}_e \|_{0,e}^2&\lesssim \sum_{e\in\E}h_e \sum_{K\in K_\pm}\big(h_K|D^2(v-I_{h}v)|_{1,K}^2+h_K^{-1}\|D^2(v-I_{h}v)\|_{0,K}^2\big)\\
    &\lesssim h_{\rm max}^{2k-2} \|v\|_{k+1}^2,
\end{align*}
where the constant in $\lesssim$ in the first (resp. second) instance above depends on  $C_{\ctr}$ (resp. $C_{\ctr}$ and $\cint$). %

\noindent{\it Proof of $(b)$}. Similar to the proof of $(a)$, Lemmas \ref{trace}.$a$ and \ref{interpolation}.$a$  yield
\begin{align*}
    \sum_{e\in\E}h_e^3\|[\partial \Delta (v-I_{h}v)/\partial {n}]_e\|_{0,e}^2&\lesssim \sum_{e\in\E} h_e^3\sum_{K\in K_\pm}\big(h_K|D^3(v-I_{h}v)|_{1,K}^2+h_K^{-1}\|D^3(v-I_{h}v)\|_{0,K}^2\big)\\
    &\lesssim h_{\rm max}^{2k-2} \|v\|_{k+1}^2. 
\end{align*}
The estimate for the second part of $(b)$ follows similarly and is skipped for the sake of brevity. \qed

\medskip\noindent Consider the dual problem that corresponds to \eqref{pde}--\eqref{boundary}: find $\phi\in  V$ such that

\begin{align}\label{pde dual}
A(\phi,v)&=(I_h u-u_h,v)\text{ for all } v\in V.%
\end{align}
For $k\ge3$, the $L^2$ estimate uses full regularity of the dual problem: for every $F\in L^2(\Omega)$, the solution $\phi\in V$ of $A(\phi,v)=(F,v)$ for all $v\in V$ belongs to $H^4(\Omega)$ and $\|\phi\|_4\lesssim \|F\|_0$. In particular, for $F=I_h u-u_h$, 
\begin{align}\label{dual solution bound}
\|\phi\|_4\lesssim \|\Delta^2 \phi\|_{0}=\|I_h u-u_h\|_{0}.%
\end{align}
This is an assumption on $\Omega$; it is independent of $u\in H^4(\Omega)$, which is used only for consistency.
\begin{theorem}[$L^2$ error estimate for $k\geq 3$]\label{L2 estimate}
    Let $u \in \mathcal{A}(g_1)\cap H^{k+1}(\Omega)$ for some integer $k \geq 3$, $u_h \in V_h$, and $\phi\in H^4(\Omega)\cap H^1_0(\Omega)$ be the solutions of 
\eqref{weak formulation}, \eqref{discreteProb}, and \eqref{pde dual}, respectively. %
Then $ \|u - u_h\|_{0} \lesssim h_{\rm max}^{k+1}\|u\|_{k+1}$, where the constant in $\lesssim$ is independent of the mesh discretization parameter.
\end{theorem}

\begin{proof}%

    Since $\phi\in H^4(\Omega)$ is a solution of \eqref{pde dual}, it solves the discrete problem as well and hence
\begin{align}\label{L2 1}
     \|I_h u-u_h\|_{0}^2&=A_h(\phi, I_h u-u_h)=A_h(\phi-I_h \phi, u-u_h)-A_h(\phi, u-I_h u)=:T_1-T_2%
\end{align}
with a use of $A_h( u-u_h,I_h \phi)=0$ and the symmetry of $A(\bullet,\bullet)$ in the last step. We now estimate the terms $T_1$ and $T_2$.

\noindent\textit{Estimate of $T_1$.}  Remark \ref{bdd apw and Jsigma general} with Lemma \ref{interpolation}.$b$ and Theorem \ref{order of convergence} shows that the terms $a_{\pw}( u -u_h, \phi - I_h \phi)$ and $J_{\sigma}( u -u_h, \phi - I_h \phi)$ are bounded by a constant times $ h_{\rm max}^{k+1}\|u\|_{k+1}\|\phi\|_{4}$.
    Consider the split $J( u -u_h, \phi - I_h \phi)=J( u -I_h u, \phi - I_h \phi)+J(\rho_h, \phi - I_h \phi)$. The definition of $J(\bullet, \bullet)$ from \eqref{bilinear definition}, the Cauchy--Schwarz inequality %
and Lemmas \ref{interpolation consequences}.$a, b$ and \ref{interpolation}.$b$ yield
\begin{align}\label{J interpolation bound}
    &J(u -I_h u, \phi - I_h \phi)%
    \leq \sqrt{ \sum_{e\in\E}h_e\|\{\partial^2 (u-I_{h}u)/\partial {n}\partial\tau\}_e \|_{0,e}^2}\sqrt{\sum_{e\in\E}h_e^{-1}\| [\partial (\phi-I_h \phi)/\partial {\tau}]_e\|_{0,e}^2}\notag\\
    &+\sqrt{ \sum_{e\in\E}h_e^3\|\{\partial\Delta (u-I_{h}u)/\partial {n}\}_e \|_{0,e}^2}\sqrt{\sum_{e\in\E}h_e^{-3}\| [ (\phi-I_h \phi)]_e\|_{0,e}^2}\notag\\
    &+\sqrt{ \sum_{e\in\Eint} h_e \|\{\partial^2 (u-I_{h}u)/\partial {n}^2\}_e \|_{0,e}^2}\sqrt{\sum_{e\in\Eint} h_e^{-1} \| [\partial (\phi-I_h \phi)/\partial {n}]_e\|_{0,e}^2}\lesssim h_{\rm max}^{k+1}\|u\|_{k+1}\|\phi\|_{4}.
\end{align}
Remark \ref{bdd apw and Jsigma general} leads to $J( \rho_h, \phi - I_h \phi)\lesssim \|\rho_h\|_h\|\phi-I_h \phi\|_h\lesssim h_{\rm max}^{k+1}\|u\|_{k+1}\|\phi\|_{4}$
with \eqref{rho h bound} and Lemma \ref{interpolation}.$b$ in the last step. 
This and \eqref{J interpolation bound} yield
\begin{align}\label{J interpolation bound P3}
    J( u -u_h, \phi - I_h \phi)\lesssim h_{\rm max}^{k+1}\|u\|_{k+1}\|\phi\|_{4}.
\end{align}
The bound $J( \phi - I_h \phi, u -u_h)\lesssim h_{\rm max}^{k+1}\|u\|_{k+1}\|\phi\|_{4}$ is obtained by the Cauchy--Schwarz inequality followed by Lemma \ref{interpolation consequences}.$a,b$ and Theorem \ref{order of convergence}. The details are skipped for the sake of brevity. 
This, \eqref{J interpolation bound P3}, and the definition of $A_h(\bullet, \bullet)$ yield $$ T_1:=A_h(\phi - I_h \phi,u -u_h ) \lesssim h_{\rm max}^{k+1}\|u\|_{k+1}\|\phi\|_{4}. $$

\noindent\textit{Estimate of $T_2$.} The identities $[\phi]_e=0$ for all $e\in \E$ and $[\partial \phi/\partial n]_e=0$ for all $e\in \Eint$ imply $J(I_h u-u,\phi)=0=J_{\sigma}(I_h u-u,\phi)$. This and the definition of the bilinear form $A_h(\bullet,\bullet)$ yield
    \begin{align*}
        T_2:=A_h(\phi, u-I_h u)&= \sum\limits_{K\in\T}\int _{K} D^2 \phi: D^2 (u-I_h u) \dx-J(\phi,u-I_h u).
    \end{align*}
    Two successive integrations by parts combined with the boundary condition $\partial^2 \phi/\partial n^2=0$ on $\partial\Omega$ (which holds pointwise almost everywhere for $\phi\in H^4(\Omega)$) result in
    \begin{align*}
    \sum\limits_{K\in\T}\int _{K} D^2 \phi: D^2 (u-I_h u) \dx=\sum\limits_{K\in\T}\int _{K} (\nabla\cdot\nabla\cdot D^2 \phi) (u-I_h u) \dx +J(\phi,u-I_h u)%
    \end{align*}
The above two displayed identities, the Cauchy--Schwarz inequality, and \eqref{dual solution bound} yield
\begin{align*}
    A_h(\phi, u-I_h u)\lesssim \|\phi\|_4\|u-I_h u\|_{0}\lesssim \|I_h u-u_h\|_{0}\|u-I_h u\|_{0}.
\end{align*}
Lemma \ref{interpolation}.$a$ with $l=0$ concludes $T_2\lesssim h_{\max}^{k+1}\|u\|_{k+1}\|I_h u-u_h\|_{0}$.
\noindent The estimates of $T_1$ and $T_2$ utilized in \eqref{L2 1} yield
\begin{align*}
    \|I_h u-u_h\|_{0}^2\lesssim  h_{\rm max}^{k+1}\|u\|_{k+1}\big(\|\phi\|_{4}+ \|I_h u-u_h\|_{0}\big)\lesssim  h_{\rm max}^{k+1}\|u\|_{k+1}\|I_h u-u_h\|_{0}
\end{align*}
with \eqref{dual solution bound} in the last step. 
A combination with the triangle inequality and Lemma \ref{interpolation}.$a$ (with $l=0$) show
    $\|u-u_h\|_{0}\leq \|u-I_h u\|_{0}+\|I_h u-u_h\|_{0}\lesssim  h_{\rm max}^{k+1}\|u\|_{k+1}. $

\end{proof}

\begin{lemma}[auxiliary result for $H^1$ estimate]\label{discrete interpolation}
    For all $w_h\in P_k(\T)$, $|w_h|_{1,\T}^2\lesssim \big(\|w_h\|_0+h_{\rm max}^2\|w_h\|_h\big)\|w_h\|_h,$
    where the constant depends only on $k$, the shape regularity of $\T$, and the penalty parameters.
\end{lemma}
\noindent\textit{Proof.}
Integration by parts followed by writing boundary integrals as jumps and averages over the edges yields
\begin{align}
    |w_h|_{1,\T}^2&=\sum_{K\in\T}\int_{K}\nabla w_h\cdot\nabla w_h\dx = - \sum_{K\in\T}\int_{K}(\Delta w_h )w_h\dx+\sum_{K\in\T}\int_{\partial K}(\partial w_h/\partial n_K) w_h\ds\notag\\
    &= - \sum_{K\in\T}\int_{K}(\Delta w_h )w_h\dx+\sum_{e\in\E}\int_e\{\partial w_h/\partial n\}_e[w_h]_e\ds+\sum_{e\in\Eint}\int_e[\partial w_h/\partial n]_e\{w_h\}_e\ds\notag.
\end{align}
The Cauchy--Schwarz inequality leads to
\begin{align}\label{H1 regular auxiliary}
    |w_h|_{1,\T}^2&\lesssim \sqrt{\sum_{K\in\T}\|\Delta w_h\|_{0,K}^2}\,\|w_h\|_{0}+\sqrt{\sum_{e\in\E}h_e^3\|\{\partial w_h/\partial n\}_e\|_{0,e}^2}\sqrt{\sum_{e\in\E}{h_e^{-3}}\|[w_h]_e\|_{0,e}^2}\notag\\
    &\qquad+\sqrt{\sum_{e\in\Eint}{h_e^{-1}}\|[\partial w_h/\partial n]_e\|_{0,e}^2}\sqrt{\sum_{e\in\Eint}h_e\|\{w_h\}_e\|_{0,e}^2}=:T_1+T_2+T_3.
\end{align}
 Since $|\Delta v|^2\le 2|D^2v|^2$ in two dimensions, 
 \begin{align*}
     T_1:=\sqrt{\sum_{K\in\T}\|\Delta w_h\|_{0,K}^2}\,\|w_h\|_{0}\le\sqrt2\,|w_h|_{2,\T}\|w_h\|_0\,\lesssim\|w_h\|_h\|w_h\|_0
 \end{align*}
 For $e=\partial K_+\cap\partial K_-$, Lemma \ref{trace}.$b$ shows $h_e^3\|\{\partial w_h/\partial n\}_e\|_{0,e}^2\lesssim h_{K_+}^2|w_h|_{1,K_+}^2+h_{K_-}^2|w_h|_{1,K_-}^2.$
 Similarly, $h_e^3\|\{\partial w_h/\partial n\}_e\|_{0,e}^2\lesssim h_K^2|w_h|_{1,K}^2$ for $e=\partial K\cap \partial\Omega$. This and \eqref{energy norm} result in
\begin{align*}
    T_2&:=\sqrt{\sum_{e\in\E}h_e^3\|\{\partial w_h/\partial n\}_e\|_{0,e}^2}\sqrt{\sum_{e\in\E}{h_e^{-3}}\|[w_h]_e\|_{0,e}^2}\lesssim h_{\max} |w_h|_{1,\T}\|w_h\|_{h}.
\end{align*}
The definition of the energy norm \eqref{energy norm} for the first term of $T_3$ and Lemma \ref{trace}.$b$ for the second term of $T_3$ show
\begin{align*}
    T_3&:=\sqrt{\sum_{e\in\Eint}{h_e^{-1}}\|[\partial w_h/\partial n]_e\|_{0,e}^2}\sqrt{\sum_{e\in\Eint}h_e\|\{w_h\}_e\|_{0,e}^2}\lesssim \|w_h\|_{h}\|w_h\|_{0}.
\end{align*}
A combination of the estimates for $T_1$--$T_3$ in \eqref{H1 regular auxiliary} shows $|w_h|_{1,\T}^2\leq C_0\big(\|w_h\|_{0}+h_{\rm max}\,|w_h|_{1,\T}\big)\|w_h\|_{h}$ for some $C_0>0$. Young's inequality implies
    \[
        |w_h|_{1,\T}^2\le C_0\|w_h\|_0\|w_h\|_h+\tfrac12|w_h|_{1,\T}^2+\tfrac12C_0^2h_{\rm max}^2\|w_h\|_h^2,
    \]
    that is, $|w_h|_{1,\T}^2\lesssim \big(\|w_h\|_0+h_{\rm max}^2\|w_h\|_h\big)\|w_h\|_h.$ This concludes the proof. \qed
    
\begin{theorem}[$H^1$ error estimate for $k\ge3$]\label{H1 smooth}
Let the hypotheses of Theorem \ref{L2 estimate} hold. Then $\|u-u_h\|_{1,\T}\lesssim h_{\rm max}^{k}$, where the constant in $\lesssim$ is independent of $h_{\max}$.
\end{theorem}
\begin{proof}
Lemma \ref{discrete interpolation} (with $w_h=I_hu-u_h$) yields
\begin{align*}
    |I_hu-u_h|_{1,\T}^2&\lesssim \big(\|I_hu-u_h\|_{0}+h_{\rm max}^2\|I_hu-u_h\|_{h}\big)\|I_hu-u_h\|_{h}.%
\end{align*}
The triangle inequality followed by Lemma \ref{interpolation}.$a$ (resp. Lemma \ref{interpolation}.$b$) and Theorem \ref{L2 estimate} (resp. Theorem \ref{order of convergence} ) leads to
\begin{align*}
    \|I_hu-u_h\|_{0}\leq \|I_hu-u\|_{0}+\|u-u_h\|_{0}\lesssim h_{\max}^{k+1}.\\
     \|I_hu-u_h\|_{h}\leq \|I_hu-u\|_{h}+\|u-u_h\|_{h}\lesssim h_{\max}^{k-1}.
\end{align*}
A combination of the last three displayed inequalities yields $|I_hu-u_h|_{1,\T}\lesssim h_{\max}^{k}$. This, a triangle inequality, and Lemma \ref{interpolation}.$a$, results in $|u-u_h|_{1,\T}\le|u-I_hu|_{1,\T}+|I_hu-u_h|_{1,\T}\lesssim h_{\max}^{k}$. This and Theorem \ref{L2 estimate} complete the proof.
\end{proof}

\section{$C^0$IP method}\label{sec: c0ip}
This section is devoted to the $C^0$IP discretization of \eqref{pde}--\eqref{boundary}, the stability of the associated bilinear form $A_{\ip}(\bullet,\bullet)$, and the derivation of a quasi-best approximation result up to data oscillation terms.

\subsection{Discrete formulation and its well-posedness}
\noindent For the $C^0$IP method, we denote by $I_h\colon H^2(\Omega)\to V_h\cap H^1(\Omega)$, the Lagrange
interpolation operator, whose approximation properties are given in Lemma~\ref{interpolation} (see also \cite[Cor. 19.8]{Ern-Guermond}). The discrete test space and the discrete admissible set are defined, respectively, by
\begin{align*}
    S^k_0(\T):= V_h\cap H^1_0(\Omega)\quad   \text{and}\quad  S^k_{g_1}(\mathcal{T}):= \{v_h\in V_h\cap H^1(\Omega):v_h=I_h^\partial g_1\text{ on }\partial\Omega\},
\end{align*}
where $I_h^\partial$ is the piecewise degree-$k$ Lagrange interpolation operator. For $\omega>1$, the local penalty parameter $\sigma_{\ip,e}$ is defined by
\begin{align}\label{def_penaltypara_CG}
    \sigma_{\ip,e}:=\frac{3}{8}\omega k(k-1) h_e^2\big(|K_+|^{-1}+|K_-|^{-1}\big) \text{ for all } e=\partial K_+\cap \partial K_-\in \Eint.
\end{align}

\medskip\noindent
The $C^0$IP formulation that corresponds to \eqref{pde}--\eqref{boundary} seeks $u_{\rm IP}\in S^k_{g_1}(\T)$ such that
\begin{align}\label{discrete Prob c0ip}
  A_{\rm IP}(u_{\rm IP},v_{h}) =L_{\rm IP}(v_{h}) \;\;\text{ for all } v_h\in S^k_0(\T),
\end{align} 
where for all $w_h, v_h\in S^k_0(\T)+S^k_{g_1}(\T)$,
\begin{align*}
  &  A_{\ip}(w_{h},v_{h}):= a_{\pw}(w_{h},v_{h})-J_{\ip}(w_{h},v_{h})-J_{\ip}(v_{h},w_{h})+J_{\ip,\sigma}(w_{h},v_{h})\\
   &  a_{\pw}(w_{h},v_{h}):=\sum\limits_{K\in\T}\int _{K} D^2 w_{h}: D^2 v_{h} \dx,\;
    J_{\ip}(w_{h},v_{h}):=\sum_{e\in\Eint} \int_{e}\left\{ {\partial^2 w_{h}}/{\partial {n}^2} \right\}_e \left[{\partial v_{h}}/{\partial {n}}\right]_e\ds,\\
    &J_{\ip,\sigma}(w_{h},v_{h}):=\sum_{{e}\in\Eint} \frac{\sigma_{\ip,e}}{h_{e}}\int_{e} \left[{\partial w_{h}}/{\partial n}\right]_{e}\left[{\partial v_{h}}/{\partial n}\right]_{e}\ds, \text{and}\\
   & {L}_{\ip}(v_{h}):=\int_{\Omega}f v_h\dx+\sum_{e\in\Ebdry} \int_{e} g_2({\partial v_h}/{\partial {n}})\ds.
\end{align*}
For $v\in H^2(\T)$, define the mesh dependent energy norm by $\|v\|_{\rm IP}^2:=\sum\limits_{K\in\T}|v|_{2,K}^2+\sum\limits_{e\in\Eint}\frac{\sigma_{\ip,e}}{ h_e }\left\|\left[{\partial v}/{\partial {n}}\right]_e \right\|_{0,e}^2$.

\begin{rem}[nonhomogeneous Dirichlet boundary data]\label{nonhom boundary}
    Let $u_{\ip}^{g_1}\in S^k_{g_1}(\T)$ be any lifting of the boundary data satisfying $u_{\ip}^{g_1}=I_h^\partial g_1$ on $\partial\Omega$. Let $u_{\ip}^0\in S^k_0(\T)$ be such that
    \begin{align}\label{homogeneous solution}
  A_{\ip}(u_{\rm IP}^0,v_{h}) =L_{\rm IP}(v_{h})-A_{\rm IP}(u_{\ip}^{g_1},v_{h}) \;\;\text{ for all } v_h\in S^k_0(\T).
\end{align}
Then $u_{\ip}=u_{\ip}^{0}+u_{\ip}^{g_1}\in S^k_{g_1}(\T)$ solves \eqref{discrete Prob c0ip}. Uniqueness is a consequence of the rank-nullity theorem. Therefore, it is enough to prove the boundedness and coercivity of the bilinear form $A_{{\ip}}(\bullet, \bullet)$ on the Hilbert space $S^k_0(\T)$.
\end{rem}

\begin{lemma}[boundedness and coercivity of $A_{{\ip}}(\bullet, \bullet)$]\label{bddA c0ip}
Let $\omega>1$. %
(a) For all  $w_h, v_h \in S^k_0(\T)$, 
$|A_{{\ip}}(w_{h},v_{h})|\leq 2\|w_{h}\|_{{\ip}} \|v_{h}\|_{{\ip}}  $. (b) For all $v_h\in S^k_0(\T)$, %
$A_{\ip}(v_h,v_h)\geq (1-\sqrt{1/\omega})\|v_h\|_{\ip}^2 .$

\end{lemma}
\begin{proof}[Sketch of the proof]
The proof is similar to the proofs of Lemmas \ref{bddA} and \ref{coercivity of Ah}. In the absence of the value jump coupling term $\sum\limits_{e\in \E}\int_e  \left\{{\partial \Delta w_h}/{\partial {n}} \right\}_e  \left[v_h\right]_e \ds $ and the tangential derivative coupling term $\sum\limits_{e\in \E}\int_e  \left\{{\partial^2 w_h}/{\partial {n}\partial\tau} \right\}_e  \left[{\partial v_h}/{\partial \tau}\right]_e \ds $ in the bilinear form $J_{\ip}(w_h,v_h)$, arguments verbatim to those used in the derivation of \eqref{equn:bdd4} for $J(w_h, v_h)$ yield $J_{\ip}(w_h,v_h) \leq \frac{1}{\sqrt{\omega\epsilon}}|w_{h}|_{2,\T}\sqrt{J_{\ip,\sigma}(v_h,v_h) }$ for all $\epsilon>0$ and for all $w_h, v_h\in S^k_0(\T)$. The rest of the proof is skipped because it follows analogous to the proofs of Lemmas \ref{bddA} and \ref{coercivity of Ah}.%
\end{proof}

\subsection{Error estimates}
In this section, optimal convergence rates in the energy norm $\|\bullet\|_{\ip}$ are established for the $C^0$IP method.
\begin{lemma}[quasi-best approximation up to oscillations]\label{abstract_estimate_c0ip}
    Let $u\in \mathcal{A}({g_1})\cap H^{2+\alpha}(\Omega)$ and $u_{\ip}\in S^k_{g_1}(\T)$ be solutions of \eqref{weak formulation} and \eqref{discrete Prob c0ip}, respectively. Then, %
\begin{align}
    \|u-u_{\ip}\|_{\ip}\lesssim \inf_{v_h\in S^k_{g_1}} \Big(\|u-v_h\|_{\ip}
    &+ \sup_{\phi_h\in S^k_{0}\setminus \{0\}}\frac{A(u, E_h \phi_h)-A_{\ip}(v_h,E_h\phi_h) }{\|\phi_h\|_{\ip}}\notag\\
    &+\sup_{\phi_h\in S^k_{0}\setminus \{0\}}\frac{L_{\ip}(\phi_h-E_h \phi_h)-A_{\ip}(v_h, \phi_h-E_h \phi_h)}{\|\phi_h\|_{\ip}}\Big),\label{abstract c0ip}
\end{align} 
where the constant in $\lesssim$ is independent of the mesh discretization parameter. Moreover, for any $v_h\in S^k_{g_1}(\T)$, the second and third terms on the right-hand side of \eqref{abstract c0ip} are bounded by $\|u-v_{h}\|_{\ip}$ and $\|u-v_{h}\|_{\ip}+\osc_2(f)+\osc_2(g_2)$, respectively, and hence we obtain the quasi-best approximation result:
\begin{align*}
    \|u-u_{\ip}\|_{\ip}\lesssim \inf\limits_{v_{h}\in S^k_{g_1}(\T)}   \|u-v_{h}\|_{\ip}+\osc_2(f)+\osc_2(g_2).
\end{align*}
\end{lemma}
\noindent{\it Outline of the proof.} In the $C^0$IP discretization, the abstract result needs to be shown for the space $S^k_{g_1}(\T)$ while the coercivity is proved for the space $S^k_{0}(\T)$. This necessitates some changes in the proof for the $C^0$IP compared to the dG, and these are outlined below.

\noindent    Let $v_h\in S^k_{g_1}(\T)$ be arbitrary and $u_{\ip}^0$ be the solution of \eqref{homogeneous solution}. Define $\widetilde{v}_h:=v_h-u_{\ip}^{g_1}\in S^k_{0}(\T)$. The triangle inequality yields
    \begin{align*}
        \|u-u_{\ip}\|_{\ip}\leq \|u-v_h\|_{\ip} +\|u_{\ip}-v_h\|_{\ip}= \|u-v_h\|_{\ip} +\|u_{\ip}^0-\widetilde{v}_h\|_{\ip}.
    \end{align*}
Let $\phi_h:=u_{\ip}^0-\widetilde{v}_h\in S^k_0(\T)$. From the coercivity of $A_{\ip}(\bullet,\bullet)$ and \eqref{homogeneous solution} it follows that 
    \begin{align*}
        \|u_{\ip}^0-\widetilde{v}_h\|_{\ip}^2\lesssim A_{\ip}(u_{\ip}^0-\widetilde{v}_h,\phi_h)=L_{\ip}(\phi_h)-A_{\ip}(v_h,\phi_h).
    \end{align*}    
The continuous formulation \eqref{weak formulation} and some algebraic manipulations yield
   \begin{align*}%
\|u_{\ip}^0-\widetilde{v}_h\|_{\ip}^2&\lesssim A(u, E_h \phi_h)-A_{\ip}(v_h,E_h\phi_h) +L_{\ip}(\phi_h-E_h \phi_h)-A_{\ip}(v_h,\phi_h-E_h \phi_h).
    \end{align*}    
A division throughout by $\|u_{\ip}^0-\widetilde{v}_h\|_{\ip}$ leads to the proof of \eqref{abstract c0ip}.  The estimates for the second and third terms on the right-hand side of \eqref{abstract c0ip} are obtained analogous to the proofs of
\eqref{approximation error} and \eqref{consistency error}. We skip the details for the sake of brevity. \qed %

\begin{theorem}[error estimates]\label{best approx c0ip}

  (a) \; Let $u\in \mathcal{A}({g_1})\cap H^{2+\alpha}(\Omega)$ for $0< \alpha\leq 1$, $\zeta\in V\cap H^{2+\bar{\alpha}}(\Omega)$ for $0<\bar{\alpha}\leq 1$, and $u_{\ip}\in S^2_{g_1}(\T)$ be solutions of \eqref{weak formulation}, \eqref{dual H1}, and \eqref{discrete Prob c0ip} (for $k=2$), respectively. Set $\gamma:=\alpha+\min\{\alpha,\bar{\alpha}\}$. Then
    \[ 
       \|u - u_{\ip}\|_{\ip}\lesssim h_{\rm max}^{ \alpha},\; \text{ and }\qquad  \|u - u_{\ip}\|_{1, \T} + \|u - u_{\ip}\|_{0, \T} \lesssim h_{\rm max}^{\gamma}.
    \]
    (b) \; Let $u \in \mathcal{A}({g_1})\cap H^{k+1}(\Omega)$, $\phi\in H^4(\Omega)\cap H^1_0(\Omega)$, and $u_{\ip}\in S^k_{g_1}(\T)$ be solutions of \eqref{weak formulation}, \eqref{pde dual}, and \eqref{discrete Prob c0ip}, respectively, and $k \ge 3$.
    Then
    \[
        h_{\rm max}^2\|u - u_{\ip}\|_{\ip} + h_{\rm max}\|u - u_{\ip}\|_{1, \T} + \|u - u_{\ip}\|_{0, \T}  \lesssim h_{\rm max}^{k+1},
    \] 
where the constants in $\lesssim$ are independent of the mesh discretization parameter.
\end{theorem}
\noindent The dual problems for the $C^0$IP discretization coincide with those of the dG case, and the auxiliary results of Lemma \ref{h1 auxiliary 2} carry over to the $C^0$IP setting. The assertion then follows by arguments analogous to those employed in the proofs of Theorems \ref{h1 estimate} and \ref{L2 estimate}. Hence the proof is skipped. 

\section{Numerical experiments}\label{sec:NumericalExperiments}
\begin{figure}[H]
    \centering
    \begin{tabular}{ccc}
        \includegraphics[scale=0.30]{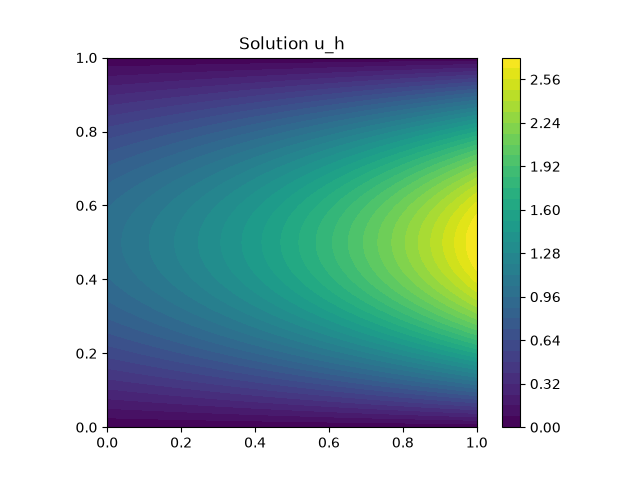}  & \includegraphics[scale=0.30]{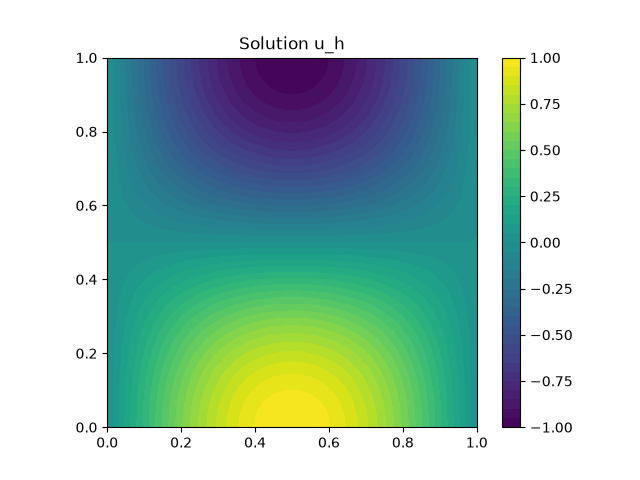}& \includegraphics[scale=0.30]{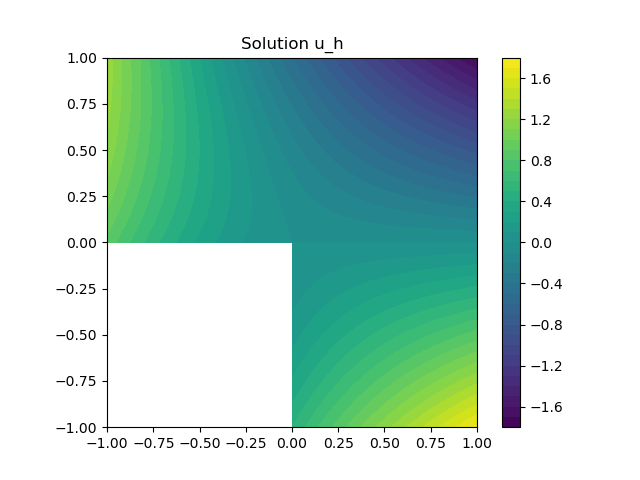} \\
    \end{tabular}
    
    \caption{Computed solutions for Example 1 (left), Example 2 (middle) and Example 3 (right).}
    \label{computed_solution}
\end{figure}

In this section, we report numerical experiments that validate the theoretical results. These experiments are implemented using FEniCS \cite{Fenics}. We also consider a test case with an exact solution that has low regularity. The method exhibits optimal convergence rates in the energy norm and in the
$H^2$ and $H^1$ semi-norms, whereas the rates in the $L^2$
 norm are slightly suboptimal. All convergence rates are measured with respect to the mesh size $h_{\max}$. Figure \ref{computed_solution} displays the computed solution configuration for all three examples.

 \medskip\noindent The value of $\omega$ is chosen as $3$ in the formula for penalty parameters \eqref{def_penaltypara_dG}, \eqref{def_penaltypara2_dG} for the dG method and  $2$ in  \eqref{def_penaltypara_CG} for the $C^0$IP method, except in Example \ref{different omega}.

\begin{example}[dG]\label{dG example}
    The problem \eqref{pde}--\eqref{boundary} is considered in the domain $\Omega=(0,1)^2 $ with the manufactured solution chosen as $u=\exp(x)\sin(\pi y)$. The computed solution is plotted in Figure \ref{computed_solution} (left). This is an example with nonhomogeneous boundary conditions. Table~\ref{table:Example1} confirms the theoretical predictions. For quadratic polynomials, the rates are optimal in the energy norm and in the piecewise $H^2$ and $H^1$ seminorms but suboptimal in the $L^2$ norm (Theorems~\ref{order of convergence}.$a$ and~\ref{h1 estimate}, Remark~\ref{rem: L2 P2}). For higher-order polynomials, the rates are optimal in all these norms (Theorems~\ref{order of convergence}.$b$, \ref{L2 estimate} and~\ref{H1 smooth}).
\end{example}
\begin{rem}\label{rem: higher order poly}
For $k=3$ and $k=4$, the convergence rates are optimal in all norms down to
$h_{\max} \approx 4.4\cdot 10^{-2}$ and $h_{\max} \approx 1.8\cdot 10^{-1}$, respectively.
On finer meshes, the errors grow like $\mathcal{O}(h_{\max}^{-4})$ in all norms. This
matches the $\mathcal{O}(h_{\max}^{-4})$ growth of the condition number of the discrete
fourth-order system, which the penalty parameters increase further, so we attribute
it to round-off errors in the linear solver rather than to the discretisation.
The rates on these meshes are therefore excluded from
the discussion.
\end{rem}

\begin{table}[H]
    \centering \small\setlength{\tabcolsep}{8pt}
    \begin{tabular}{||c|c|c|c|c|c|c|c|c|c|c|c|}
    \hline
   &$h$    & $\|e\|_h$ &   Order   & $|e|_2$ &   Order   & $|e|_1$ &  Order    & $\|e\|_{0}$ &  Order\\
    \hline\hline
  & 0.7071 & 1.56e+01 & -- & 5.96e+00 & --  & 5.94e-01 & -- & 2.18e-01 & --\\
 &0.3536 & 7.05e+00 & 1.141 & 3.11e+00 & 0.938  & 2.29e-01 & 1.377 & 5.64e-02 & 1.949\\
$P_2$ &0.1768 & 3.35e+00 & 1.073 & 1.57e+00 & 0.991  & 8.32e-02 & 1.459 & 1.55e-02 & 1.861\\
& 0.0884 & 1.62e+00 & 1.053 & 7.77e-01 & 1.010  & 2.59e-02 & 1.682 & 4.16e-03 & 1.901\\
 &0.0442 & 7.86e-01 & 1.040 & 3.86e-01 & 1.010  & 7.24e-03 & 1.840 & 1.08e-03 & 1.949\\
\hline
&  0.7071 & 1.14e+01 & -- & 1.54e+00 & --  & 1.04e-01 & -- & 1.30e-02 & --\\
& 0.3536 & 2.10e+00 & 2.444 & 3.78e-01 & 2.025  & 1.24e-02 & 3.076 & 9.22e-04 & 3.813\\
$P_3$& 0.1768 & 3.84e-01 & 2.450 & 9.24e-02 & 2.033  & 1.45e-03 & 3.096 & 6.15e-05 & 3.906\\
& 0.0884 & 7.16e-02 & 2.422 & 2.29e-02 & 2.014  & 1.75e-04 & 3.044 & 3.96e-06 & 3.959\\
& 0.0442 & 1.39e-02 & 2.369 & 5.70e-03 & 2.006  & 2.17e-05 & 3.016 & 2.33e-07 & 4.083\\
\hline
 & 0.7071 & 3.28e+00 & -- & 2.19e-01 & --  & 9.96e-03 & -- & 6.90e-04 & --\\
$P_4$& 0.3536 & 2.96e-01 & 3.469 & 2.73e-02 & 3.002  & 6.23e-04 & 3.999 & 2.16e-05 & 5.001\\
& 0.1768 & 2.64e-02 & 3.484 & 3.39e-03 & 3.012  & 3.90e-05 & 3.999 & 6.69e-07 & 5.009\\
\hline
    \end{tabular}
    \caption{%
    Numerical errors and orders of convergence using different polynomial degrees in the energy norm, piecewise $H^2,\;H^1$ seminorms and $L^2$ norm for the dG method.}
    \label{table:Example1}
\end{table}

\begin{example}[$\mathcal{C}^0$IP]
    This example evaluates the convergence behaviour of the
$\mathcal{C}^0$IP method with $P_2$, $P_3$ and $P_4$ polynomial elements on $\Omega=(0,1)^2 $. The manufactured solution is chosen as $u(x,y)=\sin(\pi x)\cos(\pi y)$. For quadratic polynomials, optimal convergence rates are attained in the energy norm and in the piecewise $H^2$ and $H^1$ seminorms, whereas the convergence rate in the $L^2$ norm is suboptimal, as predicted in Theorem \ref{best approx c0ip}.$a$. For cubic and quartic polynomials, optimal convergence rates are attained in all the aforementioned norms and seminorms, as predicted in Theorem \ref{best approx c0ip}.$b$. The results are presented in Table \ref{table:Example2}. For $k=4$, the errors on the finest meshes stagnate at about $2\cdot 10^{-8}$; it reflects round-off errors amplified
by the conditioning of the discrete fourth-order system similar to Example \ref{dG example} (Remark \ref{rem: higher order poly}).
\end{example}
\begin{table}[H]
    \centering \small\setlength{\tabcolsep}{8pt}
    \begin{tabular}{||c|c|c|c|c|c|c|c|c|c|c|c|}
    \hline
       & $h$    & $\|e\|_h$ &   Order   & $|e|_2$ &   Order   & $|e|_1$ &  Order    & $\|e\|_{0}$ &  Order\\
    \hline\hline
 &0.7071 & 8.44e+00 & -- & 6.11e+00 & --  & 6.02e-01 & -- & 7.34e-02 & --\\
 &0.3536 & 5.09e+00 & 0.730 & 3.63e+00 & 0.749  & 2.86e-01 & 1.072 & 3.76e-02 & 0.963\\
$P_2$ &0.1768 & 2.79e+00 & 0.869 & 1.82e+00 & 1.001  & 1.07e-01 & 1.426 & 1.43e-02 & 1.396\\
 &0.0884 & 1.43e+00 & 0.959 & 8.67e-01 & 1.066  & 3.11e-02 & 1.777 & 4.19e-03 & 1.772\\
 &0.0442 & 7.23e-01 & 0.988 & 4.24e-01 & 1.033  & 8.16e-03 & 1.931 & 1.10e-03 & 1.931\\
\hline
 &0.7071 & 2.89e+00 & -- & 2.15e+00 & --  & 2.02e-01 & -- & 2.53e-02 & --\\
 &0.3536 & 8.60e-01 & 1.750 & 5.46e-01 & 1.979  & 2.33e-02 & 3.114 & 2.28e-03 & 3.476\\
$P_3$ &0.1768 & 2.31e-01 & 1.895 & 1.35e-01 & 2.019  & 2.48e-03 & 3.234 & 1.64e-04 & 3.798\\
 &0.0884 & 5.96e-02 & 1.958 & 3.34e-02 & 2.014  & 2.83e-04 & 3.130 & 1.07e-05 & 3.929\\
 &0.0442 & 1.51e-02 & 1.984 & 8.31e-03 & 2.006  & 3.42e-05 & 3.049 & 6.83e-07 & 3.975\\
\hline
 &0.7071 & 6.26e-01 & -- & 4.97e-01 & --  & 3.11e-02 & -- & 2.66e-03 & --\\
 &0.3536 & 8.79e-02 & 2.831 & 6.25e-02 & 2.991  & 1.84e-03 & 4.081 & 7.15e-05 & 5.218\\
$P_4$ &0.1768 & 1.14e-02 & 2.947 & 7.53e-03 & 3.053  & 1.05e-04 & 4.123 & 1.82e-06 & 5.300\\
 &0.0884 & 1.44e-03 & 2.982 & 9.17e-04 & 3.037  & 6.23e-06 & 4.080 & 4.98e-08 & 5.188\\
\hline
    \end{tabular}
    \caption{%
    Numerical errors and orders of convergence for the $C^0$IP method using different polynomial degrees in the energy norm, piecewise $H^2,\;H^1$ seminorms and $L^2$ norm.}
    \label{table:Example2}
\end{table}

\noindent 

\begin{example}[$u\in H^{2+2/3-\epsilon}(\Omega)$]\label{lower regularity}
     In this example, we solve problem \eqref{pde}--\eqref{boundary} on the non-convex
L-shaped domain $\Omega = (-1,1)^2 \setminus \big([0,1) \times (-1,0]\big)$.
The exact solution is $u = r^{5/3} \cos\!\big(\tfrac{5}{3}\theta\big)$, which belongs to
$H^{2+2/3-\epsilon}(\Omega)$ for arbitrarily small $\epsilon > 0$
\cite{Georgoulis_Houston}; hence $\alpha$ can be chosen arbitrarily close to $2/3$.
Since, in addition, $\osc_2(g_2) = \mathcal{O}(h_{\max}^{\alpha})$, the expected
convergence rate in the energy norm is arbitrarily close to $2/3$. Consequently, the expected convergence rates are $2/3$ in the energy norm $\|\bullet\|_{h}$ and the piecewise $H^2$ seminorm. Due to the nonconvexity of the domain, the dual solution $\zeta$ generally has lower regularity ($\zeta\in H^{2+1/3-\epsilon}(\Omega)$), hence the expected convergence is linear ($\gamma=2/3+1/3$) in the piecewise $H^1$ seminorm and $L^2$ norm. The numerical errors obtained by comparing the discrete solution with the exact solution and reported in Table 
\ref{table:lshaped} are consistent with the theoretical predictions.

\end{example}
\begin{table}[H]
    \centering \small\setlength{\tabcolsep}{8pt}
    \begin{tabular}{||c|c|c|c|c|c|c|c|c|c|c|}
    \hline
   $h$    & $\|e\|_h$ &   Order   & $|e|_2$ &   Order   & $|e|_1$ &  Order    & $\|e\|_{0}$ &  Order\\
    \hline\hline
1.1180  & 1.01e+00 & -- & 6.46e-01 & --  & 8.15e-02 & -- & 1.50e-02 & --\\
0.6278  & 8.19e-01 & 0.366 & 5.29e-01 & 0.345  & 5.36e-02 & 0.727 & 1.02e-02 & 0.672\\
0.3175  & 4.79e-01 & 0.788 & 3.04e-01 & 0.812  & 1.38e-02 & 1.996 & 2.62e-03 & 1.986\\
0.1590  & 2.97e-01 & 0.691 & 1.93e-01 & 0.656  & 5.55e-03 & 1.311 & 1.35e-03 & 0.962\\
\hline
1.1180  & 1.06e+00 & -- & 8.40e-01 & --  & 1.27e-01 & -- & 2.66e-02 & --\\
0.6278  & 7.28e-01 & 0.648 & 5.62e-01 & 0.698  & 5.68e-02 & 1.394 & 1.10e-02 & 1.526\\
0.3175  & 4.34e-01 & 0.757 & 3.35e-01 & 0.756  & 1.64e-02 & 1.825 & 3.14e-03 & 1.843\\
0.1590  & 2.74e-01 & 0.667 & 2.06e-01 & 0.703  & 5.98e-03 & 1.456 & 1.47e-03 & 1.099\\
\hline
    \end{tabular}
    \caption{Numerical errors and orders of convergence in the energy norm, piecewise $H^2,\;H^1$ seminorms and $L^2$ norm for the dG method (top) and the $C^0$IP method (bottom).}
    \label{table:lshaped}
\end{table}

\begin{example}[Investigation of parameter $\omega$]\label{different omega}
The theoretical lower bound $1-\sqrt{2/\omega}$ for the dG method from Lemma \ref{coercivity of Ah} guarantees stability only for 
$\omega>2$. Numerically, however, stability is observed even for $\omega \geq 0.7$, well below the theoretical threshold. This has been investigated using the manufactured solution 
$u = (x(1-x))^2$
 on 
$\Omega=(0,1)^2$, for which both boundary conditions 
$g_1$ and $g_2$ are non-vanishing. The polynomial degrees 
$k=2$ and $k=3$ are employed for the dG and 
$C^0$IP discretizations, respectively. The $C^0$IP discretization exhibits analogous behaviour: the theoretical bound $1-\sqrt{1/\omega}$ requires $\omega>1$, yet stability is numerically observed for $\omega\geq 0.4$. As shown in Figure \ref{fig:energy-norm-errors}, optimal linear convergence in the energy norm is attained for both discretizations when 
$\omega\geq 0.7$.

\medskip\noindent The influence of the penalty parameter $\omega$ on the condition number $\kappa(A)=\lambda_{\max}(A)/\lambda_{\min}(A)$ of the stiffness matrix arising from
the dG discretization is investigated using the manufactured solution of Example \ref{dG example}. Figure~\ref{fig:cond} shows that $\kappa(A)$ grows like $\mathcal{O}(h_{\max}^{-4})$ for
every penalty parameter, as expected for a fourth-order problem; indeed,
$\kappa(A)h_{\max}^{4}$ levels off to a constant under refinement. This constant
increases with the penalty, from about $143$ for $\omega=3$ to about $1008$ for
$\omega=20$ ($k=2$). Hence $\omega$ should be large enough for stability, but not too
large, since it worsens the conditioning without improving accuracy.

\begin{figure}[H]
\centering 
\pgfplotsset{
  errstyle/.style={
    xmode=log, ymode=log, x dir=reverse,
    width=0.48\textwidth, height=0.48\textwidth,
    xlabel={$h$}, grid=major, grid style={dotted,gray!60},
    xmin=0.017, xmax=0.45,
    xtick={0.3536,0.1768,0.0884,0.0442,0.0221},
    xticklabels={$2^{-3/2}$,$2^{-5/2}$,$2^{-7/2}$,$2^{-9/2}$,$2^{-11/2}$},
    legend pos=north east, legend style={font=\scriptsize, fill=white, fill opacity=0.5, text opacity=1,
              inner sep=1pt, row sep=-2pt,
              nodes={scale=1, transform shape}},
legend image post style={scale=0.6},
    every axis plot/.append style={thick, mark=triangle*, mark size=2.5pt},
    cycle list={
      {blue!70!black, mark options={fill=blue!50}},
      {yellow!60!black, mark options={fill=yellow!60}},
      {orange!90!black, mark options={fill=orange!60}},
      {violet!80!black, mark options={fill=violet!40}},
      {olive!90!black, mark options={fill=olive!60}}
    },
  },
}
\newcommand{\slopetri}[5]{%
  \draw[black,fill=gray!15] (axis cs:#1,#3) -- (axis cs:#2,#3)
     -- (axis cs:#2,#3*#4) -- cycle;
  \node[below] at (axis cs:{sqrt(#1*#2)},#3) {\small 1};
  \node[right] at (axis cs:#2,{#3*sqrt(#4)}) {\small #5};
}
\begin{tikzpicture}
\begin{groupplot}[group style={group size=2 by 1, horizontal sep=1.6cm},
                  errstyle,
                  width=0.45\textwidth, height=6cm]

\nextgroupplot[title={dG, $k=2$}, ylabel={Energy norm error},
               ymin=4e-2, ymax=6]
\addplot coordinates {(0.3536,3.81e+00)(0.1768,1.26e+00)(0.0884,9.41e-01)(0.0442,2.65e-01)(0.0221,1.29e-01)};
\addlegendentry{$\omega=0.6$}
\addplot coordinates {(0.3536,2.62e+00)(0.1768,1.16e+00)(0.0884,5.25e-01)(0.0442,2.44e-01)(0.0221,1.16e-01)};
\addlegendentry{$\omega=0.7$}
\addplot coordinates {(0.3536,2.22e+00)(0.1768,9.76e-01)(0.0884,4.43e-01)(0.0442,2.06e-01)(0.0221,9.87e-02)};
\addlegendentry{$\omega=1$}
\addplot coordinates {(0.3536,1.40e+00)(0.1768,6.14e-01)(0.0884,2.79e-01)(0.0442,1.31e-01)(0.0221,6.27e-02)};
\addlegendentry{$\omega=3$}
\addplot coordinates {(0.3536,1.17e+00)(0.1768,5.14e-01)(0.0884,2.33e-01)(0.0442,1.09e-01)(0.0221,5.26e-02)};
\addlegendentry{$\omega=5$}
\slopetridown{0.0884}{0.0442}{9e-2}{2}{1}     %

\nextgroupplot[title={$C^0$IP, $k=3$}, ymin=4.5e-6, ymax=6e-3]
\addplot coordinates {(0.3536,2.10e-03)(0.1768,7.08e-04)(0.0884,1.78e-04)(0.0442,4.30e-05)(0.0221,1.05e-05)};
\addlegendentry{$\omega=0.4$}
\addplot coordinates {(0.3536,1.28e-03)(0.1768,4.67e-04)(0.0884,1.27e-04)(0.0442,3.23e-05)(0.0221,8.07e-06)};
\addlegendentry{$\omega=0.5$}
\addplot coordinates {(0.3536,1.07e-03)(0.1768,3.64e-04)(0.0884,1.01e-04)(0.0442,2.62e-05)(0.0221,6.63e-06)};
\addlegendentry{$\omega=0.8$}
\addplot coordinates {(0.3536,1.06e-03)(0.1768,3.53e-04)(0.0884,9.82e-05)(0.0442,2.54e-05)(0.0221,6.42e-06)};
\addlegendentry{$\omega=1$}
\addplot coordinates {(0.3536,1.12e-03)(0.1768,3.85e-04)(0.0884,1.08e-04)(0.0442,2.80e-05)(0.0221,7.05e-06)};
\addlegendentry{$\omega=3$}
\slopetridown{0.0884}{0.0442}{1e-5}{4}{2}   %

\end{groupplot}
\end{tikzpicture}
\caption{Errors in the energy norm for the dG method with $k=2$ and
$\omega\in\{0.6,0.7,1,3,5\}$ (left) and the $C^0$IP method with $k=3$ and
$\omega\in\{0.4,0.5,0.8,1,3\}$ (right).}
\label{fig:energy-norm-errors}
\end{figure}
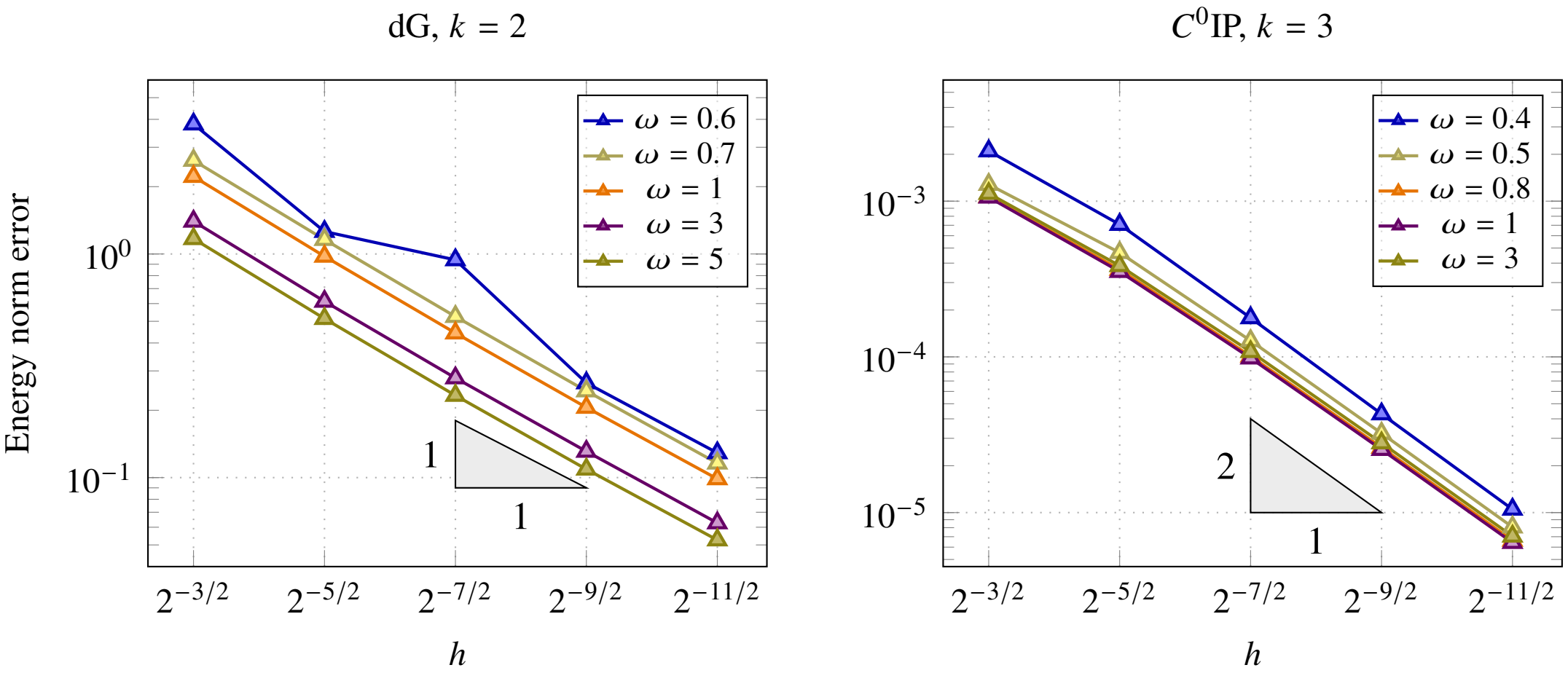

\begin{figure}[t]
\centering
\pgfplotsset{
  condstyle/.style={
    xmode=log, ymode=log, x dir=reverse,
    width=0.48\textwidth, height=0.42\textwidth,
    xlabel={$h$}, grid=major, grid style={dotted,gray!60},
    xtick={0.7071,0.3536,0.1768,0.0884,0.0442},
    xticklabels={$2^{-1/2}$,$2^{-3/2}$,$2^{-5/2}$,$2^{-7/2}$,$2^{-9/2}$},
    every axis plot/.append style={thick, mark=triangle*, mark size=2.5pt},
    cycle list={
      {blue!70!black, mark options={fill=blue!50}},
      {yellow!60!black, mark options={fill=yellow!60}},
      {orange!90!black, mark options={fill=orange!60}},
      {violet!80!black, mark options={fill=violet!40}},
      {olive!90!black, mark options={fill=olive!60}}
    },
  },
}
\newcommand{\slopetri}[4]{%
  \draw[black,fill=gray!15] (axis cs:#1,#3) -- (axis cs:#2,#3)
     -- (axis cs:#2,#3*#4) -- cycle;
  \node[below] at (axis cs:{sqrt(#1*#2)},#3) {\small 1};
  \node[right] at (axis cs:#2,{#3*sqrt(#4)}) {\small 4};
}
\begin{tikzpicture}
\begin{groupplot}[group style={group size=2 by 2,
    horizontal sep=1.2cm, vertical sep=1.4cm}, condstyle,
    width=0.45\textwidth, height=6cm]

\nextgroupplot[title={ $k=2$}, ylabel={condition number},
  legend to name=condlegend, legend columns=5,
  legend style={draw=none, column sep=8pt}]
\addplot coordinates {(0.7071,7.52e2)(0.3536,9.47e3)(0.1768,1.47e5)(0.0884,2.35e6)(0.0442,3.75e7)};
\addplot coordinates {(0.7071,8.83e2)(0.3536,1.40e4)(0.1768,2.42e5)(0.0884,4.00e6)(0.0442,6.46e7)};
\addplot coordinates {(0.7071,1.08e3)(0.3536,2.32e4)(0.1768,4.60e5)(0.0884,8.03e6)(0.0442,1.32e8)};
\addplot coordinates {(0.7071,1.27e3)(0.3536,3.65e4)(0.1768,8.35e5)(0.0884,1.57e7)(0.0442,2.64e8)};
\addplot coordinates {(0.7071,1.53e3)(0.3536,9.33e4)(0.1768,2.64e6)(0.0884,6.41e7)(0.0442,1.25e9)};
\legend{$\omega=3$,$\omega=5$,$\omega=10$,$\omega=20$,$\omega=100$}
\slopetri{0.1768}{0.0884}{1e4}{16}

\nextgroupplot[title={ $k=3$}]
\addplot coordinates {(0.7071,9.04e4)(0.3536,1.56e6)(0.1768,2.52e7)(0.0884,4.03e8)(0.0442,6.45e9)};
\addplot coordinates {(0.7071,1.47e5)(0.3536,2.60e6)(0.1768,4.20e7)(0.0884,6.73e8)(0.0442,1.08e10)};
\addplot coordinates {(0.7071,2.80e5)(0.3536,5.17e6)(0.1768,8.42e7)(0.0884,1.35e9)(0.0442,2.16e10)};
\addplot coordinates {(0.7071,5.30e5)(0.3536,1.03e7)(0.1768,1.68e8)(0.0884,2.70e9)(0.0442,4.32e10)};
\addplot coordinates {(0.7071,2.40e6)(0.3536,5.00e7)(0.1768,8.38e8)(0.0884,1.35e10)(0.0442,2.16e11)};
\slopetri{0.1768}{0.0884}{1e6}{16}

\nextgroupplot[title={ $k=4$}, ylabel={condition number}]
\addplot coordinates {(0.7071,2.79e6)(0.3536,4.47e7)(0.1768,7.14e8)(0.0884,1.14e10)(0.0442,1.83e11)};
\addplot coordinates {(0.7071,4.65e6)(0.3536,7.44e7)(0.1768,1.19e9)(0.0884,1.90e10)(0.0442,3.05e11)};
\addplot coordinates {(0.7071,9.29e6)(0.3536,1.49e8)(0.1768,2.38e9)(0.0884,3.81e10)(0.0442,6.09e11)};
\addplot coordinates {(0.7071,1.86e7)(0.3536,2.97e8)(0.1768,4.76e9)(0.0884,7.62e10)(0.0442,1.22e12)};
\addplot coordinates {(0.7071,9.27e7)(0.3536,1.49e9)(0.1768,2.38e10)(0.0884,3.81e11)(0.0442,6.09e12)};
\slopetri{0.1768}{0.0884}{1e8}{16}

\nextgroupplot[title={ $k=5$}]
\addplot coordinates {(0.7071,3.69e7)(0.3536,5.89e8)(0.1768,9.43e9)(0.0884,1.51e11)(0.0442,2.41e12)};
\addplot coordinates {(0.7071,6.16e7)(0.3536,9.82e8)(0.1768,1.57e10)(0.0884,2.51e11)(0.0442,4.02e12)};
\addplot coordinates {(0.7071,1.23e8)(0.3536,1.97e9)(0.1768,3.14e10)(0.0884,5.03e11)(0.0442,8.05e12)};
\addplot coordinates {(0.7071,2.46e8)(0.3536,3.93e9)(0.1768,6.29e10)(0.0884,1.01e12)(0.0442,1.61e13)};
\addplot coordinates {(0.7071,1.23e9)(0.3536,1.97e10)(0.1768,3.14e11)(0.0884,5.03e12)(0.0442,8.09e13)};
\slopetri{0.1768}{0.0884}{1e9}{16}

\end{groupplot}
\node at ($(group c1r2.south)!0.5!(group c2r2.south)+(0,-1.4cm)$) {\pgfplotslegendfromname{condlegend}};
\end{tikzpicture}
\caption{Condition number of the dG system matrix versus $h$ for $k=2,\dots,5$ and various choices of $\omega$.}
\label{fig:cond}
\end{figure}
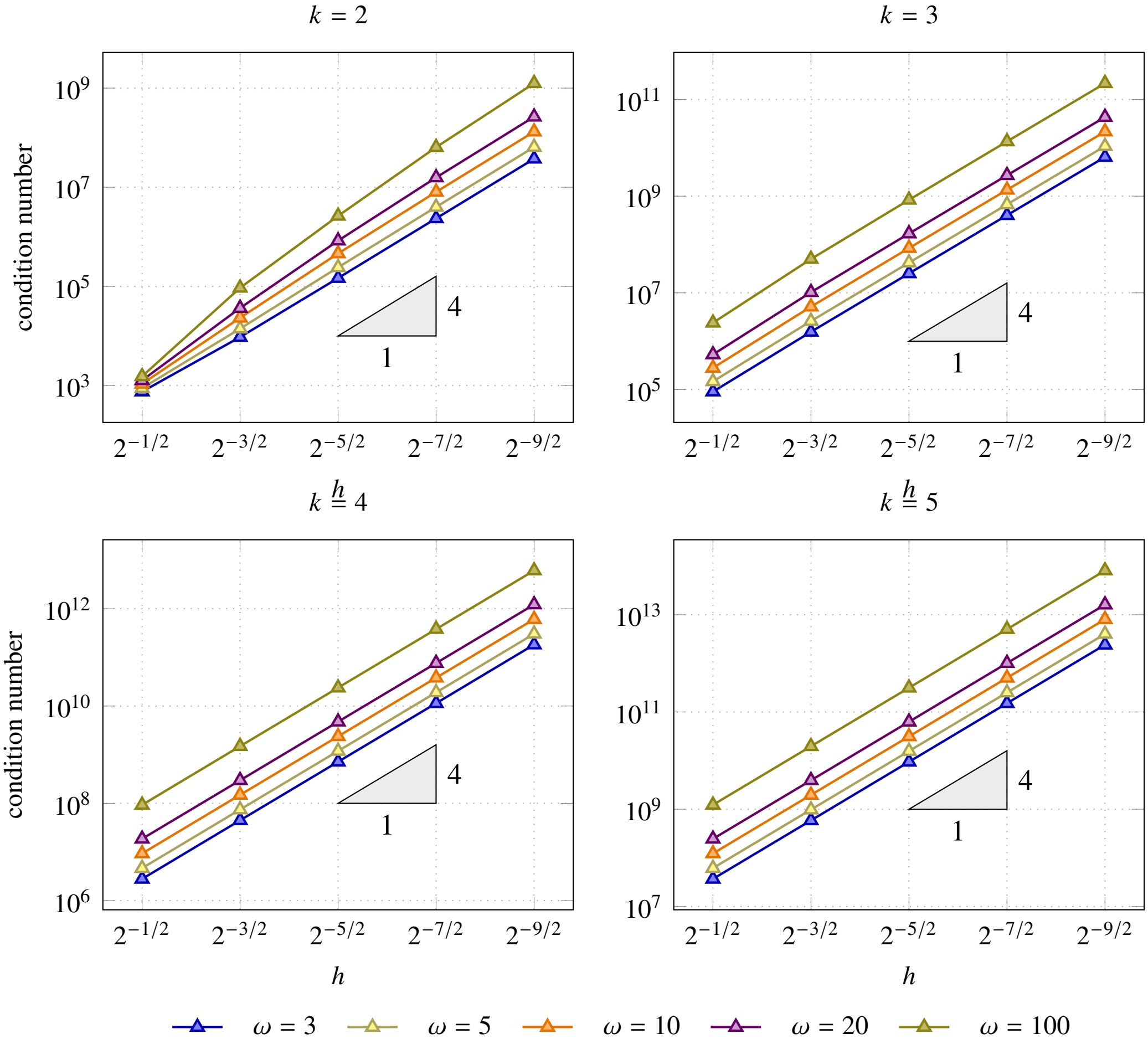

\end{example}

\section*{Acknowledgements}        
Neela Nataraj acknowledges the support of J.C. Bose grant ANRF/JBG/2025/000209/HAA. Shivani Mangal acknowledges the support of National Board for Higher Mathematics, India. The authors sincerely thank Dr. Ramesh Chandra Sau for valuable discussions during the initial stages of this project. The authors acknowledge the use of Claude (Anthropic) for assistance with code development and language editing; all results were verified by the authors.

\bibliographystyle{amsplain}
		\bibliography{reference}

@article{OWENS_Eigenvalue,
title = {Optimal trace inequality constants for interior penalty discontinuous Galerkin discretisations of elliptic operators using arbitrary elements with non-constant Jacobians},
journal = {J. Comput. Phy.},
volume = {350},
pages = {847-870},
year = {2017},
issn = {0021-9991},
doi = {https://doi.org/10.1016/j.jcp.2017.09.020},
url = {https://www.sciencedirect.com/science/article/pii/S0021999117306794},
author = {A.R. Owens and J. Kópházi and M.D. Eaton},
}

@article{BrennerGudiSung2010,
  author  = {Brenner, S. C. and Gudi, T. and Sung, L. Y.},
  title   = {A weakly over-penalized symmetric interior penalty method for the biharmonic problem},
  journal = {Electron. Trans. Numer. Anal.}, volume = {37}, year = {2010}, pages = {214--238}}

@article{CarstensenNataraj2022,
  author  = {Carstensen, C. and Nataraj, N.},
  title   = {Lowest-order equivalent nonstandard finite element methods for biharmonic plates},
  journal = {ESAIM Math. Model. Numer. Anal.}, volume = {56}, number = {1}, year = {2022},
  pages   = {41--78}, doi = {10.1051/m2an/2021085}}

@article{BringmannCarstensenStreitberger2024,
  author  = {Bringmann, P. and Carstensen, C. and Streitberger, J.},
  title   = {Local parameter selection in the {$C^0$} interior penalty method for the biharmonic equation},
  journal = {J. Numer. Math.}, volume = {32}, number = {3}, year = {2024},
  pages   = {257--273}, doi = {10.1515/jnma-2023-0028}}

@article{BlumRannacher1980,
  author  = {Blum, H. and Rannacher, R.},
  title   = {On the boundary value problem of the biharmonic operator on domains with angular corners},
  journal = {Math. Methods Appl. Sci.}, volume = {2}, number = {4}, pages = {556--581}, year = {1980},
  doi     = {10.1002/mma.1670020416}}

@article{Tami2019,
  author  = {Tami, A.},
  title   = {The elliptic problems in a family of planar open sets},
  journal = {Appl. Math.}, volume = {64}, number = {5}, pages = {485--499}, year = {2019},
  doi     = {10.21136/AM.2019.0057-19}}

@article{Georgoulis_Houston,
author = {Georgoulis, E. H. and Houston, P.},
year = {2009},
month = {06},
pages = {573-594},
title = {{Discontinuous Galerkin methods for the biharmonic problem}},
volume = {29},
journal = {IMA J. Numer. Anal.},
doi = {10.1093/imanum/drn015}
}

@book{Ern-Guermond,
author = {Ern, A. and Guermond, J. L.},
year = {2021},
pages = {},
title = {Finite Elements {I}: Approximation and Interpolation},
isbn = {978-3-030-56340-0},
publisher = {Cham, Switzerland: Springer},
doi = {10.1007/978-3-030-56341-7}
}

@article{CC_Gallistl,
author = {Carstensen, C. and Gallistl, D.},
year = {2014},
month = {01},
pages = {},
title = {Guaranteed lower eigenvalue bounds for the biharmonic equation},
volume = {1},
journal = {Numer. Math.},
doi = {10.1007/s00211-013-0559-z}
}

@article{Fenics,
  title     = {The {FEniCS} Project Version 1.5},
  author    = {Alnæs, M. S. and Blechta, J. and Hake, J. and Johansson, A. and Kehlet, B. and Logg, A. and Richardson, C. N. and Ring, J. and Rognes, M. E. and Wells, G. N.},
  journal   = {Archive of Numerical Software},
  year      = {2015},
  pages   = {9--23},
  volume    = {3},
  number  = {100},
  doi       = {10.11588/ans.2015.100.20553},
}

@article{local-penalty-parameter,
url = {https://doi.org/10.1515/jnma-2023-0028},
TITLE = {Local parameter selection in the ${C}^0$interior penalty method for the biharmonic equation},
author = {Bringmann, P. and Carstensen, C. and Streitberger, J.},
pages = {257--273},
volume = {32},
number = {3},
journal = {J. Numer. Math.},
doi = {doi:10.1515/jnma-2023-0028},
year = {2024},
lastchecked = {2026-03-24}
}

@article{Hansbo_neumann_bc,
author = {Hansbo, P. and Larson, M.},
year = {2002},
month = {03},
pages = {41-59},
TITLE = {A discontinuous {G}alerkin method for the plate equation},
volume = {39},
journal = {calcolo},
doi = {10.1007/s100920200001}
}

@article{ournonlinearpaper,
	author = {R. R. Maity and S. Mangal and Nataraj, N.},
	TITLE = {Discontinuous {G}alerkin finite element methods for semilinear problems in {S}mectic {A} liquid crystals},
	journal = {arxiv preprint},
}

@book{braess_book,
  TITLE     = {Finite Elements: Theory, Fast Solvers, and Applications in Solid Mechanics},
  author    = {Braess, D.},
  isbn      = {9780521588348},
  year      = {1997},
  publisher = {Cambridge University Press},
  address   = {Cambridge},
  note      = {Translated from the German by L. L. Schumaker}
}

@article{NN_CC_Linear,
	author = {Carstensen, C. and Nataraj, N.},
	TITLE = {Lowest-order equivalent nonstandard finite element methods for biharmonic plates},
	DOI= "10.1051/m2an/2021085",
	url= "https://doi.org/10.1051/m2an/2021085",
	journal = {ESAIM: Math. Model. Num. Anal.},
	year = 2022,
	volume = 56,
	number = 1,
	pages = "41-78",
}

@article{SULI_dG_formulation,
TITLE = {hp-version interior penalty {DGFEM}s for the biharmonic equation},
journal = {Computer. Meth. Appl. Mech. Engin.},
volume = {196},
number = {13},
pages = {1851-1863},
year = {2007},
issn = {0045-7825},
doi = {https://doi.org/10.1016/j.cma.2006.06.014},
url = {https://www.sciencedirect.com/science/article/pii/S0045782506003756},
author = {E. Süli and I. Mozolevski}
}

@article{Gudi2013,
  TITLE={Analysis of an Interior Penalty Method for Fourth Order Problems on Polygonal Domains},
  author={Gudi, T. and Gupta, H. S. and Nataraj, N.},
  journal={J. Sci. Comput.},
  volume={54},
  number={1},
  pages={177--199},
  year={2013},
  month={Jan},
  publisher={Springer},
  doi={10.1007/s10915-012-9612-9}
}

@article{BRENNER_Morley,
TITLE = {A {M}orley finite element method for the displacement obstacle problem of clamped {K}irchhoff plates},
journal = {J. Comput. Appl. Math.},
volume = {254},
pages = {31-42},
year = {2013},
issn = {0377-0427},
doi = {https://doi.org/10.1016/j.cam.2013.02.028},
url = {https://www.sciencedirect.com/science/article/pii/S0377042713001088},
author = {S. C. Brenner and L. Y. Sung and H. Zhang and Y. Zhang}
}

@article{Brenner_Sung_C0IP,
author = {Brenner, S. C. and Sung, L. Y.},
year = {2005},
month = {06},
pages = {83-118},
TITLE = {${C}^0$ Interior Penalty Methods for Fourth Order Elliptic Boundary Value Problems on Polygonal Domains},
volume = {22-23},
journal = {J. Sci. Comput.},
doi = {10.1007/s10915-004-4135-7}
}

@article{Exact-inverse,
TITLE = {What are C and h?: Inequalities for the analysis and design of finite element methods},
journal = {Computer. Meth. Appl. Mech. Eng.},
volume = {97},
number = {2},
pages = {157-192},
year = {1992},
issn = {0045-7825},
doi = {https://doi.org/10.1016/0045-7825(92)90162-D},
url = {https://www.sciencedirect.com/science/article/pii/004578259290162D},
author = {I. Harari and T. J. R. Hughes}
}

@article{exact-discretetrace,
TITLE = {On the constants in hp-finite element trace inverse inequalities},
journal = {Computer. Meth. Appl. Mech. Eng.},
volume = {192},
number = {25},
pages = {2765-2773},
year = {2003},
issn = {0045-7825},
doi = {https://doi.org/10.1016/S0045-7825(03)00294-9},
url = {https://www.sciencedirect.com/science/article/pii/S0045782503002949},
author = {T. Warburton and J.S. Hesthaven}
}

@article{NEILAN_enrichment,
TITLE = {Discrete {M}iranda–{T}alenti estimates and applications to linear and nonlinear {PDE}s},
journal = {J. Comput. Appl. Math.},
volume = {356},
pages = {358-376},
year = {2019},
issn = {0377-0427},
doi = {https://doi.org/10.1016/j.cam.2019.01.032},
url = {https://www.sciencedirect.com/science/article/pii/S0377042719300482},
author = {M. Neilan and M. Wu}
}

@article{C0IP-Gudi-Brenner,
author = {Brenner, S. C. and Gu, S. and Gudi, T. and Sung, L.},
TITLE = {A Quadratic ${C}^0$ Interior Penalty Method for Linear Fourth Order Boundary Value Problems with Boundary Conditions of the {C}ahn--{H}illiard Type},
journal = {SIAM J. Numer. Anal.},
volume = {50},
number = {4},
pages = {2088-2110},
year = {2012},
doi = {10.1137/110847469},

URL = { 
    
        https://doi.org/10.1137/110847469
    
    

},
eprint = { 
    
        https://doi.org/10.1137/110847469
    
    

}
}

@article{Apala_model,
author = {Shi, B. and Han, Y. and Ma, C. and Majumdar, A. and Zhang, L.},
TITLE = {A Modified {L}andau-de {G}ennes Theory for {S}mectic Liquid Crystals: Phase Transitions and Structural Transitions},
journal={SIAM J. Appl. Math.},
volume = {85},
number = {2},
pages = {821-847},
year = {2025},
doi = {10.1137/24M1682105},

URL = { 
    
        https://doi.org/10.1137/24M1682105
    
    

},
eprint = { 
    
        https://doi.org/10.1137/24M1682105
    
    

}
}

@article{Suli-Mozolevski-dG-biharmonic,
author = {Mozolevski, I. and Süli, E. and Bösing, P.},
year = {2007},
month = {03},
pages = {465-491},
TITLE = {hp
-Version 
a priori
Error Analysis of Interior Penalty Discontinuous {G}alerkin Finite Element Approximations to the Biharmonic Equation},
volume = {30},
journal = {J. Sci. Comput.},
doi = {10.1007/s10915-006-9100-1}
}

@article{karakashian2003posteriori,
  TITLE = {A posteriori error estimates for a discontinuous {G}alerkin approximation of second-order elliptic problems},
  author={Karakashian, O. A. and Pascal, F.},
  journal={SIAM J. Numer. Anal.},
  volume={41},
  number={6},
  pages={2374--2399},
  year={2003},
}

@article{gudi2010new,
  author  = {T. Gudi},
  TITLE   = {A new error analysis for discontinuous finite element methods for linear elliptic problems},
  journal = {Math. Comput.},
  volume  = {79},
  number  = {272},
  pages   = {2169--2189},
  year    = {2010},
  doi     = {10.1090/S0025-5718-2010-02360-4}
}

@book {Brenner,
    AUTHOR = {Brenner, S. C. and Scott, L. R.},
     TITLE = {The mathematical theory of finite element methods},
    SERIES = {Texts in Applied Mathematics},
    VOLUME = {15},
 PUBLISHER = {Springer-Verlag, New York},
      YEAR = {1994},
     PAGES = {xii+294},
      ISBN = {0-387-94193-2},
   MRCLASS = {65-01 (46N40 65L60 65M60 65N30 73V05 76M10)},
MRREVIEWER = {J.\ T.\ Oden},
       DOI = {10.1007/978-1-4757-4338-8},
       URL = {https://doi.org/10.1007/978-1-4757-4338-8},
}

@article{BrennerTrace,
author = {Brenner, S. C. and Owens, L. and Sung, L.},
journal = {ETNA. Elect. Transac. on Numer. Anal.},
pages = {107-127},
publisher = {Kent State University, Department of Mathematics and Computer Science},
TITLE = {A weakly over-penalized symmetric interior penalty method.},
url = {http://eudml.org/doc/130642},
volume = {30},
year = {2008},
}

@article{Enrichment,
    author = {Georgoulis, E. H. and Houston, P. and Virtanen, J.},
    journal = {IMA J. Numer. Anal.},
TITLE = {An a posteriori error indicator for discontinuous {G}alerkin approximations of fourth-order elliptic problems},
    volume = {31},
    number = {1},
    pages = {281-298},
    year = {2009},
    month = {09},
    issn = {0272-4979},
    doi = {10.1093/imanum/drp023},
    url = {https://doi.org/10.1093/imanum/drp023},
    eprint = {https://academic.oup.com/imajna/article-pdf/31/1/281/2355455/drp023.pdf},
}

@article {Poincare_Brenner_H^2,
    AUTHOR = {Brenner, S. C. and Wang, K. and Zhao, J.},
     TITLE = {Poincar\'e-{F}riedrichs inequalities for piecewise {${H^2}$}
              functions},
   JOURNAL = {Numer. Funct. Anal. Optim.},
  FJOURNAL = {Numerical Functional Analysis and Optimization. An
              International Journal},
    VOLUME = {25},
      YEAR = {2004},
    NUMBER = {5-6},
     PAGES = {463--478},
      ISSN = {0163-0563,1532-2467},
   MRCLASS = {65N30 (26D15 46E35 65N55)},
       DOI = {10.1081/NFA-200042165},
       URL = {https://doi.org/10.1081/NFA-200042165},
}

@article{Model_Problem_Xia,
  TITLE = {Structural Landscapes in Geometrically Frustrated {S}mectics},
  author = {Xia, J. and MacLachlan, S. and Atherton, T. J. and Farrell, P. E.},
  journal = {Phys. Rev. Lett.},
  volume = {126},
  issue = {17},
  pages = {177801},
  numpages = {6},
  year = {2021},
  month = {Apr},
  publisher = {American Physical Society},
  doi = {10.1103/PhysRevLett.126.177801},
  url = {https://link.aps.org/doi/10.1103/PhysRevLett.126.177801}
}

@book{Ciarlet_book,
  author    = {Ciarlet, P. G.},
  TITLE     = {The Finite Element Method for Elliptic Problems},
  publisher = {SIAM},
  year      = {2002},
  edition   = {Classics in Appl. Maths.},
  volume    = {40},
}

@article{Interpolation_Babuska,
author = {Babuska, I. and Suri, M.},
year = {1987},
month = {01},
pages = {199--238},
TITLE = {The h – p Version of the Finite Element Method with Quasiuniform Meshes},
volume = {21},
journal = {J. Multi. Anal. - MA},
doi = {10.1051/m2an/1987210201991}
}

@book{Brenner_regularity,
author = {Jensen, M. and Blowey, J.},
year = {2012},
month = {01},
pages = {},
Publisher = {Springer},
TITLE = {Frontiers in numerical analysis 2010}
}

@article{Engel2002,
  author    = {Engel, G. and Garikipati, K. and Hughes, T. J. and Larson, M. G. and Mazzei, L. and Taylor, R. L.},
  TITLE     = {Continuous/Discontinuous Finite Element Approximations of Fourth-Order Elliptic Problems in Structural and Continuum Mechanics with Applications to Thin Beams and Plates, and Strain Gradient Elasticity},
  journal   = {Computer. Meth. Appl. Mech. Eng.},
  year      = {2002},
  volume    = {191},
  number    = {34},
  pages     = {3669--3750},
  doi       = {10.1016/S0045-7825(02)00291-7}
}

@article{Georgoulis2009,
  author    = {Georgoulis, E. H. and Houston, P.},
  TITLE     = {Discontinuous {G}alerkin Methods for the Biharmonic Problem},
  journal   = {IMA J. Numer. Anal.},
  year      = {2009},
  volume    = {29},
  number    = {3},
  pages     = {573--594}
}

@article{Feng2007,
  author    = {Feng, X. and Karakashian, O. A.},
  TITLE     = {Fully Discrete Dynamic Mesh Discontinuous {G}alerkin Methods for the 
               {C}ahn--{H}illiard Equation of Phase Transition},
  journal   = {Math. Comput.},
  year      = {2007},
  volume    = {76},
  number    = {259},
  pages     = {1093--1117},
  doi       = {10.1090/S0025-5718-06-01910-9}
}
\appendix
\section{Details of the dG formulation}\label{appen: dG formulation}

\noindent The dG formulation that corresponds to \eqref{pde}-\eqref{boundary} follows the steps in \cite{ournonlinearpaper}. However, we sketch some details for continuity of reading and to highlight the extra terms that appear in the discrete formulation due to the general discrete space $ P_k(\T)$ in comparison to $P_2(\T)$ in \cite{ournonlinearpaper}.

\noindent Recall that for  $K \in \T$, $n$ and $\tau$ denote the unit normal and tangent on  boundary $\partial K.$ Let $u\in H^4(\Omega)$, multiply \eqref{pde} by $v_h\in P_k(\T)$, and apply integration by parts twice \cite{C0IP-Gudi-Brenner} to obtain
\begin{align}\label{equn2: dG-formult}
    \int_{K} (\Delta^2 u)v_h\dx & = \int_{\partial K} \left(-({\partial^2 u}/{\partial {n} \partial\tau})({\partial v_h}/{\partial \tau})+(\partial \Delta u/\partial n)  v_h -({\partial^2 u}/{\partial {n}^2})({\partial v_h}/{\partial {n}})\right)\ds \nonumber \\
   & \qquad + \int_{K} D^2 u: D^2 v_h \dx.
\end{align}
For any interior edge $e$ shared by two triangles $K_+$ and $K_-$, note that the unit normal pointing from $K_+$ to $K_-$ is denoted as $n_e .$  
Simple algebraic manipulation with $a_1 b_1 -a_2 b_2= \frac{a_1+a_2}{2}(b_1-b_2)+(a_1-a_2) \frac{b_1+b_2}{2}$ for all $a_1,a_2, b_1,b_2 \in \mathbb{R}$ in the first term of \eqref{equn2: dG-formult} shows that on a common edge $e\in \Eint$ with $e:=(\partial K_+\cap e)\cup (\partial K_-\cap e)$,
 $\displaystyle  \int \limits_{(\partial K_+\cap e)\cup (\partial K_-\cap e)}  ({\partial^2 u}/{\partial {n}\partial\tau})({\partial v_h}/{\partial \tau}) \ds 
 =\int_e  \big\{ {\partial^2 u}/{\partial {n}\partial\tau} \}_e  \left[{\partial v_h}/{\partial \tau}\right]_e \ds, $
where the last identity follows from $\left[ {\partial^2 u}/{\partial {n}\partial\tau} \right]_e =0$ for all $e\in \E_\I$ since $u\in H^4(\Omega).$ This, $\left[{\partial u}/{\partial {\tau}}\right ]_e =0$ for $e\in \Eint$ and $\partial u/\partial {\tau} =\partial g_1/\partial\tau$ on $\partial\Omega$ from \eqref{boundary} lead to
\begin{align*}%
    \sum_{K\in\T} \int_{\partial K} ({\partial^2 u}/{\partial {n} \partial\tau})({\partial v_h}/{\partial \tau})\ds
    &=\sum_{e\in\E} \int_e  \big( \left\{ {\partial^2 u}/{\partial {n}\partial\tau} \right\}_e  \left[{\partial v_h}/{\partial \tau}\right]_e + \left\{{\partial^2 v_h}/{\partial {n}\partial\tau} \right\}_e  \left[{\partial u}/{\partial \tau}\right]_e  \big)\ds\notag\\
    &\quad-\sum_{e\in\Ebdry} \int_e  ({\partial^2 v_h}/{\partial {n}\partial\tau})({\partial g_1}/{\partial \tau})\ds,
\end{align*}
A minor modification of the above arguments applied to the remaining boundary integrals terms on the right hand side of \eqref{equn2: dG-formult}  with  \eqref{boundary} yields
\begin{align*}%
\sum_{K\in\T} \int_{\partial K} ({\partial\Delta u}/{\partial {n}}
    )v_h\ds
 =\sum_{e\in\E} \int_e  \big( &\left\{ {\partial\Delta u}/{\partial {n}} \right\}_e  \left[v_h\right]_e + \left\{{\partial\Delta v_h}/{\partial {n}} \right\}_e  \left[u\right]_e  \big)\ds-\sum_{e\in\Ebdry} \int_e  ({\partial\Delta v_h}/{\partial {n}})g_1\ds, \\ %
 \text{and, }   \sum_{K\in\T} \int_{\partial K} ({\partial^2 u}/{\partial {n}^2})({\partial v_h}/{\partial {n}}) \ds  & = \sum_{e\in\Eint} \int_e  \big( \left\{ {\partial^2 u}/{\partial {n}^2} \right\}_e  \left[{\partial v_h}/{\partial {n}}\right]_e + \left\{{\partial^2 v_h}/{\partial {n}^2} \right\}_e  \left[{\partial u}/{\partial {n}}\right]_e  \big)\ds    \notag\\
& \qquad+\sum_{e\in\Ebdry} \int_e  g_2({\partial v_h}/{\partial {n}})\ds.
\end{align*}
The penalty terms $$\frac{\sigma_{1,e}}{ h_e  ^3}\int_e  [u]_e [v_h]_e\ds, \frac{\sigma_{1,e}}{ h_e  }\int_e  \left[{\partial u}/{\partial {\tau}}\right]_e\left[{\partial v_h}/{\partial {\tau}}\right]_e\ds, \text{ and } \frac{\sigma_{2,e}}{ h_e  }\int_e  \left[{\partial u}/{\partial {n}}\right]_e\left[{\partial v_h}/{\partial {n}}\right]_e\ds$$ for all $e\in \E_\I$ are added in the formulation 
as $[u]_e =\left[{\partial u}/{\partial {n}}\right]_e= \left[{\partial u}/{\partial {\tau}}\right]_e =0 .$ 
The Dirichlet boundary condition is enforced by introducing the terms  
$\frac{\sigma_{1,e}}{ h_e  ^3}\int_e  (u-g_1) v_h\ds$ and $\frac{\sigma_{1,e}}{ h_e  }\int_e  (\partial(u-g_1)/\partial \tau) (\partial v_h/\partial\tau)\ds$ for all $e\in \Ebdry.$
A combination of the boundary integral terms displayed  above with an introduction of the penalty terms and \eqref{equn2: dG-formult} leads to the \dG~formulation that corresponds to \eqref{pde}--\eqref{boundary} stated in \eqref{bilinear definition}--\eqref{discreteProb}. %

\section{Enrichment operator}\label{appen: enrichment}

\begin{table}[ht]
\centering
\begin{tabular}{lcc}
\toprule
\textbf{Enrichment operator} & \textbf{Reference} & \textbf{Polynomial degree} %
\\ 
\midrule
\text{ $E_h : P_k(\T) \longrightarrow H^2_0(\Omega)$ } 
& \cite{Enrichment}
& $k\geq 2$
\\

\text{ $E_h : P_k(\T)\cap H^1(\Omega) \longrightarrow \{v\in H^2(\Omega) : \partial
v_h/\partial n =0 \text{ on } \partial\Omega\}$ } 
& \cite{C0IP-Gudi-Brenner}
& $k=2$
 \\

\text{ $E_h : P_k(\T)\cap H^1(\Omega) \longrightarrow H^2(\Omega) \cap H_0^1(\Omega)$ } 
& \cite{NEILAN_enrichment}
& $k\geq 2$ \\
\text{ $E_h : P_k(\T) \longrightarrow H^2(\Omega) \cap H_0^1(\Omega)$ } 
& this work
& $k\geq2$ \\
\bottomrule
\end{tabular}%
\caption{Summary of existing enrichment operators with corresponding domain and range spaces.}
\label{table:enrichment_literature}
\end{table}
\subsection{Proof of Theorem \ref{enrichmentdG}}
\begin{proof}
The proof follows the approach of \cite[Lemma 3.1]{Georgoulis2009} and \cite[Lemma 3.1]{C0IP-Gudi-Brenner}, with suitable modifications to accommodate the simply-supported boundary conditions.

\noindent The proof is divided into five steps. The first step estimates the piecewise $H^m$ seminorm by a norm involving the nodal variables $\mathcal{N}$ of $\widetilde{S}_h^{k+2}$. Step 2 finds a bound for the nodal variables in $\mathcal{N}_0^{\rm int}, \mathcal{N}_1^{n,\rm int}$ and $\mathcal{N}_1^{p,\rm int}$. Step 3 bounds the nodal variables $\mathcal{N}_0^{\rm bdry}$ and $\mathcal{N}_1^{n, \rm bdry}$. Step 4 and 5 find bounds for nodal variables $\mathcal{N}_1^{p,\rm bdry}$ for nodes that are not a corner of $\Omega$, and that are a corner of $\Omega$, respectively.

\noindent \textit{Step 1 (piecewise $H^m$ seminorm in terms of nodal variables)} An inverse estimate leads to
\begin{align*}
    \sum_{K \in \mathcal{T}} h_K^{2m-4} |v_h - E_h v_h|_{m,K}^2 \lesssim \sum_{K\in \T}\| h_{K}^{-2} (v_h - E_h v_h) \|_{0,K}^2, %
\end{align*}
where the constant in $\lesssim$ is independent of the mesh discretization parameter $h$. The equivalence of norms in a finite-dimensional vector space and a scaling argument yield
\begin{equation}\label{eqn:100a}
 \sum_{K\in \T}\| h_{K}^{-2} (v_h - E_h v_h) \|_{0,K}^2 \lesssim \sum_{i=0}^1 \sum_{\substack{N_\nu \in \mathcal{N}_i \\ \nu \in K}} h_K^{2(i-1)} \left( N_\nu(v_h - E_h v_h) \right)^2.   
\end{equation}

\noindent \textit{Step 2 (bound for nodal variables $\mathcal{N}_0^{\rm int}, \mathcal{N}_1^{n,\rm int}$ and $\mathcal{N}_1^{p,\rm int}$)} Let $N_{\nu}$ be a nodal variable such that $\nu$ is in the interior of $\Omega$.
We have a local numbering $K_1, \dots, K_{|\omega_\nu|}$ of the elements in $\omega_\nu$, such that each consecutive pair $K_j$ and $K_{j+1}$ shares an edge. Thus the definition of enrichment operator Definition \ref{defn:enrichment_operator} shows
\begin{equation}\label{eqn:101}
  \sum_{\substack{N_\nu \in \mathcal{N}_0^{\rm int} \\ \nu \in K }} h_K^{-2} \left( N_\nu(v_h - E_h v_h) \right)^2 = \sum_{\substack{N_\nu \in \mathcal{N}_0^{\rm int} \\ \nu \in K}} h_K^{-2} \Big( v_{h,K}(\nu) - |\omega_\nu|^{-1} \sum_{K \in \omega_\nu} v_{h,K}(\nu) \Big)^2  
\end{equation}
An application of the arithmetic-geometric mean inequality  $\sum_{j=1}^N |\alpha_j - \beta|^2 \lesssim \sum_{j=1}^{N-1} |\alpha_{j+1} - \alpha_j|^2$, where $\beta = \frac{1}{N} \sum_{i=1}^N \alpha_i$ (see \cite[Lemma 2.2]{karakashian2003posteriori}) to \eqref{eqn:101} yields
\begin{align}
\sum_{\substack{N_\nu \in \mathcal{N}_0^{\rm int} \\ \nu \in K  }}  h_K^{-2} \left( N_\nu(v_h - E_h v_h) \right)^2 &\lesssim \sum_{\substack{N_\nu \in \mathcal{N}_0^{\rm int} \\ \nu \in K  }} h_K^{-2} \Big( \sum_{j=1}^{|\omega_\nu|-1} (v_{h,K_j}(\nu) - v_{h,K_{j+1}}(\nu))^2 \Big) \nonumber \\
&\lesssim \sum_{e \in \mathcal{E}_I} \| h_e^{-1} [v_h] \|_{L^\infty(e)}^2 \lesssim \sum_{e \in \mathcal{E}_I} \| h_e^{-\frac{3}{2}} [v_h] \|_{0,e}^2\label{estm:001a}
\end{align}
with a scaling argument \cite[Lemma 4.5.3]{Brenner} in the last step.
For $N_\nu \in \mathcal{N}_1^{n, \rm int}$ and $N_\nu \in \mathcal{N}_1^{p, \rm int}$, the argument is analogous to the case $\mathcal{N}_0^{\rm int}$, and we obtain
\begin{align}
\sum_{\substack{N_\nu \in \mathcal{N}_1^{n, \rm int} \\ \nu \in K  }}   \left( N_\nu (v_h - E_h v_h) \right)^2 & \lesssim \sum_{\substack{N_\nu \in \mathcal{N}_1^{n, \rm int} \\ \nu \in K_1 \cap K_2}}  \left( {\partial v_{h,K_1}}/{\partial n_{K_1}}(\nu) - {\partial v_{h,K_2}}/{\partial n_{K_2}}(\nu) \right)^2 \nonumber\\
&\lesssim \sum_{e \in \mathcal{E}_I} \|[{\partial v_h}/{\partial n}] \|_{L^\infty(e)}^2 \lesssim \sum_{e \in \mathcal{E}_I} \| h_e^{-\frac{1}{2}} [{\partial v_h}/{\partial n}] \|_{0,e}^2\;\text{ and }\label{estm:001b}\\
\sum_{\substack{N_\nu \in \mathcal{N}_1^{p,\rm int} \\ \nu \in K  }}  \left( N_\nu (v_h - E_h v_h) \right)^2 &\lesssim \sum_{e \in \mathcal{E}_I} \big( \| h_e^{-\frac{1}{2}} [{\partial v_h}/{\partial x}] \|_{0,e}^2 + \| h_e^{-\frac{1}{2}} [{\partial v_h}/{\partial y}] \|_{0,e}^2 \big),\label{estm:001c}
\end{align}
respectively. Splitting the partial derivatives into normal and tangential components leads to
\begin{align}\label{estm:001d}
\sum_{z \in \{x,y\}} \| h_e^{-\frac{1}{2}} [{\partial v_h}/{\partial z}] \|_{0,e}^2 &\lesssim \| h_e^{-\frac{1}{2}} [{\partial v_h}/{\partial n}] \|_{0,e}^2 +  \| h_e^{-\frac{1}{2}} [{\partial v_h}/{\partial \tau}] \|_{0,e}^2\nonumber \\
&\lesssim \| h_e^{-\frac{1}{2}} [{\partial v_h}/{\partial n}] \|_{0,e}^2 +  \| h_e^{-\frac{3}{2}} [v_h] \|_{0,e}^2,
\end{align}
with \eqref{inverse 1d} for the tangential component in the last step.

\noindent \textit{Step 3 (bound for nodal variables $\mathcal{N}_0^{\rm bdry}$ and $\mathcal{N}_1^{n,\rm bdry}$)} Now we consider nodal variables on the boundary of $\Omega$. For a nodal variable $N_\nu$ in $\mathcal{N}_0^{\rm bdry}$, $N_\nu( E_h v_h) =0$. This followed by scaling argument yields
    \begin{align*}
        (N_\nu(v_{h} - E_h v_h))^2= |v_{h,K}(\nu)|^2 \leq  \|[v_h]\|_{L^{\infty}(e)}^2 \lesssim h_e^{-1} \|[v_h]\|_{0,e}^2,
    \end{align*}
    where $e \in  \mathcal{E}_\nu \cap \partial K $. %
     For a nodal variable $N_\nu$ in  $\mathcal{N}_1^{n, \rm bdry}$, the node $\nu$ lies    in the interior of an edge $e_\nu \in \mathcal{E}_\nu \cap \partial K$, and 
     consequently,
     \begin{align*}
        (N_\nu(v_{h} - E_h v_h))^2 = \left( {\partial v_{h,K}}/{\partial n_{e_\nu}}(\nu) - {\partial v_{h,K}}/{\partial n_{e_\nu}}(\nu) \right)^2 = 0.
    \end{align*}

\noindent
\begin{minipage}[t]{0.7\textwidth}
\vspace{0pt}
\noindent \textit{Step 4 (bound for nodal variables $\mathcal{N}_1^{p, \rm bdry}$ that are not on the corner of $\Omega$)}  
If $N_\nu$ is a nodal variable in $\mathcal{N}_1^{p, \rm bdry}$ that is not on the corner of $\Omega$, then $\nu$ is the endpoint of an edge $e_\nu \in \mathcal{E}_\nu \cap \partial K$. Therefore, we can split partial derivatives into normal and tangential components of the edge $e_\nu $ (see Figure \ref{not a corner}) and obtain
\vspace{-4pt}
\begin{align*}%
        &(N_\nu(v_{h,K} - E_h v_h))^2 = (\nabla (v_{h,K} - E_h v_h)(\nu))^2\\
        &\lesssim ( {\partial (v_{h,K} - E_h v_h)}/{\partial n_{e_\nu}}(\nu) )^2 +  ( {\partial (v_{h,K} - E_h v_h)}/{\partial\tau_{e_\nu}}(\nu) )^2.
    \end{align*}
\end{minipage}
\hfill
\begin{minipage}[t]{0.25\textwidth}
\vspace{-0pt}
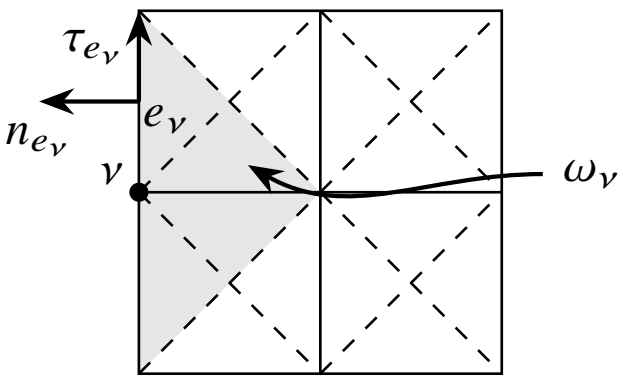
\begin{figure}[H]
\centering
\begin{tikzpicture}[
    scale=1.2,
    >=Stealth,
    every path/.style={line width=0.5pt}
]

\fill[gray!20] (0,1) -- (0.5,1.5) -- (1,1) -- cycle;
\fill[gray!20] (0,1) -- (0.5,0.5) -- (1,1) -- cycle;

\fill[gray!20] (0,2) -- (0.5,1.5) -- (0.0,1.0) -- cycle;
\fill[gray!20] (0,0) -- (0.5,0.5) -- (0.0,1.0) -- cycle;
\draw (0,0) rectangle (2,2);

\draw (1,0) -- (1,2);
\draw (0,1) -- (2,1);

\draw[thick, ->] (0.0,1.5) -- (0.0,2);

\draw[thick, ->] (0,1.5) -- (-0.55,1.5)
    node[below] {$n_{e_{\nu}}$};

\draw[dashed] (0.0,2) -- (1,1.0);

\draw[dashed] (0.0,1.0) -- (1,2);

\draw[dashed] (1.,2) -- (2,1);

\draw[dashed] (1.0,1.0) -- (2,2);

\draw[dashed] (0.0,1) -- (1,0.0);

\draw[dashed] (0.0,0.0) -- (1,1);

\draw[dashed] (1.0,1) -- (2,0.0);

\draw[dashed] (1.0,0.0) -- (2,1);

\fill (0,1) circle (1.5pt);

\node at (-0.25,1.8) {$\tau_{e_{\nu}}$};
\node at (-0.15,1.1) {$\nu$};
\node at (0.15,1.4) {$e_\nu$};
\node (omega) at (2.5,1.1) {$\omega_\nu$};

\draw[->, thick]
    (omega.west)
    to[out=180,in=-30]
    (0.6,1.15);

\end{tikzpicture}
\caption{\{$n_{e_\nu}$, $\tau_{e_\nu}$\} spans $\mathbb{R}^2$ when $\nu$ is not a corner of $\Omega$.}
\label{not a corner}
\end{figure}
\end{minipage}

\medskip\noindent Now we estimate two components on the right-hand side of the above inequality. 
An application of Definition \ref{defn:enrichment_operator} to the first term along with the arithmetic-geometric mean inequality  $\sum_{j=1}^N |\alpha_j - \beta|^2 \lesssim \sum_{j=1}^{N-1} |\alpha_{j+1} - \alpha_j|^2$, where $\beta = \frac{1}{N} \sum_{i=1}^N \alpha_i$, yields
\begin{align}\label{eqn100}
    \left( {\partial (v_{h,K} - E_h v_h)}/{\partial n_{e_\nu}}(\nu) \right)^2 &= \Big({\partial v_{h,K}}/{\partial n_{e_\nu}}(\nu) -|\omega_\nu|^{-1}\sum_{K' \in \omega_\nu} {\partial v_{h,K'}}/{\partial n_{e_\nu}}(\nu) \Big)^2 \nonumber\\
    &\lesssim  \sum_{\substack{K' \in \omega_\nu \\ K' \neq K}} ( {\partial v_{h,K}}/{\partial n_{e_\nu}}(\nu) - {\partial v_{h,K'}}/{\partial n_{e_\nu}}(\nu) )^2 . 
\end{align}
Any triangle $K'\in\omega_{\nu}$ can be connected to $K$ through a chain of triangles $K_0,\cdots, K_{j_{K'}}$ in $\omega_\nu$ such that $K_0=K'$, $K_{j_{K'}}=K$ and any two consecutive triangles $K_j$  and $K_{j+1}$ share an edge.    
Thus, the summands in \eqref{eqn100} can be written as the following telescoping series
\begin{align*}
    &{\partial v_{h,K}}/{\partial n_{e_\nu}}(\nu) - {\partial v_{h,K'}}/{\partial n_{e_\nu}}(\nu) 
=  \sum_{j=1}^{j_{K'}} {\partial v_{h,K_j}}/{\partial n_{e_\nu}}(\nu) - {\partial v_{h,K_{j-1}}}/{\partial n_{e_\nu}}(\nu)\\
&= \sum_{j=1}^{j_{K'}}  ({\partial v_{h,K_j}}/{\partial n_j}(\nu) - {\partial v_{h,K_{j-1}}}/{\partial n_j}(\nu) ) (n_j \cdot n_{e_\nu}) + ( {\partial v_{h,K_j}}/{\partial\tau_j}(\nu) - {\partial v_{h,K_{j-1}}}/{\partial\tau_j}(\nu) ) (\tau_j \cdot n_{e_\nu}) ,
\end{align*}
where the last step employs a decomposition of the normal derivative $n_{e_\nu}$ into the normal and tangential components $n_j$ and $\tau_j$ of the triangle $K_j$, associated with the edge shared by the triangles $K_j$ and $K_{j-1}$.
The triangle inequality followed by the scaling argument for the above identity leads to
\begin{align}
&\bigl( ({\partial v_{h,K}}/{\partial n_{e_\nu}})(\nu) - ({\partial v_{h,K'}}/{\partial n_{e_\nu}})(\nu) \bigr)^2 
\leq \sum_{j=1}^{j_{K'}} | [ ({\partial v_h}/{\partial n_j}) ](\nu) |^2 + | [ {\partial v_h}/{\partial\tau_j} ](\nu) |^2 \notag\\
&\leq \sum_{j=1}^{j_{K'}} \| [ {\partial v_h}/{\partial n_j} ] \|_{L^\infty(e_j)}^2 + \|[ {\partial v_h}/{\partial\tau_j} ] \|_{L^\infty(e_j)}^2\lesssim \sum_{j=1}^{j_{K'}} \big( h_{e_j}^{-1} \| [ {\partial v_h}/{\partial n_j}] \|_{0,e_j}^2 + h_{e_j}^{-3} \| [v_h] \|_{0,e_j}^2 \big),\label{eqn:100_1} 
\end{align}
where inverse estimate is used for the tangential component in the last step.
Utilizing \eqref{eqn:100_1} in \eqref{eqn100} leads to
\begin{align}\label{100_2}
\left( ({\partial (v_{h,K} - E_h v_h)}/{\partial n_{e_\nu}} )(\nu) \right)^2 \lesssim \sum_{e \in \mathcal{E}_\nu \cap \mathcal{E}_I} \left( h_e^{-1} \left\| \left[ {\partial v_h}/{\partial n_e} \right] \right\|_{0,e}^2 + h_e^{-3} \| [v_h] \|_{0,e}^2 \right).
\end{align}
Similarly, an application of the fact that any two triangles in $\omega_\nu$ can be connected by a chain by neighbouring triangles yields
\begin{align*}
\left( ({\partial (v_{h,K} - E_h v_h)}/{\partial\tau_{e_\nu}} )(\nu) \right)^2 &= \left| ({\partial v_{h,K}}/{\partial\tau_{e_\nu}}) (\nu) \right|^2 \lesssim \sum_{e \in \mathcal{E}_\nu \cap \mathcal{E}_I} h_e^{-1} \left\| \left[ {\partial v_h}/{\partial n_e} \right] \right\|_{0,e}^2 + \sum_{e \in \mathcal{E}_\nu} h_e^{-3} \| [v_h] \|_{0,e}^2.
\end{align*}

\noindent
\begin{minipage}[t]{0.7\textwidth}
\vspace{0pt}
\noindent \textit{Step 5 (bound for nodal variables $\mathcal{N}_1^{p, \rm bdry}$ that are on a corner of $\Omega$)} Finally, consider a nodal variable $N_\nu \in \mathcal{N}_1^{p, \rm bdry}$ where $\nu$ is a corner of $\Omega$. In this case, $\nu$ is the common endpoint of two boundary edges $e_{\pm}\in \mathcal{E}_{\partial \Omega}$, with associated tangent vectors $\tau_{\pm}$ that are non-parallel and hence span $\mathbb{R}^2$. Consequently, any partial derivative admits a decomposition into $\tau_{+}$ and $\tau_{-}$ components (see Figure \ref{is a corner}) as follows:
\vspace{-4pt}
\begin{align*}
|\nabla (v_{h,K} - E_h v_h)(\nu)|^2 &= |\nabla (v_{h,K})(\nu)|^2\\
&\lesssim \left| ({\partial v_{h,K}}/{\partial \tau_{+}} )(\nu) \right|^2 + \left| ({\partial v_{h,K}}/{\partial \tau_{-}} )(\nu) \right|^2.
\end{align*}
\end{minipage}
\hfill
\begin{minipage}[t]{0.25\textwidth}
\vspace{-10pt}
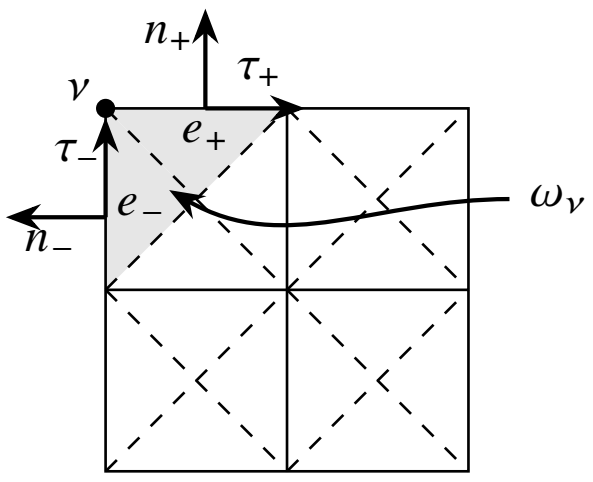
\begin{figure}[H]
\centering

\begin{tikzpicture}[
    scale=1.2,
    >=Stealth,
    every path/.style={line width=0.5pt}
]

\fill[gray!20] (0,2) -- (1,2) -- (0.5,1.5) -- cycle;

\fill[gray!20] (0,2) -- (0.5,1.5) -- (0.0,1.0) -- cycle; 

\draw (0,0) rectangle (2,2);

\draw (1,0) -- (1,2);
\draw (0,1) -- (2,1);

\draw[thick, ->] (0.55,2) -- (0.55,2.55);

\draw[thick, ->] (0,1.4) -- (-0.55,1.4);

\draw[thick, ->] (0.55,2) -- (1.1,2);

\draw[thick, ->] (0,1.4) -- (0,1.95);

\draw[dashed] (0.0,2) -- (1,1.0);

\draw[dashed] (0.0,1.0) -- (1,2);

\draw[dashed] (1.,2) -- (2,1);

\draw[dashed] (1.0,1.0) -- (2,2);

\draw[dashed] (0.0,1) -- (1,0.0);

\draw[dashed] (0.0,0.0) -- (1,1);

\draw[dashed] (1.0,1) -- (2,0.0);

\draw[dashed] (1.0,0.0) -- (2,1);

\fill (0,2) circle (1.5pt);

\node at (0.55,1.85) {$e_+$};
\node at (0.35,2.4) {$n_+$};
\node at (0.85,2.2) {$\tau_+$};
\node at (0.2,1.45) {$e_-$};
\node at (-0.3,1.25) {$n_-$};
\node at (-0.15,1.75) {$\tau_-$};
\node at (-0.15,2.1) {$\nu$};

\node (omega) at (2.5,1.5) {$\omega_\nu$};

\draw[->, thick]
    (omega.west)
    to[out=180,in=-30]
    (0.35,1.55);

\end{tikzpicture}
\caption{\{$\tau_{+}$, $\tau_{-}$\} spans $\mathbb{R}^2$ when $\nu$ is a corner of $\Omega$.}
\label{is a corner}
\end{figure}
\end{minipage}

\medskip\noindent Since the terms $\left| ({\partial v_{h,K}}/{\partial \tau_{\pm}}) (\nu) \right|^2$ are treated analogously, it suffices to consider $\left| ({\partial v_{h,K}}/{\partial \tau_{+}}) (\nu) \right|^2$ only. Depending on whether $\tau_{+} \in \partial K$ or $\tau_{+} \notin \partial K$, the following bound holds. For $\tau_{+} \in \partial K$, the scaling argument and an inverse estimate yield
\begin{align*}
    \left|({\partial v_{h,K}}/{\partial \tau_{+}}) (\nu) \right|^2 \leq \left\| {\partial v_h}/{\partial\tau} \right\|_{L^\infty(e_+)}^2\lesssim h_{e_+}^{-1} \| [\partial v_h/\partial \tau] \|_{L^2(e_+)}^2\lesssim h_{e_+}^{-3} \| [v_h] \|_{L^2(e_+)}^2.
\end{align*}
For $\tau_{+} \notin \partial K$, let $K' \in \omega_\nu$ such that $\tau_{+} \in \partial K'$.
Let $K_0,\cdots, K_{j_{K'}}$ be a chain of triangles in $\omega_\nu$ such that $K_0=K'$, $K_{j_{K'}}=K$ and any two consecutive triangles $K_j$ and $K_{j+1}$ share an edge. Consider
\begin{align*}
| ({\partial v_{h,K}}/{\partial\tau_{e_+}} )(\nu) |^2 &= \Big| \sum_{j=1}^{j_{K'}} \big( {\partial v_{h,K_j}}/{\partial\tau_{e_+}} - {\partial v_{h,K_{j-1}}}/{\partial\tau_{e_+}} \big)(\nu) + ({\partial v_{h,K'}}/{\partial\tau_{e_+}})(\nu) \Big|^2 \\
&\lesssim  \sum_{e \in \mathcal{E}_\nu \cap \mathcal{E}_I} h_e^{-1} \left\| \left[{\partial v_h}/{\partial n_e} \right] \right\|_{0,e}^2 + \sum_{e \in \mathcal{E}_\nu} h_e^{-3} \| [v_h] \|_{0,e}^2 ,
\end{align*}
where the last step follows from arguments analogous to those employed in the derivation of \eqref{100_2}.

\noindent The same bound is also obtained for the term $\left| ({\partial v_{h,K}}/{\partial \tau_{-}} )(\nu) \right|^2$. A combination of all the above bounds yields
  \begin{align}\label{enrichment inequality}
\sum_{K \in \mathcal{T}} h_K^{2m-4} |v_h - E_h v_h |_{m,K}^2 \leq \Lambda_{\rm E}^2 \Big( \sum_{e\in \E} \|h_e^{-\frac{3}{2}}[v_h]\|_{0,e}^2 + \sum_{e\in\Eint}\|h_e^{-\frac{1}{2}} [\partial v_h/\partial n]\|_{\mathcal{E}_I}^2 \Big)\leq \Lambda_{\rm E}^2 |v_h|_{J}^2   
\end{align}
with the definition of $\|\bullet\|_h$ from \eqref{energy norm} in the last step. This completes the proof.
\end{proof}

\subsection{Proof of Lemma \ref{enrichment}}

\noindent{\it Proof of $(a)$.}
The definition of the energy norm $\|\bullet\|_h$, and the identities $[E_h w_h]_e=0$ for all $e\in \E$ and $[\partial E_h w_h/\partial n]_e=0$ for all $e\in \Eint$ used in \eqref{enrichment inequality} (for $r=0$ and $m=2$) imply
 \begin{align*}
\|w_h - E_h w_h \|_h^2 \lesssim   \sum_{e\in \E}  \|h_e^{-\frac{3}{2}}[w_h]\|_{\mathcal{E}}^2 + \sum_{e\in \Eint}\|h_e^{-\frac{1}{2}} [\partial w_h/\partial n]\|_{\mathcal{E}_I}^2 .    
  \end{align*}
   Let $w\in V$ be arbitrary. The identities $[w]_e=0$ for all $e\in \E$ and $[\partial w/\partial n]_e=0$ for all $e\in \Eint$ imply
   \begin{align*}
   \|w_h - E_h w_h \|_h^2 \lesssim    \|h^{-\frac{3}{2}}[w_h-w]\|_{\mathcal{E}}^2 + \|h^{-\frac{1}{2}} [\partial (w_h-w)/\partial n]\|_{\mathcal{E}_I}^2 \leq |w_h-w|_{J}. \qed
   \end{align*}

\noindent{\it Proof of $(b)$.}
    For triangles $K_{\pm}$ sharing an interior edge $e\in \Eint$, and for a triangle $K$ with  boundary edge $e\in \Ebdry $, the definition of average yields
    \begin{align*}
        \sum_{e\in\E}h_e^{-3}\| \{w_h-E_h w_h\}_e\|_{0,e}^2 &\leq \frac{1}{2}\sum_{e\in\Eint}h_e^{-3}\big(\| w_h-E_h w_h|_{K_+}\|_{0,e}^2+\|w_h-E_h w_h|_{K_-} \|_{0,e}^2\big)\\
        &\qquad +\sum_{e\in\Ebdry}h_e^{-3}\|w_h-E_h w_h|_{K}\|_{0,e}^2.
    \end{align*}
    Lemma \ref{trace}.$b$ yields the following bound  for all $v_h\in P_r(K),\; r\geq 0$
     \begin{align}\label{trace-general}
          \|v_h\|_{0,e}  \leq C_{\dtr} h_K^{-1/2} \|v_h\|_{0,K},
     \end{align}
 where $ C_{\dtr} $ depends on $r$ and the shape-regularity constant $C_{\rm sr}$.
    An application of \eqref{trace-general} and Theorem \ref{enrichmentdG} (with $m=0$) yields
\begin{align*}
    \sum_{e\in\E} h_e^{-3} \| \{w_h-E_h w_h\}_e\|_{0,e}^2\leq \frac{3}{2}C_{\dtr}^2 \csr^{-3}\sum_{K\in\T}h_{K}^{-4}\|w_h-E_h w_h\|_{0,K}^2
    \leq 
    \frac{3}{2}  C_{\dtr}^2 \csr^{-3} \Lambda_{\rm E} ^2 |w_{h}|_{J}^2.
\end{align*}

\noindent{\it Proof of $(c)$.}
    For triangles $K_{\pm}$ sharing an interior edge $e\in \Eint$, and for a triangle $K$ with  boundary edge $e\in \Ebdry $, 
    the definition of average yields
    \begin{align*}
        \sum_{e\in\E}h_e^{-1}\| \{\partial (w_h-E_h w_h)/\partial {n}\}_e\|_{0,e}^2 &\leq \frac{1}{2}\sum_{e\in\Eint}h_e^{-1}\big(\| \nabla(w_h-E_h w_h)|_{K_+}\cdot n_e\|_{0,e}^2+\|\nabla(w_h-E_h w_h)|_{K_-} \cdot n_e\|_{0,e}^2\big)\\
        &\quad+\sum_{e\in\Ebdry}h_e^{-1}\|\nabla(w_h-E_h w_h)|_{K} \cdot n_e\|_{0,e}^2.
    \end{align*}
An application of \eqref{trace-general} and Theorem \ref{enrichmentdG} (with $m=1$) yields
\begin{align*}
    \sum_{e\in\E} h_e^{-1}\| \{\partial (w_h-E_h w_h)/\partial {n}\}_e\|_{0,e}^2\leq \frac{3}{2}C_{\dtr}^2\csr^{-1} \sum_{K\in\T}h_{K}^{-2}\|\nabla (w_h-E_h w_h)\|_{0,K}^2
    \leq 
    \frac{3}{2}  C_{\dtr}^2 \Lambda_{\rm E} ^2 |w_{h}|_{J}^2.
\end{align*}
The proof for the bound of the second term in $(c)$ is analogous and is skipped for the sake of brevity. This completes the proof of $(c)$. \qed

\end{document}